\documentclass[11pt]{amsart}
\usepackage{}
\usepackage{amssymb}
\usepackage{nicematrix}

\usepackage{amsmath}

\input xy
\xyoption{all}
\usepackage{soul}
\usepackage{amsfonts}
\usepackage{mathrsfs}

\usepackage{latexsym}
\usepackage{graphicx}
\usepackage{amscd,amssymb,amsmath,amsbsy,amsthm}
\usepackage[all]{xy}
\usepackage[colorlinks,plainpages,backref,urlcolor=blue]{hyperref}
\usepackage{verbatim}
\usepackage{mathtools}

\usepackage{tikz-cd}
\usepackage{tikz}
\usetikzlibrary{arrows,calc}
\usetikzlibrary{shapes,shadows,arrows}

\tikzset{
>=stealth',
help lines/.style={dashed, thick},
axis/.style={<->},
important line/.style={thick},
connection/.style={thick, dotted},
}

\usepackage{enumitem, hyperref}
\makeatletter
\def\namedlabel#1#2{\begingroup
    #2%
    \def\@currentlabel{#2}%
    \phantomsection\label{#1}\endgroup
}
\makeatother

\newcommand{\nc}{\newcommand}
\nc{\rnc}{\renewcommand}
\nc{\bb}[1]{{\mathbb #1}}
\nc{\bbA}{\bb{A}}\nc{\bbB}{\bb{B}}\nc{\bbC}{\bb{C}}\nc{\bbD}{\bb{D}}
\nc{\bbE}{\bb{E}}\nc{\bbF}{\bb{F}}\nc{\bbG}{\bb{G}}\nc{\bbH}{\bb{H}}
\nc{\bbI}{\bb{I}}\nc{\bbJ}{\bb{J}}\nc{\bbK}{\bb{K}}\nc{\bbL}{\bb{L}}
\nc{\bbM}{\bb{M}}\nc{\bbN}{\bb{N}}\nc{\bbO}{\bb{O}}\nc{\bbP}{\bb{P}}
\nc{\bbQ}{\bb{Q}}\nc{\bbR}{\bb{R}}\nc{\bbS}{\bb{S}}\nc{\bbT}{\bb{T}}
\nc{\bbU}{\bb{U}}\nc{\bbV}{\bb{V}}\nc{\bbW}{\bb{W}}\nc{\bbX}{\bb{X}}
\nc{\bbY}{\bb{Y}}\nc{\bbZ}{\bb{Z}}

\nc{\mbf}[1]{{\mathbf #1}}

\nc{\bfA}{\mbf{A}}\nc{\bfB}{\mbf{B}}\nc{\bfC}{\mbf{C}}\nc{\bfD}{\mbf{D}}
\nc{\bfE}{\mbf{E}}\nc{\bfF}{\mbf{F}}\nc{\bfG}{\mbf{G}}\nc{\bfH}{\mbf{H}}
\nc{\bfI}{\mbf{I}}\nc{\bfJ}{\mbf{J}}\nc{\bfK}{\mbf{K}}\nc{\bfL}{\mbf{L}}
\nc{\bfM}{\mbf{M}}\nc{\bfN}{\mbf{N}}\nc{\bfO}{\mbf{O}}\nc{\bfP}{\mbf{P}}
\nc{\bfQ}{\mbf{Q}}\nc{\bfR}{\mbf{R}}\nc{\bfS}{\mbf{S}}\nc{\bfT}{\mbf{T}}
\nc{\bfU}{\mbf{U}}\nc{\bfV}{\mbf{V}}\nc{\bfW}{\mbf{W}}\nc{\bfX}{\mbf{X}}
\nc{\bfY}{\mbf{Y}}\nc{\bfZ}{\mbf{Z}}
\nc{\bfa}{\mbf{a}}\nc{\bfb}{\mbf{b}}\nc{\bfc}{\mbf{c}}\nc{\bfd}{\mbf{d}}
\nc{\bfe}{\mbf{e}}\nc{\bff}{\mbf{f}}\nc{\bfg}{\mbf{g}}\nc{\bfh}{\mbf{h}}
\nc{\bfi}{\mbf{i}}\nc{\bfj}{\mbf{j}}\nc{\bfk}{\mbf{k}}\nc{\bfl}{\mbf{l}}
\nc{\bfm}{\mbf{m}}\nc{\bfn}{\mbf{n}}\nc{\bfo}{\mbf{o}}\nc{\bfp}{\mbf{p}}
\nc{\bfq}{\mbf{q}}\nc{\bfr}{\mbf{r}}\nc{\bfs}{\mbf{s}}\nc{\bft}{\mbf{t}}
\nc{\bfu}{\mbf{u}}\nc{\bfv}{\mbf{v}}\nc{\bfw}{\mbf{w}}\nc{\bfx}{\mbf{x}}
\nc{\bfy}{\mbf{y}}\nc{\bfz}{\mbf{z}}

\nc{\mcal}[1]{{\mathcal #1}}
\nc{\calA}{\mcal{A}}\nc{\calB}{\mcal{B}}\nc{\calC}{\mcal{C}}\nc{\calD}{\mcal{D}}
\nc{\calE}{\mcal{E}} \nc{\calF}{\mcal{F}}\nc{\calG}{\mcal{G}}\nc{\calH}{\mcal{H}}
\nc{\calI}{\mcal{I}}\nc{\calJ}{\mcal{J}}\nc{\calK}{\mcal{K}}\nc{\calL}{\mcal{L}}
\nc{\calM}{\mcal{M}}\nc{\calN}{\mcal{N}}\nc{\calO}{\mcal{O}}\nc{\calP}{\mcal{P}}
\nc{\calQ}{\mcal{Q}}\nc{\calR}{\mcal{R}}\nc{\calS}{\mcal{S}}\nc{\calT}{\mcal{T}}
\nc{\calU}{\mcal{U}}\nc{\calV}{\mcal{V}}\nc{\calW}{\mcal{W}}\nc{\calX}{\mcal{X}}
\nc{\calY}{\mcal{Y}}\nc{\calZ}{\mcal{Z}}
\nc{\fA}{\frak{A}}\nc{\fB}{\frak{B}}\nc{\fC}{\frak{C}} \nc{\fD}{\frak{D}}
\nc{\fE}{\frak{E}}\nc{\fF}{\frak{F}}\nc{\fG}{\frak{G}}\nc{\fH}{\frak{H}}
\nc{\fI}{\frak{I}}\nc{\fJ}{\frak{J}}\nc{\fK}{\frak{K}}\nc{\fL}{\frak{L}}
\nc{\fM}{\frak{M}}\nc{\fN}{\frak{N}}\nc{\fO}{\frak{O}}\nc{\fP}{\frak{P}}
\nc{\fQ}{\frak{Q}}\nc{\fR}{\frak{R}}\nc{\fS}{\frak{S}}\nc{\fT}{\frak{T}}
\nc{\fU}{\frak{U}}\nc{\fV}{\frak{V}}\nc{\fW}{\frak{W}}\nc{\fX}{\frak{X}}
\nc{\fY}{\frak{Y}}\nc{\fZ}{\frak{Z}}
\nc{\fa}{\frak{a}}\nc{\fb}{\frak{b}}\nc{\fc}{\frak{c}} \nc{\fd}{\frak{d}}
\nc{\fe}{\frak{e}}\nc{\fFf}{\frak{f}}\nc{\fg}{\frak{g}}\nc{\fh}{\frak{h}}
\nc{\fri}{\frak{i}}\nc{\fj}{\frak{j}}\nc{\fk}{\frak{k}}\nc{\fl}{\frak{l}}
\nc{\fm}{\frak{m}}\nc{\fn}{\frak{n}}\nc{\fo}{\frak{o}}\nc{\fp}{\frak{p}}
\nc{\fq}{\frak{q}}\nc{\fr}{\frak{r}}\nc{\fs}{\frak{s}}\nc{\ft}{\frak{t}}
\nc{\fu}{\frak{u}}\nc{\fv}{\frak{v}}\nc{\fw}{\frak{w}}\nc{\fx}{\frak{x}}
\nc{\fy}{\frak{y}}\nc{\fz}{\frak{z}}

\newtheorem{theorem}{Theorem}[section]
\newtheorem{lemma}[theorem]{Lemma}

\newtheorem{corollary}[theorem]{Corollary}
\newtheorem{prop}[theorem]{Proposition}

\theoremstyle{definition}
\newtheorem{definition}[theorem]{Definition}
\newtheorem{example}[theorem]{Example}
\newtheorem{remark}[theorem]{Remark}

\newtheorem{thm}{Theorem}

\newcommand{\N}{\mathbb{N}}
\newcommand{\Z}{\mathbb{Z}}

\newcommand{\C}{\mathbb{C}}

\nc{\hH}{{\mathbb H}}

\nc{\dddd}{d}

\newcommand{\inj}{\hookrightarrow}

\newcommand{\PP}{\mathbb{P}}

\DeclareMathOperator{\triv}{triv}

\DeclareMathOperator{\Sch}{Sch}

\DeclareMathOperator{\Hom}{Hom}
\DeclareMathOperator{\End}{End}
\DeclareMathOperator{\res}{res}
\DeclareMathOperator{\GL}{GL}

\DeclareMathOperator{\Gr}{Gr}

\DeclareMathOperator{\Res}{Res}
\DeclareMathOperator{\pt}{{pt}}
\DeclareMathOperator{\out}{out}
\DeclareMathOperator{\inc}{in}

\DeclareMathOperator{\Spec}{Spec}

\DeclareMathOperator{\id}{id}

\DeclareMathOperator{\PGL}{PGL}

\DeclareMathOperator{\Spf}{Spf}

\newcommand{\surj}{\twoheadrightarrow}

\newcommand {\Omit}[1]{}

\renewcommand {\Im}{\operatorname{Im}}

\title[Frobenius on convolution algebra]
{Atiyah--Bott localization in oriented cohomology theories and an application in representation theory}

\author[Y.~Yang]{Yaping~Yang}
\address{The University of Melbourne,
	School of Mathematics and Statistics,
	813 Swanston Street, Parkville VIC 3010,
	Australia}
\email{yaping.yang1@unimelb.edu.au}

\author[G.~Zhao]{Gufang~Zhao}
\address{The University of Melbourne,
	School of Mathematics and Statistics,
	813 Swanston Street, Parkville VIC 3010,
	Australia}
\email{gufangz@unimelb.edu.au}

\begin{document}
\maketitle
 
\begin{abstract} 
We prove equivariant localization theorems for oriented cohomology theories with respect to general group actions and establish criteria for the invertibility of Euler classes of the normal bundles of the fixed-point loci. 
As an application, we study the equivariant Morava \(E\)-theory of Nakajima quiver varieties. 
We construct an algebra homomorphism from the convolution algebra associated with Morava \(E\)-theory 
to the convolution algebra of the corresponding Steinberg variety fixed under the action of finite group. 
The ground ring of the target convolution algebra is a variation of the coefficient ring introduced by Stapleton in~\cite{St} in his construction of transchromatic generalizations of the character maps of Hopkins--Kuhn--Ravenel \cite{HKR}. 
This construction is analogous to a Frobenius-type morphism, which  reduces the weights by a factor of \(p^r\).
\end{abstract}

\tableofcontents

\section{Introduction}
Let $\calE$ be an algebraic oriented cohomology ring theory. In this paper, we study equivariant localization theorems relating the equivariant cohomology of a variety to that of its fixed-point loci under the action of a (possibly proper) subgroup. We apply these localization results to Morava $E$-theories and Nakajima quiver varieties.
The application to representation theory concerns the convolution algebras of cohomology theories of higher height with level structures: Theorem~\ref{thmB} below gives algebra homomorphisms from the convolution algebras of the Morava $E$-theory of height $n$ to those of a cohomology theory of height $n-2r$ whose coefficient ring carries a level structure, the ring of Stapleton~\cite{St}. These homomorphisms show a special feature of Frobenius morphisms, including the pull-back of irreducible modules (\S\ref{subsec:Lusztig}), and, unlike Lusztig's quantum Frobenius~\cite{Lu90}, their construction does not require a root of unity. The example worked out in this paper is that of Nakajima quiver varieties, but the construction works more generally for moduli spaces of framed objects, as it only uses the action of the framing group and the description of the fixed-point loci in Corollary~\ref{cor:fixed points}.
\subsection{Atiyah--Bott localization}
Let $G$ be an algebraic group. Let $X$ be a $G$-variety. For each $x\in X$, let $N_{G, x}$  be the normal closure of the stabilizer subgroup of $x$ in $G$. Let \(\{V_i\}_{i \in I}\) be a collection of non-trivial irreducible representations of \(G\). Let $Y\subseteq X$ be a $G$-stable locally closed subset. 
We say that the collection is annihilating for the $G$-action on $Y$ if  for each $y\in Y$, 
there exists some \(i \in I\) with the action of \(G\) on \(V_i\) factoring through the quotient \(G / N_{G, y}\).

We write \(S_I\subset\calE_G(\pt)\) for the multiplicative subset generated by the Euler classes \(e_G(V_i)\), \(i\in I\).

\begin{thm} (Theorem \ref{thm:AB})\label{thmA}
Let $X$ be a smooth $G$-variety. We assume that $X$ has a finite stratification by $G$-stable locally closed subsets such that $N_{G, x}$ is constant on each stratum. Let $H\subseteq G$ be a normal subgroup.
Let \(\{V_i\}_{i \in I}\) be a collection of non-trivial irreducible representations of \(G\) which is annihilating for the $G$-action on $X\setminus X^H$. Then
the extension of support morphism induces an isomorphism on localizations
 \[ \mathcal{E}_{G}(X)_{X^{H}}[S_I^{-1}] \;\xrightarrow{\;\cong\;}\; \mathcal{E}_{G}(X)[S_I^{-1}],\]
where $\mathcal{E}_{G}(X)_{X^{H}}$ denotes the cohomology of $X$ with supports in $X^H$.
In particular, if $X^{H}$ is smooth,
the pushforward map induces an isomorphism
 \[ i_* : \mathcal{E}_{G}(X^{H})[S_I^{-1}] \;\xrightarrow{\;\cong\;}\; \mathcal{E}_{G}(X)[S_I^{-1}].\]
\end{thm}

A stratification as in Theorem \ref{thmA} exists when $G$ is diagonalizable, for example a torus, or finite (Corollary~\ref{cor:strat_diag} in \S~\ref{subsec:orbitsS}); for a general group $G$, its existence is an assumption. We also recall a version of Thomason's generic slice theorem in Proposition~\ref{prop:strat}.
Examples of annihilating sets for the $G$-action on $X\setminus X^H$ are given in \S~\ref{subsec:exAnn}. As a special case, suppose that $G=H\times H'$ is abelian. Then the collection $$\{\xi\boxtimes\lambda\mid \xi\neq 0, \xi\in \Hom(H,\C^*),\ \lambda\in\Hom(H',\C^*)\}$$ is annihilating for the $G$-action on $X\setminus X^H$.

As a consequence of Theorem~\ref{thmA}, in \S~\ref{eq:subsecinvert}, we establish several criteria for the invertibility of the Euler class $e_G(E)$ of a $G$-bundle $E$. For example, by Corollary~\ref{cor:inv}, suppose that $G=H\times H'$ is abelian, and let $\calE_G(\pt)\longrightarrow R$ be a flat homomorphism such that 
\begin{itemize}
\item
$c_1^H(\xi)$ is invertible in $R$ for every nonzero $\xi\in\Hom(H,\C^*)$. 
\item $R$ is complete with respect to $c_1^{H'}(\lambda)$ for any $\lambda \in \Hom(H', \C^*)$. 
\end{itemize}
Then, for any $G$-equivariant bundle $E$ on a smooth $G$-variety $Y$ on which $H$ acts trivially, if the multiplicity bundle $E_{\chi=\triv}$ of $H$ is zero, then $e_G(E)$ is invertible in $R\otimes_{\calE_G(\pt)}\calE_G(Y)$.

These criteria allow us to apply the Bott residue formula in Theorem~\ref{thm:Bott}. More precisely, let $N$ denote the normal bundle of the embedding $i:X^H\subset X$, where $X$ is a smooth $G$-variety, $H\subset G$ is a normal subgroup, and $X^H$ is smooth. If $\calE_G(\pt)\longrightarrow R$ is a flat ring homomorphism such that the Euler class $e_G(N)$ is invertible in $R\otimes_{\calE_G(\pt)}\calE_G(X^H)$, then a left inverse of $$
i_*:\calE_G(X^H)\otimes_{\calE_G(\pt)}R\to\calE_G(X)\otimes_{\calE_G(\pt)}R$$ is given by $\frac{1}{e_G(N)}i^*. $

\subsection{An application in convolution algebra}
In \S\ref{sec:fgl}, we first recall some results from Hopkins, Kuhn, and Ravenel~\cite{HKR}, and Stapleton~\cite{St}. 
Let $E_{n}^*$ be the Morava E-theory of height $n$. Fix an integer $t$ with $0\leq t<n$. In constructing transchromatic generalizations of the generalized character maps of Hopkins, Kuhn, and Ravenel, Stapleton introduced a ring, the colimit $\operatorname{colim}_k C_t^k$ of the rings $C_t^k$, $k\geq 1$, described below (this colimit is denoted $C_t$ in \cite{St}), which is non-zero and flat over $E_n^0$, and is used to define a height $t$ cohomology
theory in which the transchromatic character map takes values.

Roughly speaking, let $L_t:=L_{K(t)}E_n^0$ be the $K(t)$-localization of the coefficient ring of $E_n$. The ring $C_t^k$ is obtained by a  localization of $$L_t\otimes_{E_n^0}E_n^0(B(\mathbb{Z}/p^k)^{n-t}). $$
The properties of $C_{t}^k$ are recalled in Theorem~\ref{thm:HKR_St}, including faithful flatness and the key property that $C^k_t$ is the universal $L_t$-algebra over which there exists an isomorphism 
 \[
((\Z/p^k)^{n-t})^* \to C^k_t \otimes \mathbb{G}_{et}[p^k].
\]
In this paper, we only use the ring of level $k=1$, and from now on we write $C_t$ for $C_t^1$ (see Remark~\ref{rmk:notation}).

Nakajima~\cite{Nak99} studied the equivariant $K$-theory of Nakajima quiver varieties and, using the $K$-theoretic convolution algebra, constructed an action of the quantum affine algebra on the equivariant $K$-theory of quiver varieties. In this paper, we study the $E_{n}^*$-theoretic convolution algebra for the Morava $E_n$-theory. 

Let $Q=(I,H)$ be a quiver, with $I$ the set of vertices, and let $\fM(w)$ denote the Nakajima quiver variety parametrizing stable representations with framing dimension vector $w\in\bbN^I$ (see \S~\ref{sec:quiver}). Let
$$
Z(w)=\fM(w)\times_{\fM_0}\fM(w)\subset \fM(w)\times\fM(w)
$$
be the Steinberg variety. Here, following Nakajima \cite[\S2]{Nak99}, $\fM_0(v, w)$ denotes the affine quotient associated with the dimension vectors $v$ and $w$, $\fM_0(\infty, w)=\bigcup_{v}\fM_0(v, w)$ is the union of these affine quiver varieties, and $\fM(w)\to\fM_0(\infty, w)$ is the natural projective morphism (see \S\ref{sec:quiver}). In this paper, we write $\fM_0$ for $\fM_0(\infty, w)$ when $w$ is understood from the context.
The $E_n^*$-theoretic convolution algebra associated to $\fM(w)$ is
$$
\calE_{\GL_w\times\C^*_{q}}(Z(w)),
$$
equipped with the algebra structure given by the convolution product.

We compare the $E_n^*$-theoretic convolution algebra associated to the quiver variety $\fM(p^r w)$ with the $C_{n-2r}^*$-theoretic convolution algebra associated to $\fM(w)$. We construct an algebra homomorphism
$$
\Phi_{r}: \calE_{(\mathbb{P}\GL)_{p^r w}\times\C^*_{q}}(Z(p^r w))
\longrightarrow
C_{n-2r,\GL_w\times\C^*_{q}}^*(Z(w)),
$$
where $(\mathbb{P}\GL)_{p^r w}=\GL_{p^r w}/(\C^*)$,
and $C_{n-2r, \GL_w\times\C^*_{q}}^{*}$ is a certain base-change of $\calE_{\GL_w\times\C^*_{q}}$.
In \S\ref{sec:concl}, we construct $\Phi_r$ with target $C_{n-2r,\mathbb{G}_w}^*(Z(w))$, where $\mathbb{G}_w=\GL_w\times\C^*_q$. The ring $C_t$ is defined for every integer $t$ with $0\leq t<n$ (\S\ref{sec:fgl}). In \S\ref{sec:concl}, where the group $A_r\cong(\Z/p)^{2r}$ acts, we take $t=n-2r$; this is the only place where the assumption $2r\leq n$ on the integer $r\geq 1$ is used. Under this assumption, the ring $C_{n-2r}$ is non-zero (Theorem~\ref{thm:HKR_St}).
\begin{thm}(Theorem \ref{thm:alg})\label{thmB}
Assume $r\geq 1$ and $2r\leq n$.
\begin{enumerate}
\item The map $$\Phi_r:
\calE_{(\mathbb{P}\GL)_{p^rw}\times \C^*_{q}}(Z(p^rw)) \to   C_{n-2r, \GL_w\times\C^*_{q}}^{*}(Z(w))$$ is an algebra homomorphism.
\item
We have the commutative diagram
\[
\xymatrix{
\calE_{(\mathbb{P}\GL)_{p^rw}\times \C^*_{q}}(Z(p^rw)) \otimes \calE_{(\mathbb{P}\GL)_{p^rw}\times \C^*_{q}}(\mathfrak{M}(p^rw))\ar[r] \ar[d]^{\Phi_{r}\otimes \Psi_{r} }& \calE_{(\mathbb{P}\GL)_{p^rw}\times \C^*_{q}}(\mathfrak{M}(p^rw)) \ar[d]^{\Psi_{r}}\\
C_{n-2r, \GL_w\times\C^*_{q}}^{*}(Z(w)) \otimes C_{n-2r, \GL_w\times\C^*_{q}}^{*}(\mathfrak{M}(w))\ar[r] & C_{n-2r, \GL_w\times\C^*_{q}}^{*}(\mathfrak{M}(w)),
}
\]
where the horizontal maps are the action maps of the convolution algebra, and $\Psi_r$ is defined in \S\ref{sec:concl}.
\end{enumerate}
\end{thm}
The construction of the map $\Phi_r$ is based on an action of the wreath product 
$$
G_r:=(\mathbb{Z}/p\mathbb{Z}\wr\mu_p)^r=(\mathbb{Z}/p\mathbb{Z}\ltimes(\mu_p)^p)^r
$$ on $\fM(p^r w)$. The group $G_{1}$ admits a $p$-dimensional representation $L_{(1)}$ whose restriction to $\mathbb{Z}/p\mathbb{Z}$ is the regular representation: $\mathbb{Z}/p\mathbb{Z}$ acts by cyclically permuting a basis, while the first factor $\mu_p$ of $(\mu_p)^p$ acts with eigenvalues $1,\xi,\ldots,\xi^{p-1}$, where $\xi$ is a primitive $p$-th root of unity (see \S\ref{sec:L}). Consequently, the tensor product \(L_{(r)}:=L_{(1)}^{\otimes r}\) gives a representation of $G_r$ of dimension $p^r$.

Let $W_0$ be an $I$-tuple of vector spaces with dimension vector $w$, and let $G_r$ act trivially on $W_0$. The resulting action on \(W_0\otimes L_{(r)}\) induces a group homomorphism $$G_r\longrightarrow \GL_{p^r w}.$$ We recall the relevant properties of $G_r$ in \S~\ref{secG}. In particular, since \(G_r/[G_r,G_r]\cong(\mathbb{Z}/p\mathbb{Z}\times\mu_p)^r\) and \([G_r,G_r]\) acts on \(L_{(r)}\) by scalars (Lemma~\ref{lmm:GrGr}), the above homomorphism induces a homomorphism \( (\mathbb{Z}/p\mathbb{Z}\times\mu_p)^r\longrightarrow (\mathbb{P}\GL)_{p^r w}.\) The construction of $\Phi_r$ then makes use of localization with respect to the abelian group $(\mathbb{Z}/p\mathbb{Z}\times\mu_p)^r$. This localization is the key ingredient that allows us to relate the $E_n^*$-theoretic convolution algebra associated to $\fM(p^r w)$ to the corresponding $C_{n-2r}^*$-theoretic convolution algebra associated to $\fM(w)$.

\subsection{Relation with other Frobenii}\label{subsec:Lusztig}
Recall that the characters $E^r_\lambda$ introduced by Lusztig in \cite{Lus15}. For an element $\chi=\sum_\mu c_\mu e^\mu$ of the group ring of the weight lattice, we write $\chi^{[r]}:=\sum_\mu c_\mu e^{p^r\mu}$. Recall that $E^0_\lambda$ is the Weyl character of highest weight $\lambda$ \cite[4]{Lus15}, and that $E^r_{p^r\lambda}=(E^0_\lambda)^{[r]}$ for every dominant weight $\lambda$, by the product formula \cite[6(b)]{Lus15}, as $E^1_0=1$.
The homomorphism $\Phi_r$ maps the idempotent $1_v$ of the summand $Z(v, v; p^rw)$ to the idempotent $1_{v/p^r}$ of $Z(\frac{v}{p^r}, \frac{v}{p^r}; w)$ if $p^r\mid v$, and to $0$ otherwise. 
Let $U$ be the subalgebra of constant loops of the target, generated over the coefficients by the idempotents $1_v$ and the classes of the Hecke correspondences without tautological classes, the analogue of the subalgebra $U_q(\mathfrak{g})$ of the quantum loop algebra in \cite{Nak99}. Its preimage $\Phi_r^{-1}(U)$ is a subalgebra of the source. If $M$ is a simple $U$-module with the Weyl character $E^0_\lambda$, then $\Phi_r^*M$ is a $\Phi_r^{-1}(U)$-module with character $(E^0_\lambda)^{[r]}=E^r_{p^r\lambda}$. 

The homomorphism $\Phi_r$ also provides an analogue of such  Frobenius pull-back on $q$-characters. Indeed, 
the $q$-character of $\Phi_r^*M$ is obtained from that of $M$ by a substitution. For the multiplicative formal group and the translations by the $p$-th roots of unity, the corresponding norm is the Frobenius: $\prod_{\zeta^p=1}(1-\zeta z)=1-z^p$.

Theorem~\ref{thmB} has three special features: the height of the formal group law decreases by $2r$, only $\PGL$-equivariant classes are used, and only pure weights $W=W_0\otimes L_{(r)}$ occur. These are forced on in our construction. 
The abelian group $A_r$ has rank $2r$, and the localization at the Euler classes of its non-trivial characters lowers the height by $2r$ (Theorem~\ref{thm:HKR_St}); if $2r>n$, it can vanish (Example~\ref{Ex:loc=0}). 
The group $G_r$-equivariant Euler class of the normal bundle of a fixed-point locus can be nilpotent after inverting $p$ (Example~\ref{lmm:eGN0}). Consequently for $w=p^rw_r+w'$ the image of $G_r$ in $(\mathbb{P}\GL)_w$ does not factor through $A_r$ (\S\ref{subsec:mixed}). 

Theorem~\ref{thmB} does not address the meaning of the characters $E^r_\lambda$ of \cite{Lus15} for $r\geq2$ in the mixed-weight case. This suggests that the latter requires $p$-adic quiver varieties, that is, quiver varieties framed by the $p$-adic vector spaces $W=\bigoplus_k W_k\otimes L_{(k)}$ of \S\ref{subsec:mixed}. 
We do not study stable envelopes \cite{MO19} (see \cite{AO21} for the elliptic case) in this paper. Hence there is no tensor structure here. 

\subsection*{Acknowledgements}
We thank Marc Levine and Peter Fiebig for helpful discussions.
We are particularly grateful to Peter Fiebig for drawing our attention to the abelian subgroup $A_r=(\Z/p\times\mu_p)^r$ of the projective framing group $(\mathbb{P}\GL)_{p^r w}$. The ideas in \S~\ref{sec:L} are generously suggested by him, and will be further developed in collaboration with him in forthcoming projects.

This work was supported in part by Australian Research Council grants DE190101231 (Y.~Yang), DE190101222 (G.~Zhao) and DP210103081 (both authors).

\subsection*{AI assistance disclosure}
A first draft of this paper was completed by the authors in 2025.
We later used Anthropic's Claude and OpenAI's GPT in copyediting and proofreading.
We also used Claude to help draft the proof of Lemma~\ref{lem:quot_strata} and used GPT in Lemma~\ref{lem:CtBG}, both of which are standard results.
The authors take full responsibility for the contents of this paper.

\section{Equivariant oriented cohomology theories}
\subsection{Oriented cohomology theories}

Unless otherwise specified, all spaces are quasi-projective varieties over $\bbC$, and all groups are reductive algebraic groups. In particular, every abelian group considered in this paper is isomorphic to the product of a torus and a finite abelian group.

Oriented cohomology theories defined on algebraic varieties \cite{PS, P} are natural to apply to moduli spaces.
For this reason, we consider the category $\text{SmOp}$ whose objects are pairs $(X,U)$ with $X$ a smooth quasi-projective variety and $U$ an open subset. Morphisms are morphisms of pairs.  
The category $\text{Sm}$ of smooth varieties is a full subcategory of $\text{SmOp}$ via the functor assigning to a
variety $X$ the pair $(X, \emptyset)$. 
\begin{definition}\cite[Definition~2.1]{PS}
    A \textit{cohomology theory} is a contravariant functor  
\[
\calE: \text{SmOp} \to \text{Ab}
\]
with a boundary map $\partial : \calE(U) \to \calE(X, U)$ satisfying:

\begin{enumerate}
    \item \textbf{Localization:} For each $(X, U) \in \text{SmOp}$, the sequence
    \[
    \calE(X) \xrightarrow{j^*} \calE(U) \xrightarrow{\partial} \calE(X, U) \xrightarrow{i^*} \calE(X) \xrightarrow{j^*} \calE(U)
    \]
    is exact, where $j : U \hookrightarrow X$ and $i : (X, \emptyset) \hookrightarrow (X, U)$ are inclusions.

    \item \textbf{Excision:} If $e : (X', U') \to (X, U)$ is \'etale and induces an isomorphism $e: Z' \to Z$ on complements for $Z=X\setminus U$ and $Z'=X'\setminus U'$, then the operator $\calE(X, U) \to \calE(X', U')$ induced by $e$ is an isomorphism.

    \item \textbf{Homotopy invariance:} The projection $X \times \mathbb{A}^1 \to X$ induces an isomorphism $\calE(X) \to \calE(X \times \mathbb{A}^1)$.
\end{enumerate}

\end{definition}

For \(Z = X\setminus U\), we denote
$\mathcal{E}(X)_{Z} = \mathcal{E}(X, U)$, called the \emph{cohomology with support on} \(Z\). The map  
\[
\calE(X)_Z \xrightarrow{} \calE(X)
\]
is the \textit{support extension operator}.  

Some useful, albeit straightforward, properties are as follows.
\begin{prop}\label{prop:seq}
\begin{enumerate}
    \item When $Z$ is the empty set, we have
\[
\calE(X)_{\emptyset}=0. 
\]
    \item Let $Z'\subset Z\subset X$ be closed embeddings. Then $Z\backslash Z'\subset X\backslash Z'$ is also a closed embedding. 
We then have the  exact sequence
\[
 \calE(X)_{Z'} \to  \calE(X)_{Z}\to  \calE(X\backslash Z')_{Z\backslash Z'}\xrightarrow{\partial}  \calE(X)_{Z'}\to  \calE(X)_{Z}
\]

\end{enumerate}
\end{prop}
\begin{proof}
The first statement follows directly from the localization sequence by taking $U=X$.
The second statement is the localization sequence for the triple $(X, X\setminus Z', X\setminus Z)$ \cite[\S~2.2.3]{PS}. 
\end{proof}
A \textit{ring cohomology theory} is a cohomology theory \( \calE \) equipped with a natural bilinear product  
\[
\times : \calE(P) \times \calE(Q) \to \calE(P \times Q)
\]
for all \( P, Q \in \text{SmOp} \), called the \textit{cross-product}, which is associative, with an element \( 1 \in \calE(\text{pt}) \) that is a multiplicative unit,
satisfying a partial Leibniz Rule \cite[Definition~2.13 (3)]{PS}.

Such a structure defines a \textit{cup-product}  
\[
\cup: \calE(X)_Z \times \calE(X)_{Z'} \to \calE(X)_{Z \cap Z'}
\]
defined by  
\[
a \cup b = \Delta^* (a \times b),
\]
where \(U=X\setminus Z\), \(V=X\setminus Z'\), and \( \Delta: (X, U \cup V) \hookrightarrow (X \times X, (X \times V) \cup (U \times X)) \) is the diagonal map, and $a\times b\in \calE(X\times X)_{Z\times Z'}$.  
In particular, $\calE(X)$ is a ring under $\cup$ and $\calE(X)_Z$ is a module over $\calE(X)$.

\begin{lemma}\label{lem:module_Thom}
\begin{enumerate}
\item
If $Z$ is smooth, then $\calE(Z)$ is a ring, and $\calE(X)_Z$ is a module over $\calE(Z)$ for any smooth $X$ containing $Z$ as a closed subvariety. 
\item
If $Y$ is smooth, and $f: Y\to Z$ is a smooth morphism, then $f^*: \calE(Z)\to\calE(Y)$ is a ring homomorphism.
\end{enumerate}
\end{lemma}
\begin{proof}
 For (1):   First, by smoothness of $Z$ and $X$, we have a normal bundle $E$ on $Z$. By \cite[Theorem 2.2]{PS}, we have an isomorphism $\calE(X)_Z\cong\calE(E)_{Z}$. 
The claim follows from the fact that $\calE(E)_Z$ is naturally a module over $\calE(E)$, and via the ring homomorphism $\calE(Z) \to \calE(E)$, it acquires a compatible $\calE(Z)$-module structure.

(2) follows from the fact that smooth pullback commutes with cup product.    \end{proof}

An \textit{orientation} on the theory \( \calE \) is a rule \( \omega \) assigning to each smooth variety \( X \), each closed subscheme \( Z \subset X \), and each vector bundle \( E/X \) an operator  
\[
\omega_E^Z : \calE(X)_Z \to \calE(E)_Z,
\]
which is a grade-preserving two-sided \( \calE(X) \)-module isomorphism, satisfying  \textbf{homotopy invariance,}   \textbf{base change,}   \textbf{multiplicativity,} spelled out in \cite[Definition~3.1]{PS}.

An orientation gives rise to \textbf{push-forwards} (a trace structure) \cite[Theorem~2.5]{P}
    \[
    f_*: \calE(Y) \to \calE(X)
    \]
    for projective morphisms \( f: Y \to X \), which satisfy compatibility with compositions, base changes and the projection formula (see \cite[Definition~2.2]{P}).

We collect useful properties.
\begin{prop}\label{prop:push}
\begin{enumerate}   
 \item \textbf{Thom Isomorphisms:}  
    An orientation assigns to each vector bundle \( E \to X \) an isomorphism  
    \[
    \omega_E: \calE(X) \to \calE(E)_X
    \]
    called the \textit{Thom isomorphism}, satisfying natural functorial and multiplicative properties.

    \item \textbf{Thom Classes:}  
    In the setup of (1), there exists a \textit{Thom class} \( \operatorname{th}(E) \) in \( \calE(E)_X \) such that the Thom isomorphism is induced by multiplication by this class $\operatorname{th}(E)$.  
    
   \item \textbf{Smooth embedding:} The Thom isomorphism extends to any closed embedding of smooth varieties $i:Y\to X$ \cite[(16) and (17)]{P}\[\omega:\calE(Y)\cong \calE(X)_Y\] the composition of which with the extension of support $\calE(X)_{Y}\to \calE(X)$ is  $i_*$.
   
    \item \textbf{Chern Structure:}  
  For each line bundle \( L \) over \( X \), define the \textit{first Chern class} \( c(L) :=i^*\circ i_*\) where $i:X\to L$ is the zero section \cite[(15)]{P}. Then, \( c(L)\) defines a Chern class theory \cite[Theorem~3.27]{PS}, which assigns to a rank-$n$ vector bundle $E$ Chern classes $c_i(E)$ for $i=1,\dots,n$, with $c_n(E)=e(E)$, also known as the Euler class.
 \item \textbf{Euler class:}  For a closed embedding of smooth varieties $i:Y\to X$, the map $i^*\circ i_*$ is multiplication by the Euler class $e(N)$, where $N$ is the normal bundle of $i$.
   \item \textbf{Formal Group Law:}  
    There is a \textit{formal group law} \( F_\omega(u_1, u_2) \) over \( \calE(\pt) \) so that for any two line bundles $L_1$ and $L_2$ on a smooth variety $X$
    \[
    c(L_1 \otimes L_2) = F_\omega(c(L_1), c(L_2)).
    \]
\end{enumerate}

\end{prop}

\begin{example}
\begin{enumerate}
   
 \item \textbf{Representable theories:} \cite[\S~2.1.11]{PS} Let $E$ be an oriented ring spectrum in the $\bbA^1$-stable homotopy category. Then $\calE^p(X,U) = \oplus_{q} E^{p,q}(X/U)$ and $\calE(X,U)=\oplus_p \calE^p(X,U)$ is an oriented ring cohomology theory, with the boundary operator  defined via the triangulated structure on the stable homotopy category.
  \item \textbf{Topological theories:} \cite[\S~2.1.2]{PS}
Let $E$ be an oriented ring spectrum in the stable homotopy category of topological spaces. Then $$(X,U)\mapsto \calE(X,U):=\oplus_{p}E^p(X(\bbC),U(\bbC))$$has the structure of an oriented ring cohomology theory.
    \end{enumerate}
\end{example}

\subsection{Equivariant cohomology}
In what follows we work under additional assumptions.
\begin{definition}
An equivariant extension of an oriented ring cohomology theory assigns to each reductive group \(G\)  
a functor
\[
\mathcal{E}_G : \text{SmOp}^G \to \mathrm{Ab},
\] from the category of $G$-equivariant pairs to abelian groups, 
equipped with boundary operators, a bilinear product, and an orientation satisfying the usual axioms. 
Furthermore, it is endowed with a {\it change of group} structure: For any morphism of algebraic groups \( \varphi: G \to H \), there is a natural transformation of functors \( \operatorname{res}^\varphi: \calE_H \to \calE_G \circ \operatorname{Res}^\varphi \), where \( \operatorname{Res}^\varphi: SmOp^H\to SmOp^G \) denotes the restriction functor from \( H \)-schemes to \( G \)-schemes via \( \varphi \), that satisfies the following. We omit $\operatorname{Res}^\varphi$ when clear from the context.
    \begin{enumerate}
\item \textbf{Induction:} Let $K$ be a normal subgroup of $G$ such that  $K$ acts on $X$  freely. Denote the quotient map $G\to G/K$ by $\varphi$. Then $\operatorname{res}^\varphi$ induces the following isomorphism
\[\calE_{G/K}(X/K)\cong \calE_G(X), 
\] 
which is obtained by the composition $\calE_{G/K}(X/K)\xrightarrow{\res^{\varphi}} \calE_{G}(X/K)\to \calE_{G}(X)$. 
\item \textbf{Trivial group:}
$\calE_{\{1\}}=\calE$.
    \end{enumerate}
\end{definition}

To keep track of groups, we write the  $G$-equivariant Euler class  of an equivariant vector bundle $E$ as $e_G(E)$.

\begin{definition}
An equivariant oriented algebraic cohomology theory is called \emph{Chern-complete} with respect to  \( G \) if the ring \( \calE_G(\text{pt}) \) is separated and complete with respect to the ideal generated by $\{c_i(V)\mid i\geq 1, \hbox{ and } V \hbox{ a representation of $G$} \}$. \end{definition}
In what follows, we extend any oriented cohomology theory to an equivariant theory via the Borel--Totaro construction \cite{To}.

\begin{definition}
We say an equivariant oriented algebraic cohomology theory satisfies the K\"unneth isomorphism with respect to $G$ if, for any group $H$ and any smooth $H$-variety $X$, considered as a $G\times H$-variety via the projection $G\times H\to H$, the product map is an isomorphism
\[\calE_{H}(X)\otimes_{\calE(\pt)}\calE_G(\pt)\cong \calE_{G\times H}(X).\]
\end{definition}

\subsection{Morava theories}
\label{sub:Morava}
We will apply specific properties of some topological cohomology theories.   Rather than proving them in the algebraic setup, a task better suited for experts who are interested in doing so, we apply the functor of complex points to the varieties we consider and directly apply a topological cohomology theory to the resulting topological spaces. 

\begin{remark}
The algebraic setting of \S2.1 is a framework for cohomology theories on
pairs of complex algebraic varieties; it includes theories obtained from
topology as follows. If $E$ is a complex-oriented topological ring spectrum,
then
\[
(X,U)\longmapsto \bigoplus_k E^k(X(\bbC),U(\bbC))
\]
is an oriented cohomology theory on $\mathrm{SmOp}$, as recalled in the
topological example in \S2.1. The localization sequence, excision and
homotopy invariance are interpreted on the spaces of complex points; the
complex orientation supplies the Thom classes and the associated Gysin
maps. Thus the results proved in the algebraic axiomatic setting apply to
this topological example when their stated hypotheses, including the
equivariant and localization hypotheses, are satisfied.
\Omit{In Theorem~\ref{thmB} we use this topological construction for Morava
$E$-theory $E_n$. For a $G$-stable closed subset $Z\subseteq X$ of a smooth
$G$-variety, its equivariant cohomology with supports is the Borel equivariant
cohomology of the pair
\[
\calE_G(X)_Z=E_n^*\bigl(EG\times_G X(\bbC),\,
 EG\times_G(X\setminus Z)(\bbC)\bigr),
\]
where $G$ on the right denotes the topological group $G(\bbC)$.
The target theory in Theorem~\ref{thmB} is obtained from
$L_{K(n-2r)}E_n$ by the coefficient extension and finite-dimensional
Borel approximations described in \S\ref{sec:concl}. This use of
topological cohomology does not assert that an arbitrary algebraic
cohomology theory is canonically a topological theory, or that an
algebraic-to-topological comparison map is an isomorphism.}
\end{remark}

The following properties of a formal group law $(\calE,F)$, assumed by Hopkins, Kuhn, and Ravenel in \cite[\S1.3]{HKR}, are referred to as the HKR axioms.
\begin{itemize}
    \item \textbf{Completeness:} The ring \( \calE \) is local with maximal ideal \( \mathfrak{m} \) and is complete in the \( \mathfrak{m} \)-adic topology.
    \item \textbf{Characteristic:} The graded residue field \( \calE/\mathfrak{m} \) has characteristic \( p > 0 \).
    \item \textbf{Non-triviality:} The ring \( p^{-1}\calE \) is non-zero.
    \item \textbf{Height:} The reduction of the formal group law \( F \) modulo \( \mathfrak{m} \) has finite height \( n \) over \( \calE/\mathfrak{m} \) (see \S~\ref{HKR_St} for the definition of height as well as further properties of a formal group law subject to these axioms).
\end{itemize}

Notably, the theories \( E_n \) studied by Hopkins and Miller satisfy the axioms. These theories are associated with formal group laws of height \( n \) and have coefficient ring
\[
E_n^* = W(\mathbb{F}_q)[\![u_1, u_2, \dots, u_{n-1}]\!][u^{\pm 1}]
\]
where \( W(\mathbb{F}_q) \) is the \textit{ring of Witt vectors} over the finite field \( \mathbb{F}_q \), with \( q = p^n \), \( u_1, u_2, \dots, u_{n-1} \) are formal parameters, and 
 \( u \) is an invertible \textit{Bott periodicity element} of degree \( 2 \), meaning \( |u| = 2 \).

This coefficient ring is a \textit{complete local ring} and carries a formal group law of height \( n \). The theory \( E_n \) plays a fundamental role in \textit{chromatic homotopy theory} and is central to the study of structured ring spectra.

When $\calE$ is obtained in this way from a topological theory $E$, such as $E_n$, and extended equivariantly via the Borel construction, we have $\calE_G(X)=E^*(EG\times_G X(\C))$ for a group $G$ and a $G$-variety $X$, and $\calE(X)=E^*(X(\C))$. In particular, $\calE_G(\pt)=E^*(BG)$ and $\calE(\pt)=E^*$; for instance, $\calE_\Lambda(\pt)=E_n^*(B\Lambda)$ for the Morava $E$-theory $\calE=E_n^*$ and a finite group $\Lambda$.

\begin{prop}
    Let $\calE$ be obtained from a topological oriented ring cohomology theory, satisfying the HKR axioms, extended equivariantly via Borel construction. Then, 
    \begin{enumerate}
        \item \cite[Lemma~5.7]{HKR} $\calE$ is Chern-complete with respect to a finite cyclic group. 
        \item \cite[Corollary~5.11]{HKR} $\calE$ satisfies the K\"unneth isomorphism with respect to a finite abelian group. 
    \end{enumerate}
\end{prop}

\subsection{Convolution}\label{subsec:conv}
Let $X_i$ be smooth quasi-projective $H$-varieties for $i=1,2,3$, and let $Z_{12}\subseteq X_1\times X_2$ and $Z_{23}\subseteq X_2\times X_3$ be $H$-stable closed subvarieties, not necessarily smooth. Let $$p_{ij}:X_1\times X_2\times X_3\to X_i\times X_j$$ be the projection to the $i, j$ factors. Denote by $Z_{12}\times_{X_2}Z_{23}$ the fiber product  $p_{12}^{-1}(Z_{12})\times_{(X_1\times X_2\times X_3)}p^{-1}_{23}(Z_{23})$; and define $Z_{12}\circ Z_{23}\subseteq X_1\times X_3$ to be the image of $Z_{12}\times_{X_2}Z_{23}$ under the projection $p_{13}:X_1\times X_2\times X_3\to X_1\times X_3$. Note that in general $Z_{12}\circ Z_{23}$ is not smooth even when both $Z_{12}$ and $Z_{23}$ are.

Let $\calE$ be an equivariant oriented ring cohomology theory.
To simplify notation, we write $\calE_H(Z_{ij})$ for the cohomology with supports $\calE_H(X_i\times X_j)_{Z_{ij}}$.
Similarly, for a closed subvariety $Y$ of $X_i$ which is stable under a subgroup $K\subseteq H$, we write $\calE_K(Y):=\calE_K(X_i)_{Y}$.

Assume that the natural map $Z_{12}\times_{X_2}Z_{23}\to Z_{12}\circ Z_{23}$ is proper.
Then we define $\star:\calE_H(Z_{12})\otimes_{\calE_H(\pt)}\calE_H(Z_{23})\to \calE_H(Z_{12}\circ Z_{23})$ to be the composition of the cross product $\calE_H(Z_{12})\otimes_{\calE_H(\pt)}\calE_H(Z_{23})\to\calE_H(Z_{12}\times Z_{23})$ with the following two maps:
\begin{enumerate}
\item
the pullback $\Delta^!:\calE_H(Z_{12}\times Z_{23})\to \calE_H(Z_{12}\times_{X_2} Z_{23})$,
where $\Delta:X_2\inj X_2\times X_2 $ is the diagonal map
\item
the pushforward $p_{13*}:\calE_H(Z_{12}\times_{X_2} Z_{23})\to \calE_H(Z_{12}\circ Z_{23})$
where we use a smooth compactification $X_2\subseteq \overline{X_2}$ to which the action of $H$ extends, the projective pushforward along $X_1\times \overline{X_2}\times X_3\to X_1\times X_3$, and the excision isomorphism
\[\calE_H(X_1\times \overline{X_2}\times X_3)_{Z_{12}\times_{X_2} Z_{23}}\cong \calE_H(X_1\times X_2\times X_3)_{Z_{12}\times_{X_2} Z_{23}}.\]
Here $Z_{12}\times_{X_2} Z_{23}$ is closed in $X_1\times \overline{X_2}\times X_3$, since it is proper over $X_1\times X_3$.
\end{enumerate}
The following proposition allows us to consider convolution algebras and their representations. The Borel--Moore homology version is \cite[2.7.5]{CG}, and the equivariant $K$-theory version is \cite[5.2.20]{CG}.

\begin{prop}\label{prop:conv_action}  
\begin{enumerate}
\item The map \[\star:\calE_H(Z_{12})\otimes_{\calE_H(\pt)} \calE_H(Z_{23})\to \calE_H(Z_{12}\circ Z_{23})\] 
 is associative in the usual sense. 
\item Suppose $X\to X_0$ is an $H$-equivariant projective morphism. 
Let $X_S$ be the preimage of 
 a closed subvariety $S\subset X_0$.
Let $H_S\subset H$ be a subgroup preserving $S$, so that $H_S$ acts on $X_S$. Let $Z$ be an $H$-stable closed subvariety of $X\times_{X_0}X$. Then, the induced morphism $\calE_H(Z)\otimes \calE_{H_S}(X_S)\to \calE_{H_S}(X_S)$ is well-defined. 
\item In particular, when $Z=X\times_{X_0}X$, the $R$-module homomorphism above induces to a homomorphism of $R$-algebras $\calE_H(Z)\to\End_R(\calE_{H_x}(X_x))$, where $x\in X_0$. Here $R=\calE_H(\pt)$ and $H_x=H_S$ for $S=\{x\}$ (the stabilizer of $x$). 
\end{enumerate}
\end{prop}

\section{Atiyah--Bott formulas}\label{sec:AB}
In this section, we work with an equivariant oriented ring cohomology theory $\calE$. We closely follow the proofs in \cite{L22}. 
\subsection{Bott residue formula and Atiyah--Bott theorem}
The following is the Bott residue formula. 
\begin{theorem}\label{thm:Bott} Let $H\subseteq G$ be a normal subgroup, and let $X$ be a smooth variety with a $G$-action. Then $X^H$ is $G$-stable; assume that $X^H$ is smooth. Let $N$ be the normal bundle of the embedding $i: X^{H}\subset X$. 
Let $\calE_{G}(\pt)\to R$ be a flat ring homomorphism such that the Euler class $e_G(N)$ is invertible in $R\otimes_{\calE_G(\pt)}\calE_G(X^H)$. Then a left inverse of \[i_*:\calE_{G}(X^{H})\otimes_{\calE_{G}(\pt) }R\to \calE_{G}(X)\otimes_{\calE_{G}(\pt) }R\]
is given by $\frac{1}{e_G(N)}i^*$.
\end{theorem}
 In \S\ref{eq:subsecinvert}, we establish several criteria ensuring the invertibility of $e_G(N)$.
\begin{proof}
The composition 
$$ 
\calE_{G}(X^{H})\otimes_{\calE_{G}(\pt) }R \xrightarrow{i_*} 
\calE_{G}(X)\otimes_{\calE_{G}(\pt) }R
\xrightarrow{i^*} \calE_{G}(X^{H})\otimes_{\calE_{G}(\pt) }R
$$ is given by multiplication by the Euler class $e_G(N)$.
By assumption, $e_G(N)$ is invertible in $R\otimes_{\calE_G(\pt)}\calE_G(X^H)$; thus $\frac{1}{e_G(N)} i^*\circ i_*=\id$. 
\end{proof}

Let $X$ be a $G$-variety. For each $x\in X$, let $G_x\subset G$ denote the stabilizer of $x$ in $G$. Let $N_{G, x}$ be the normal closure of $G_x$, that is, the smallest closed normal subgroup of $G$ containing $G_x$. It is the Zariski closure of the subgroup generated by the set
$\{ghg^{-1}\mid g\in G, h\in G_x\}$.
\begin{definition}
Let \(\{V_i\}_{i \in I}\) be a collection of non-trivial irreducible representations of \(G\). Let $Y\subseteq X$ be a $G$-stable locally closed subset. 
We say that \textbf{the collection is annihilating for the $G$-action on $Y$} if  for each $y\in Y$,
there exists some \(i \in I\) with the action of \(G\) on \(V_i\) factoring through the quotient \(G / N_{G, y}\).
\end{definition}

Let \(\{V_i\}_{i \in I}\) be a collection of non-trivial irreducible representations of \(G\). We  write  the multiplicative set generated by \(\{e_G(V_i) \mid i \in I\}\) as  \(S_I \subset \mathcal{E}_G(\pt)\).

The following is the Atiyah--Bott localization theorem. 
\begin{theorem}\label{thm:AB}
Let $X$ be a smooth $G$-variety. We assume that $X$ has a finite stratification by $G$-stable locally closed subsets, that is, a decomposition into finitely many pairwise disjoint $G$-stable locally closed subsets, such that $N_{G, x}$ is constant on each stratum.
\begin{enumerate}
\item Let \(\{V_i\}_{i \in I}\) be a collection of non-trivial irreducible representations of \(G\), which is annihilating for the $G$-action on $X$.
Then
\[
\mathcal{E}_G(X)\bigl[S_I^{-1}\bigr] = 0.
\]
\item
Let $H\subseteq G$ be a normal subgroup. Let \(\{V_i\}_{i \in I}\) be a collection of non-trivial irreducible representations of \(G\) which is annihilating for the $G$-action on $X\setminus X^H$. Then
the extension of support morphism induces an isomorphism on localizations
 \[ \mathcal{E}_{G}(X)_{X^{H}}[S_I^{-1}] \;\xrightarrow{\;\cong\;}\; \mathcal{E}_{G}(X)[S_I^{-1}].\]
In particular, if $X^{H}$ is smooth, so that $\mathcal{E}_{G}(X)_{X^{H}}\cong \mathcal{E}_{G}(X^{H})$ by Proposition~\ref{prop:push}(3),
the pushforward map induces an isomorphism
 \[ i_* : \mathcal{E}_{G}(X^{H})[S_I^{-1}] \;\xrightarrow{\;\cong\;}\; \mathcal{E}_{G}(X)[S_I^{-1}].\]
\end{enumerate}
\end{theorem}
The proof is given in \S~\ref{ProofAB}; a version with supports is stated in Remark~\ref{rmk:ABsupp}. The existence of a stratification as in the theorem is discussed in \S~\ref{subsec:orbitsS}.
Examples of annihilating sets in (2) are given in \S~\ref{subsec:exAnn}.
\subsection{Orbit-type stratification}
\label{subsec:orbitsS}
Let $G$ be an algebraic group acting on an irreducible algebraic variety $X$. Denote by $G_{x}$ the stabilizer of $x\in X$ in $G$.  Denote by $U_x$ and $L_x$ the unipotent radical
and Levi subgroup of $G_{x}$, respectively. 
\begin{theorem}(\cite[Theorem 7.1]{PV94})
\label{thm:PVthm}
$X$ contains a
finite family of nonsingular subvarieties
$
X_1,\ldots,X_n
$
such that:
\begin{enumerate}
    \item
   $
    X=\bigcup_{i=1}^n X_i;
   $

    \item each $X_i$ is open in
   $
    X\setminus \bigcup_{j=1}^{i-1} X_j;
  $

    \item for any $i$ and any points $x,y\in X_i$, the subgroups
    $L_x$ and $L_y$ are conjugate in $G$;

    \item for any $i$ the set
    \[
    \{(x,u)\mid x\in X_i,\; u\in U_x\}
    \]
    is a subvariety of $X_i\times G$ whose projection onto $X_i$ is a
    smooth morphism.
\end{enumerate}
\end{theorem}
For a general group $G$, Theorem~\ref{thm:PVthm} only gives the conjugacy of the Levi subgroups $L_x$ on each stratum, which does not determine the normal closure $N_{G, x}$ of the stabilizer. So, in general, the existence of a stratification as in Theorem~\ref{thm:AB} is an assumption. It is satisfied in the following cases, which include the one used in \S\ref{sec:concl}.
\begin{corollary}\label{cor:strat_diag}
Let $G$ be a diagonalizable group or a finite group, acting on a variety $X$. Then $X$ has a finite stratification by $G$-stable locally closed subsets such that $N_{G, x}$ is constant on each stratum.
\end{corollary}
\begin{proof}
Assume first that $G$ is diagonalizable. Then $N_{G, x}=G_x$, and $G_{gx}=G_x$ for all $g\in G$ and $x\in X$. We claim that the set of subgroups $\{G_x\mid x\in X\}$ is finite. The identity component $G^0$ is a torus, and any closed subgroup of $G^0$ is of the form $T'\times \mu_{d_{1}}\times \cdots \times\mu_{d_m}$, where $T'$ is a torus and $\mu_{d_i}$ is the group of $d_i$-th roots of unity. In particular, such a subgroup has trivial unipotent radical and is its own Levi subgroup. The torus $G^0$ preserves each irreducible component of $X$. Applying Theorem~\ref{thm:PVthm} to the action of $G^0$ on the irreducible components of $X$, and using that conjugate subgroups of $G^0$ are equal, we see that the set $\{G_x\cap G^0\mid x\in X\}$ is finite. Let $K_0$ be a subgroup in this set, and let $x\in X$ with $G_x\cap G^0=K_0$. Then $G_x/K_0$ embeds into the finite group $G/G^0$, so it is contained in the subgroup of the elements of $G/K_0$ whose order divides $|G/G^0|$. This subgroup is finite, as $G/K_0$ is diagonalizable. Hence there are finitely many possibilities for $G_x$, which proves the claim. For a subgroup $K$ in $\{G_x\mid x\in X\}$, the set
\[
X_K:=\{x\in X\mid G_x=K\}=X^K\setminus\bigcup_{K'\supsetneq K}X^{K'},
\]
where $K'$ runs over the finitely many stabilizers which strictly contain $K$, is $G$-stable and locally closed in $X$, and $X=\bigsqcup_{K}X_K$ is the required stratification.

Assume now that $G$ is finite. For a subgroup $K$ of $G$, let $X_{(K)}$ be the set of points of $X$ whose stabilizer is conjugate to $K$. It is $G$-stable, and it is the difference of the closed subsets $\bigcup_{g\in G}X^{gKg^{-1}}$ and $\bigcup_{K'}X^{K'}$, where \(K'\) ranges over the subgroups \(K'\leq G\) such that there exists $g\in G$ with $gKg^{-1}\subsetneq K'$; hence it is locally closed. For every $x\in X_{(K)}$, the subgroup $N_{G, x}$ is the normal closure of $K$. So $X=\bigsqcup_{(K)}X_{(K)}$, where $(K)$ runs over the conjugacy classes of subgroups of $G$, is the required stratification.
\end{proof}

We recall a version of Thomason's generic slice theorem, to be used in \S~\ref{ProofAB}. Following \cite[\S1]{L22}, let $B$ be a Noetherian separated base scheme of finite Krull dimension, and let $G$ be a linear algebraic group scheme over $B$ which is flat over $B$; in this paper, $B=\Spec \bbC$. We denote by $\Sch/B$ the category of quasi-projective $B$-schemes, and by $\Sch_G/B$ the category of quasi-projective $B$-schemes $X$ with a $G$-action which admit a $G$-equivariant locally closed immersion into the projectivization $\PP(V)$ of a vector bundle $V$ on $B$ with a $G$-action.
\begin{definition}
Let $X \in \Sch_G/B$. A morphism $q : X \to X/G$ in $\Sch/B$, where $G$ acts trivially on $X/G$, is called a \emph{geometric quotient} if:

\begin{enumerate}
  \item $q$ represents the quotient as an fppf sheaf (in particular, $q$ is a categorical quotient in $\Sch/B$),
  \item and each geometric fiber of $q$ is a single orbit, after passing to the associated reduced closed subscheme.
\end{enumerate}

\end{definition}

\begin{prop}\label{prop:strat}
 \cite[Proposition~1.1(1)]{L22} 
  Let $X\in\Sch_G/B$ be reduced. There is a decomposition of $X$ into locally closed reduced $G$-stable subschemes 
$
    X = \bigsqcup_{i=1}^r X_i,
$
  such that for each $i$ the quotient 
  \[
    q_i \colon X_i \to X_i/G
  \]
  (as an fppf sheaf) exists, with $X_i/G \in \Sch/B$.  Moreover $X_i \to X_i/G$ is a geometric quotient as well.  If $G$ is smooth over $B$, then we may take the decomposition as above with each $q_i$ smooth.
  
When, moreover, $B$ is the spectrum of a perfect field, we can further assume that each $X_i/G$ is smooth.
\end{prop}
\begin{proof}
The first part is word-for-word  \cite[Proposition~1.1(1)]{L22}. The second part follows from the fact that any reduced scheme over a perfect field is generically smooth. 
\end{proof}

\subsection{Examples of annihilating sets}
\label{subsec:exAnn}
We discuss the existence of a collection of non-trivial irreducible representations of $G$ which is annihilating for the $G$-action on $X \setminus X^H$ as in Theorem \ref{thm:AB} (2). 

\begin{lemma}\label{lem:ann}
Let $H\subset G$ be a normal subgroup. 
\begin{enumerate}
\item Assume the $H$-action on $X$ factors through a quotient group $A$. Let   \(\{V_i\}_{i \in I}\)  be a collection of non-trivial irreducible $A$-representations, considered as $H$-representations via the projection $H\surj A$. If the collection is annihilating for the $A$-action on an $H$-stable locally closed subset $Y\subseteq X$, then it is annihilating for the $H$-action on $Y$.
\item Let $A$ be an abelian group acting on $Y$. Then the set of all non-trivial irreducible $A$-characters is annihilating for the $A$-action on $Y\setminus Y^A$. 
\end{enumerate}
\end{lemma}
\begin{proof}
(1) Let $\pi: H\surj A$ be the projection. Since the action of $H$ on $Y$ factors through $A$, we have $\pi^{-1}(A_y)=H_y$ for any $y\in Y$. We also have $\ker(\pi)\subset H_y$. As $N_{H, y}$ is the smallest closed normal subgroup containing $H_y$ and the preimage of a closed normal subgroup is closed and normal, we have $\pi^{-1}(N_{A, y})=N_{H, y}$, for any $y\in Y$. This gives the projection $H/N_{H, y}\surj A/N_{A, y}$ and (1) follows.

(2) 
For any point \(y \in Y \setminus Y^A\), there exists an element \(a \in A\) such that \(ay \neq y\). Hence \(a \notin A_y\). Since $A$ is abelian, $A_y$ is normal in $A$; thus $A_y=N_{A, y}$. 
Therefore, \(A / N_{A, y}\) is a nontrivial diagonalizable group, and hence admits a nontrivial character. 





\end{proof}

\begin{lemma}\label{lem:annH}
Assume the $G$-variety $X$ has a finite stratification by $G$-stable locally closed subsets such that $G_x$ is normal in $G$ and constant on each stratum.
Let $H\subseteq G$ be a normal subgroup. Then there exists a finite collection \(\{V_\xi\}\) of irreducible representations of $G$ with $V_\xi^H=0$, which is annihilating for the $G$-action on $X\setminus X^H$. In particular, the representations $V_\xi$ are non-trivial.
\end{lemma}
\begin{proof}
Note that if $H\subseteq G$ is a normal subgroup, then $X^H$ is $G$-stable.

Let $Y$ be a stratum which is not contained in $X^H$, and denote by $N=G_y$ the stabilizer of $y\in Y$.  We have $Y\cap X^H=\emptyset$, since $N$ is constant on $Y$. The action of $G/N$ on $Y$ induces an action of $H/(N\cap H)\cong NH/N$, and the action is free. Since $Y$ is not contained in $X^H$, the group $NH/N$ is non-trivial.
Let $V_{\xi}$ be an irreducible representation of $G/N$ on which the subgroup $NH/N$ acts non-trivially, and let $\xi$ be a non-trivial irreducible subrepresentation of the restriction of $V_\xi$ to $NH/N$. Such a representation $V_\xi$ exists: a faithful finite-dimensional representation of $G/N$ is a direct sum of irreducible representations, as $G/N$ is reductive, and the non-trivial group $NH/N$ acts non-trivially on at least one of them. (Alternatively, starting from a non-trivial irreducible representation $\xi$ of $NH/N$, one can take for $V_\xi$ an irreducible $G/N$-subrepresentation of the representation induced from $\xi$.) We regard $V_\xi$ as a representation of $G$. Since $NH/N$ is a normal subgroup of $G/N$, the subspace $V_\xi^H$ of $H$-invariants is $G$-stable. As $V_\xi$ is $G$-irreducible and $H$ acts non-trivially on it, we get $V_\xi^H=0$.
The collection \(\{V_\xi\}\), where $Y$ runs over the strata which are not contained in $X^H$, is annihilating for the $G$-action on $X\setminus X^H$.
\end{proof}
\begin{example}
If $G$ is abelian, the collection \(\{V_\xi\}\) can be chosen as all the irreducible summands of $\oplus_{\xi\neq 0}\Hom_H(\xi,\calO(G))$. On the level of characters, there is a surjective map $\Hom(G/N, \C^*)\surj \Hom(H/(N\cap H), \C^*)$ as $G$ is abelian (hence diagonalizable). Thus, there exists a non-trivial character of $G/N$ whose restriction to $H$ is non-trivial. 

If, furthermore, $G=H\times H'$, the choice above is equivalent to $\{\xi\boxtimes\lambda\mid \xi\neq 0, \lambda\in \Hom(H', \C^*)\}$, since every $G$-character whose restriction to $H$ is non-trivial is of the form $\xi\boxtimes\lambda$ with $\xi\neq 0$. 
\end{example}

\subsection{Proof of Theorem \ref{thm:AB}}\label{ProofAB}
In this section, we prove Theorem \ref{thm:AB} with the assumption that $X\in\Sch_G/B$ for $B=\Spec\bbC$ (\S\ref{subsec:orbitsS}) and $X$ is $G$-quasi-projective. 
\begin{lemma}\label{lemm:one stratum}
Let $X$ be a smooth $G$-variety. Let $Z\subseteq X$ be a $G$-stable, smooth closed subscheme of $X$.
Assume $Z/G$ is smooth, with a smooth geometric quotient map $q:Z\to Z/G$. Let $V$ be a non-zero representation of $G$. Assume that the $G$-equivariant vector bundle $V\times Z$ descends to a vector bundle $\calV$ on $Z/G$, i.e.\ $q^*\calV\cong Z\times V$ as $G$-equivariant bundles, and that $\calV$ is isomorphic to the trivial vector bundle on $Z/G$. 
Then, $e_{G}(V)$ acts by zero on $\calE_{G}(X)_{Z}$.
\end{lemma}
 
\begin{proof}
    We use Lemma~\ref{lem:module_Thom}, and notice that the pullback map $\calE(Z/G)\to \calE_G(Z)$ is a ring homomorphism, and hence sends $0=e(\calV)$ to $e_{G}(V)$ which is forced to be zero. By Lemma~\ref{lem:module_Thom}, $\calE_{G}(X)_Z$ is a module over the ring $\calE_G(Z)$. Thus, the action of the zero element $e_{G}(V)$ is then zero. 
\end{proof}

\begin{lemma}\label{lem:stabliser_strat}
Let $G$ act on $X$, and let
\(N \subset G\) be a closed normal subgroup. Assume the quotient map $q_N:X\to X/N$ is flat, which is a geometric quotient, with $X/N$ a scheme, and that the induced action of \(G/N\) on \(X/N\) is free, in the sense that the quotient $X/G:=(X/N)/(G/N)$ exists as a scheme and $X/N\to X/G$ is a $G/N$-torsor. (In particular, the map $q_G: X\to X/G$ is flat.) For any representation \(V\) of \(G/N\), let $
\mathcal{V} = (X/N) \times_{G/N} V$
denote the associated vector bundle on  $X/G$.
Then \(\mathcal{V}\) has the following properties:
\begin{enumerate}
\item There exists a finite filtration $X/G=Z'_1\supset Z'_2\supset \cdots\supset Z'_{m+1}=\emptyset$ by closed subsets such that \(\mathcal{V}\) is trivial on each stratum $U'_i:=Z'_i\setminus Z'_{i+1}$.
\item The $G$-equivariant bundle \(X \times V\) descends to $\calV$ on \(X/G\). That is, under the quotient map \(q_G : X \to X/G\), the pullback bundle \(q_G^* \mathcal{V}\) is isomorphic to the trivial bundle \(X \times V\) as $G$-equivariant bundles.
\item If $X$ is reduced, the filtration in (1) can be chosen so that, in addition, each stratum $U'_i$, with its reduced structure, is smooth. Moreover, in this case, $U_i:=q_G^{-1}(U'_i)$ is a smooth $G$-stable locally closed subscheme of $X$, and $q_G: U_i\to U'_i$ is a smooth geometric quotient.
\end{enumerate}
\end{lemma}
We note that a filtration of $X/G$ by closed subsets $Z'_i$ is equivalent to a filtration of $X$ by the $G$-stable closed subsets $Z_i:=q_G^{-1}(Z'_i)$, with strata $Z_i\setminus Z_{i+1}=q_G^{-1}(U'_i)$.
\begin{proof}
(1) The vector bundle $\calV$ is locally trivial in the Zariski topology of $X/G$. Put $Z'_1:=X/G$. If $Z'_i\neq\emptyset$ has been constructed, choose a non-empty open subset $U'_i\subseteq Z'_i$ such that $\calV|_{U'_i}$ is trivial, and put $Z'_{i+1}:=Z'_i\setminus U'_i$, which is a closed subset of $X/G$. By the Noetherian property, we have $Z'_{m+1}=\emptyset$ for some $m$.

(2)
    The second statement follows from the fact that $\calV$ is $(X/N)\times_{G/N} V$ and hence becomes the product $(X/N)\times V$ after pulling back to $X/N$. Thus, the bundle $q_{G}^*\calV$ is trivial along the pullback $q_G: X\to X/N\to X/G$.

(3) Assume that $X$ is reduced. Since $q_G$ is flat and surjective, $X/G$ is reduced as well. We give the closed subsets $Z'_i$ their reduced structures. As $\bbC$ is perfect, the smooth locus of each non-empty $Z'_i$ is open and dense; so, in the proof of (1), we may choose $U'_i$ to be smooth in addition. Next, we claim that $q_G$ is smooth. Indeed, since $q_N$ represents the quotient by $N$ as an fppf sheaf, the morphism $N\times X\to X\times_{X/N}X$, $(n, x)\mapsto (nx, x)$, is an epimorphism of fppf sheaves. Hence each fiber of $q_N$ over a closed point is reduced and homogeneous under $N$, and therefore smooth. As $q_N$ is flat, it is smooth. The morphism $X/N\to X/G$ is smooth, being a torsor under the smooth group $G/N$. Therefore $q_G$ is smooth, and so is its base change $U_i=q_G^{-1}(U'_i)\to U'_i$; in particular, $U_i$ is smooth. Finally, the property of representing the quotient as an fppf sheaf, and the property that the geometric fibers are single orbits, are stable under the base change along $U'_i\to X/G$; so $q_G: U_i\to U'_i$ is a geometric quotient.
\end{proof}

The next lemma shows that, after passing to a suitable filtration, the assumptions of Lemma~\ref{lem:stabliser_strat} are satisfied.
\begin{lemma}\label{lem:quot_strata}
Let $Y\in\Sch_G/B$ be reduced, where $B=\Spec \bbC$, and let $N\subseteq G$ be a closed normal subgroup such that $G_y\subseteq N$ for every $y\in Y$.
\begin{enumerate}
\item Assume that $Y$ admits a smooth geometric quotient $q: Y\to Y/G$ with $Y/G\in \Sch/B$. Then the quotient $Y/N$, as an fppf sheaf, is a scheme, the map $q_N: Y\to Y/N$ is a flat geometric quotient, and the induced map $Y/N\to Y/G$ is a $G/N$-torsor. That is, $Y$ satisfies the assumptions of Lemma~\ref{lem:stabliser_strat}.
\item In general, there is a finite filtration $Y=Y^{(1)}\supset Y^{(2)}\supset\cdots\supset Y^{(l+1)}=\emptyset$ by $G$-stable closed subsets such that each $Y^{(b)}\setminus Y^{(b+1)}$, with its reduced structure, satisfies the assumption of (1).
\end{enumerate}
\end{lemma}
\begin{proof}
(1) Consider the morphism
\[
\Psi: G\times Y\to Y\times_{Y/G} Y, \qquad (g, y)\mapsto (gy, y),
\]
of schemes over $Y$, where $Y\times_{Y/G}Y$ is a $Y$-scheme via the second projection. Both $G\times Y$ and $Y\times_{Y/G}Y$ are smooth over $Y$, the latter because $q$ is smooth. Let $y\in Y$ be a closed point. The fiber of $Y\times_{Y/G}Y$ over $y$ is $q^{-1}(q(y))$, which is smooth, as $q$ is smooth, and whose underlying set is the orbit $G\cdot y$, as $q$ is a geometric quotient. The restriction of $\Psi$ to the fibers over $y$ is therefore the orbit map $G\to G\cdot y$, $g\mapsto gy$, which is smooth and surjective, as we work in characteristic zero. By the fiberwise criterion of flatness \cite[Th\'eor\`eme~11.3.10]{EGAIV3}, $\Psi$ is flat at every closed point of $G\times Y$. As the flat locus is open, $\Psi$ is flat, and hence smooth and surjective.

Let $\Delta: Y\to Y\times_{Y/G}Y$ be the diagonal morphism, and let $S:=\Psi^{-1}(\Delta(Y))\subseteq G\times Y$ be the preimage of $\Delta(Y)$ under $\Psi$; this is the stabilizer group scheme.
Then $S\to Y$ is a base change of $\Psi$, hence smooth. As $Y$ is reduced, so is $S$. The closed points of $S$ are the pairs $(g, y)$ with $g\in G_y\subseteq N$. Therefore $S$ is contained in the closed subscheme $N\times Y$ of $G\times Y$.

Let $P:=Y/N$ be the quotient as an fppf sheaf. The group $G/N$ acts on $P$, and $q$ induces a morphism of sheaves $P\to Y/G$. We claim that $P$ is a $G/N$-torsor over $Y/G$ for the fppf topology. First, $P\to Y/G$ is an epimorphism, since $q$ is. Second, if two sections $p_1$, $p_2$ of $P$ have the same image in $Y/G$, then, locally for the fppf topology, they lift to sections $y_1$, $y_2$ of $Y$ with $y_1=gy_2$ for a section $g$ of $G$, because $Y/G$ is the quotient of $Y$ by $G$; hence $p_1=\bar{g}p_2$, where $\bar{g}$ is the image of $g$ in $G/N$. Third, the action of $G/N$ on $P$ is free: if $\bar{g}p=p$ for a section $\bar{g}$ of $G/N$ and a section $p$ of $P$, then, locally, $\bar{g}$ and $p$ lift to sections $g$ of $G$ and $y$ of $Y$ with $gy=ny$ for a section $n$ of $N$. Thus $(n^{-1}g, y)$ is a section of $S\subseteq N\times Y$, so that $g$ is a section of $N$, and $\bar{g}=1$. This proves the claim.

Since $G/N$ is affine, the torsor $P$ is representable by a scheme which is affine over $Y/G$, by descent for affine morphisms (see \cite[III, Theorem~4.3]{Mi80}). In particular, $P\in\Sch/B$, and $P\to Y/G$ is smooth, as $G/N$ is smooth. By construction, $q_N: Y\to P$ represents the quotient of $Y$ by $N$ as an fppf sheaf, and its geometric fibers are single $N$-orbits. It remains to show that $q_N$ is flat. Both $Y$ and $P$ are smooth over $Y/G$. Over a closed point $q(y)$ of $Y/G$, the fiber of $P$ is isomorphic to $G/N$, and $q_N$ restricts to the $G$-equivariant morphism $G\cdot y\cong G/G_y\to G/N$, which is flat. Hence $q_N$ is flat, again by the fiberwise criterion of flatness.

(2) By Proposition~\ref{prop:strat}, every non-empty $G$-stable closed subset $C$ of $Y$, with its reduced structure, has a finite decomposition into $G$-stable locally closed reduced subschemes $C_a$ which admit smooth geometric quotients $q_a: C_a\to C_a/G$ with $C_a/G\in\Sch/B$. Since $C$ is Noetherian, for some $a$ the interior $U_C$ of $C_a$ in $C$ is non-empty. It is $G$-stable and open in $C_a$, and $q_a: U_C\to q_a(U_C)$ is again a smooth geometric quotient, where $q_a(U_C)$ is open in $C_a/G$. Now put $Y^{(1)}:=Y$ and $Y^{(b+1)}:=Y^{(b)}\setminus U_{Y^{(b)}}$. By the Noetherian property, $Y^{(l+1)}=\emptyset$ for some $l$.
\end{proof}

\begin{lemma}\label{lem:nilp}
Let $M\in\Sch_G/B$ be a smooth $G$-variety, where $B=\Spec \bbC$. Let $N\subseteq G$ be a closed normal subgroup, let $Y\subseteq M$ be a $G$-stable closed subset such that $G_y\subseteq N$ for every $y\in Y$, and let $V$ be a non-zero representation of $G/N$. Then the Euler class $e_G(V)$ acts nilpotently on $\calE_G(M)_Y$.
\end{lemma}
\begin{proof}
For an $R$-module $M'$, we say that an element $r\in R$ is a nilpotent operator on $M'$ if $r^n$ acts by zero on $M'$ for some $n\in \N$. Note that, if $r\in R$ is a nilpotent operator on $M'$, then $r$ is a nilpotent operator on any sub-module and quotient module of $M'$. Also, if $r$ is a nilpotent operator on two modules $M_1, M_2$, then, $r$ is a nilpotent operator on any extension of $M_1, M_2$. Hence, for any exact sequence $M_1\to M'\to M_2$, an operator $r$ being nilpotent on $M_1, M_2$ implies the nilpotency on $M'$.

By Lemma~\ref{lem:quot_strata}(2), and by Lemma~\ref{lem:stabliser_strat} applied to each stratum of the filtration of Lemma~\ref{lem:quot_strata}(2), there is a finite filtration $Y=Z_1\supset Z_2\supset\cdots\supset Z_{m+1}=\emptyset$ by $G$-stable closed subsets with the following properties: each stratum $Z_k\setminus Z_{k+1}$, with its reduced structure, is smooth; it admits a smooth geometric quotient $(Z_k\setminus Z_{k+1})/G$, which is smooth; and the $G$-equivariant bundle $V\times (Z_k\setminus Z_{k+1})$ descends to a trivial vector bundle on $(Z_k\setminus Z_{k+1})/G$. Here we use that, if $U$ is a stratum of the filtration of Lemma~\ref{lem:quot_strata}(2), which is open in some $Y^{(b)}$, and $Z\subseteq U$ is closed in $U$, then $Z\cup Y^{(b+1)}$ is closed in $Y$.
Now $Z_{k}\setminus Z_{k+1}$ is a closed subscheme of the smooth $G$-variety $M\setminus Z_{k+1}$ which satisfies the assumptions of Lemma \ref{lemm:one stratum}, so $e_G(V)$ acts by zero on $\calE_{G}(M\setminus Z_{k+1})_{Z_{k} \setminus Z_{k+1}}$.
The localization sequence in Proposition~\ref{prop:seq} gives the exact sequence
\[
\calE_{G}(M)_{Z_{k+1}}\to \calE_G(M)_{Z_{k}}\to \calE_{G}(M\setminus Z_{k+1})_{Z_{k} \setminus Z_{k+1}}.
\]
We have $\calE_{G}(M)_{Z_{m+1}}=0$.
By decreasing induction on $k$, we may assume that $e_G(V)$ acts nilpotently on $\calE_G(M)_{Z_{k+1}}$. The exact sequence then shows that $e_G(V)$ acts nilpotently on $\calE_G(M)_{Z_{k}}$.
Therefore, for each $k$, $e_G(V)$ acts nilpotently on $\calE_{G}(M)_{Z_k}$. In the special case $k=1$, we have  $\calE_{G}(M)_{Z_1}=\calE_{G}(M)_Y$.
\end{proof}

\begin{proof}[Proof of Theorem \ref{thm:AB}]
(1) We prove the following more general statement, with supports. Let $Z\subseteq X$ be a $G$-stable closed subset, and assume that the collection \(\{V_i\}_{i \in I}\) is annihilating for the $G$-action on $Z$. Then
\begin{equation}\tag{$\dagger$}\label{eq:ABsupp}
\calE_G(X)_Z\bigl[S_I^{-1}\bigr]=0.
\end{equation}
The statement (1) is the case $Z=X$.

Let $X=\bigsqcup_j X_j$ be the given stratification, and let $N_j$ denote the subgroup $N_{G, x}$ for $x\in X_j$. First, there is a filtration $Z=Z_1\supset Z_2\supset \cdots\supset Z_{m+1}=\emptyset$ by $G$-stable closed subsets such that each stratum $Z_k\setminus Z_{k+1}$ is non-empty and contained in a single $X_{j(k)}$. Indeed, if $Z_k\neq\emptyset$ has been constructed, then, as $Z_k$ is Noetherian, for some $j$ the interior of $X_j\cap Z_k$ in $Z_k$ is non-empty. This interior is $G$-stable, and we let $Z_{k+1}$ be its complement in $Z_k$. By the Noetherian property, the process stops.

Fix $k$, and write $N:=N_{j(k)}$. Since the collection is annihilating for the $G$-action on $Z$, there is an index $i_k\in I$ such that $V_{i_k}$ is a representation of $G/N$. Every point $y$ of $Z_k\setminus Z_{k+1}$ satisfies $G_y\subseteq N_{G, y}=N$. So Lemma~\ref{lem:nilp}, applied to the closed subset $Z_k\setminus Z_{k+1}$ of the smooth $G$-variety $X\setminus Z_{k+1}$, shows that $e_G(V_{i_k})$ acts nilpotently on $\calE_G(X\setminus Z_{k+1})_{Z_k\setminus Z_{k+1}}$.

Consider the element $e:=\prod_{k=1}^m e_G(V_{i_k})$ of $S_I$. It acts nilpotently on $\calE_G(X\setminus Z_{k+1})_{Z_k\setminus Z_{k+1}}$ for every $k$. By the exact sequences
\[
\calE_{G}(X)_{Z_{k+1}}\to \calE_G(X)_{Z_{k}}\to \calE_{G}(X\setminus Z_{k+1})_{Z_{k} \setminus Z_{k+1}}
\]
of Proposition~\ref{prop:seq}, and by decreasing induction on $k$, as in the proof of Lemma~\ref{lem:nilp}, the element $e$ acts nilpotently on $\calE_G(X)_{Z_k}$ for every $k$; in particular, it acts nilpotently on $\calE_G(X)_Z$. Since $e\in S_I$, this proves \eqref{eq:ABsupp}.

(2) The open subset $X\setminus X^H$ is a smooth $G$-variety, to which the given stratification of $X$ restricts. By (1), applied to $X\setminus X^H$, we have
\[
\mathcal{E}_{G}(X \setminus X^H)[S_I^{-1}] = 0,
\]
so, by the localization sequence
\[
\calE_G(X\setminus X^H)\xrightarrow{\partial}\calE_G(X)_{X^H}\to \calE_G(X)\to \calE_G(X\setminus X^H),
\]
the extension of support morphism is an isomorphism after localization. When $X^H$ is smooth, Proposition~\ref{prop:push}(3) identifies the support extension morphism with the proper pushforward.
 \end{proof}

\begin{remark}\label{rmk:ABsupp}
The proof shows the following version of Theorem~\ref{thm:AB} with supports. Let $X$ be as in the theorem, let $Z\subseteq X$ be a $G$-stable closed subset, and let \(\{V_i\}_{i \in I}\) be a collection of non-trivial irreducible representations of \(G\).
\begin{enumerate}
\item If the collection is annihilating for the $G$-action on $Z$, then $\calE_G(X)_Z\bigl[S_I^{-1}\bigr]=0$; this is \eqref{eq:ABsupp}.
\item Let $H\subseteq G$ be a normal subgroup, and write $Z^H:=Z\cap X^H$. If the collection is annihilating for the $G$-action on $Z\setminus Z^H$, then the extension of support morphism induces an isomorphism
\[
\calE_G(X)_{Z^H}\bigl[S_I^{-1}\bigr]\;\xrightarrow{\;\cong\;}\;\calE_G(X)_Z\bigl[S_I^{-1}\bigr].
\]
Indeed, by (1), applied to the closed subset $Z\setminus Z^H$ of the smooth $G$-variety $X\setminus Z^H$, we have $\calE_G(X\setminus Z^H)_{Z\setminus Z^H}[S_I^{-1}]=0$, and the claim follows from the exact sequence of Proposition~\ref{prop:seq}(2) for $Z^H\subseteq Z$.
\end{enumerate}
If $X^H$ is smooth, then $\calE_G(X)_{Z^H}$ is identified with $\calE_G(X^H)_{Z^H}$ by the Thom isomorphism with supports, and (2) says that the pushforward $i_*: \calE_G(X^H)_{Z^H}[S_I^{-1}]\to \calE_G(X)_Z[S_I^{-1}]$ is an isomorphism. This is the form which is used for the Steinberg varieties in \S\ref{sec:concl}.
\end{remark}

\subsection{Generic representations}

\begin{definition}\label{def:Mult_Bundle}
Let $E \to Y$ be a $G$-equivariant vector bundle, and let $H \subset G$ be a subgroup acting trivially on $Y$. For each irreducible representation $V_\chi$ of $H$, define the corresponding multiplicity bundle by
$
E_\chi := \Hom_H(V_\chi, E).
$
\end{definition}

\begin{lemma} \label{lem: clifford}
In the setting of Definition~\ref{def:Mult_Bundle}, assume that $G$ is abelian. 
We assume further that $Y$ has a stratification so that $N_{G, y}=G_y$ is constant on each stratum; such a stratification exists by Corollary~\ref{cor:strat_diag}. 
Then, 
\begin{enumerate}
\item
there is a $G$-equivariant isomorphism
\[
E\cong  
\oplus_{\chi\in \Hom(H, \C^*)} E_{\chi}\otimes \tilde{\chi},  
\]
where $\tilde{\chi}$ is a character of $G$ that restricts to $\chi$ on $H$. 
\item For each $\chi\in \Hom(H, \C^*)$, there exists a stratification 
$
Y = \sqcup_i Y_i,
$
such that on each stratum $Y_i$, there is a $G$-equivariant isomorphism
\[
E_\chi \otimes \tilde{\chi} \;\cong\; 
\bigoplus_{\lambda \in \Hom(G/H,\C^*)} 
(\lambda^{\oplus n_{\lambda}}\otimes \tilde{\chi}) ,
\] for some multiplicities $n_{\lambda} \in \N$. 
\end{enumerate}
\end{lemma}
\begin{proof}
For (1): For any character $\chi\in \Hom(H, \C^*)$ of $H$, let 
$\tilde{\chi}\in \Hom(G, \C^*)$ be any character of $G$, such that $\tilde{\chi}\mapsto \chi$ under the restriction $\Hom(G, \C^*)\surj \Hom(H, \C^*)$. 
Let $V_{\tilde{\chi}}$ be the irreducible representation  of $G$ corresponding to $\tilde{\chi}$. As $G$ is abelian, we have $\Res^G_{H}V_{\tilde{\chi}}=V_{\chi}$. 

The evaluation map 
$
\Hom_{\calO}(V_{\tilde{\chi}}, E)\otimes V_{\tilde{\chi}}\to E
$ is $G$-equivariant, where $G$ acts on $\Hom_{\calO}(V_{\tilde{\chi}}, E)$ by conjugation $f\mapsto gfg^{-1}$: 
\[
V_{\tilde{\chi}}
\xrightarrow{g^{-1}} V_{\tilde{\chi}}
\xrightarrow{f}
E
\xrightarrow{g}
E. 
\]
It is straightforward to verify that, if $f$ is $H$-equivariant, then so is $gfg^{-1}$. That is, 
we have the following commutative diagram
\[
\xymatrix{
V_{\tilde{\chi}}\ar[d]^{h} 
\ar[r]^{g^{-1}}  & V_{\tilde{\chi}}
\ar[r]^{f} \ar[d]^{g^{-1}hg}&
E
\ar[r]^{g} \ar[d]^{g^{-1}hg}&
E\ar[d]^{h}\\
V_{\tilde{\chi}} 
\ar[r]^{g^{-1}}  & V_{\tilde{\chi}}
\ar[r]^{f} &
E
\ar[r]^{g} &
E\\
}
\]
This gives a $G$-equivariant isomorphism
\[
E\cong \oplus_{\chi\in \Hom(H, \C^*)} \Hom_H(V_{\tilde{\chi}}, E)\otimes V_{\tilde{\chi}}\cong 
\oplus_{\chi\in \Hom(H, \C^*)} E_{\chi}\otimes V_{\tilde{\chi}}
\]

For (2): Note that for $E_{\chi}\otimes V_{\tilde{\chi}}$, $G$ acts on $V_{\tilde{\chi}}$ via $\tilde{\chi}$, and the $G$-action on $E_{\chi}$ factors through $G/H$. Thus, $E_{\chi}$ is a $G/H$-equivariant vector bundle on $Y$. 

Case (2a): $G':=G/H$ acts freely on $Y$. 
Then, any $G'$-equivariant vector bundle $E_{\chi}$ on $Y$ is equivalent to a vector bundle $E_{\chi}/G'$ on the scheme $Y/G'$. Thus, there exists an open subset $U\subset Y/G'$, such that $(E_{\chi}/G')|_{U}\cong U\times F$ is trivial, with fiber $F$. Pulling back along the quotient map $Y\to Y/G'$, there exists an open, $G'$-stable subset $\tilde{U}\subset Y$, such that $E_{\chi}|_{\tilde{U}}\cong \tilde{U}\times F$. 
Then, $F$ has a trivial action by $G'$. Thus, on the stratum $\tilde{U}$, we have
\[
(E_{\chi}\otimes \tilde{\chi})|_{\tilde{U}}\cong \tilde{\chi}^{\oplus rk(E_\chi)}.   
\]

Case (2b): $G':=G/H$ does not act freely on $Y$. 
There exists a stratification of $Y$ such that the stabilizer group $N$ is constant on each stratum. Without loss of generality, we assume $Y$ is one stratum. 
We then have $H\subset N\subset G$, such that $N$ acts on $Y$ trivially, and $G/N$ acts on $Y$ freely. 
Write $N':=N/H$, and we have $N'\subset G'$, with $G'/N'\cong G/N$. 
The vector bundle $E_\chi$ is $G'$-equivariant. By (1), we have a $G'$-equivariant isomorphism 
\[
E_{\chi}\cong \oplus_{\lambda\in \Hom(N', \C^*)} E_{\chi, \lambda}\otimes \tilde{\lambda}, 
\]
where $\tilde{\lambda}$ is a character of $G'$, and $E_{\chi, \lambda}=\Hom_{N'}(V_{\lambda}, E_\chi)$. 
By Case (2a) for the subgroup $N'$ in $G'$, there exists a stratification of $Y$, such that, on each stratum, we have
\[
E_{\chi, \lambda}\otimes \tilde{\lambda}=\tilde \lambda ^{\oplus {rk(E_{\chi, \lambda})}}.
\]
Therefore, on each stratum, we have
\[
E_\chi \otimes \tilde{\chi} 
\cong (\oplus_{\lambda\in \Hom(N', \C^*)} E_{\chi, \lambda}\otimes \tilde{\lambda})\otimes \tilde{\chi}
\cong \oplus_{\lambda\in \Hom(N', \C^*)} \tilde \lambda ^{\oplus {rk(E_{\chi, \lambda})}}\otimes \tilde{\chi}. 
\]

\end{proof}

\subsection{Invertibility of $e_G(N)$}\label{eq:subsecinvert}
The following are direct consequences of Theorem~\ref{thm:AB}.

Let $G$ be a group, and define the following set
\begin{equation}
S_{G}:=\{e_{G}(V)\mid \text{$V$ non-trivial, irreducible representation of $G$}\} \subset \calE_{G}(\pt). 
\end{equation}

\begin{corollary} \label{cor:abelian_invertible}
In the setting of Definition~\ref{def:Mult_Bundle}, let $G$ be abelian and $H \subset G$ a subgroup (not necessarily split), and assume that $Y$ is smooth. Assume that the multiplicity bundle $E_{\chi=\triv}$ of $H$ is $0$.
Let $\calE_G(\pt) \to R$ be a flat homomorphism such that all the elements in $S_G$ are invertible. Then $e_G(E)$ is invertible in $R\otimes_{\calE_G(\pt)}\calE_G(Y)$.
\end{corollary}
\begin{proof}
Since $G$ is diagonalizable, the fixed-point locus $Y^G$ is smooth, and $Y$ has a finite stratification by $G$-stable locally closed subsets such that $N_{G, y}=G_y$ is constant on each stratum (Corollary~\ref{cor:strat_diag}). By Lemma~\ref{lem:ann}(2), the set of all non-trivial characters of $G$ is annihilating for the $G$-action on $Y\setminus Y^G$; indeed, any point not fixed by all of $G$ has a stabilizer that is a proper normal subgroup, whose quotient group admits at least one non-trivial character. The corresponding multiplicative set is generated by $S_G$, whose elements are invertible in $R$. Hence, using Theorem~\ref{thm:AB} (2), over $R$, the inclusion $i: Y^G \hookrightarrow Y$ induces an isomorphism
\begin{equation}\label{eq:isomcor}
i_*: \calE_G(Y^G) \otimes_{\calE_G(\pt)} R \cong \calE_G(Y) \otimes_{\calE_G(\pt)} R.
\end{equation}

Next, we show the following claim: if $E'$ is a $G$-equivariant vector bundle on $Y^G$ whose multiplicity bundle for the trivial character of $G$ is zero, then $e_G(E')$ is invertible in $R\otimes_{\calE_G(\pt)}\calE_G(Y^G)$. Since $G$ acts trivially on $Y^G$, Lemma~\ref{lem: clifford}(1), with $H=G$, gives the $G$-equivariant decomposition
\[
E' = \bigoplus_{\xi\in \Hom(G, \C^*),\ \xi\neq \triv} E'_\xi\otimes \xi,
\]
where $G$ acts trivially on the multiplicity bundles $E'_\xi$. Thus $e_G(E')=\prod_{\xi\neq\triv}e_G(E'_\xi\otimes \xi)$, and, by the splitting principle,
\[
e_G(E'_\xi\otimes \xi)=\prod_{j}\big(c_1(\xi)+_Fa_j\big)=c_1(\xi)^{m_\xi}+b_\xi,
\]
where $m_\xi$ is the rank of $E'_\xi$, the $a_j$ are the Chern roots of $E'_\xi$, and $b_\xi$ lies in the ideal generated by the Chern classes $c_i(E'_\xi)$, $i\geq 1$. These Chern classes are nilpotent. Indeed, the bundle $E'_\xi$ is trivial on the members $U_1, \dots, U_l$ of a finite open cover of $Y^G$; so, by the localization sequence, $c_i(E'_\xi)$ is the image of a class with supports in $Y^G\setminus U_a$, for each $a$, and the cup product of these $l$ classes has supports in the empty set, hence vanishes by Proposition~\ref{prop:seq}(1). Thus $c_i(E'_\xi)^l=0$. Since $c_1(\xi)=e_G(\xi)\in S_G$ is invertible in $R$, each $e_G(E'_\xi\otimes \xi)$ is the sum of a unit and a nilpotent element, hence a unit. This proves the claim.

Let $N$ be the normal bundle of $Y^G$ in $Y$. Its multiplicity bundle for the trivial character of $G$ is zero, so $e_G(N)$ is invertible in $R\otimes_{\calE_G(\pt)}\calE_G(Y^G)$ by the claim. As $i^*\circ i_*$ is the multiplication by $e_G(N)$ (Proposition~\ref{prop:push}(5)), and $i_*$ is an isomorphism by \eqref{eq:isomcor}, the ring homomorphism
\[
i^*: R\otimes_{\calE_G(\pt)}\calE_G(Y)\to R\otimes_{\calE_G(\pt)}\calE_G(Y^G)
\]
is an isomorphism. It sends $e_G(E)$ to $e_G(E|_{Y^G})$.
It thus suffices to show that $e_G(E|_{Y^G})$ is invertible in $R\otimes_{\calE_G(\pt)}\calE_G(Y^G)$.
The assumption $E_{(\chi=\triv)} = 0$ for the trivial $H$-representation $\chi = \triv$ implies that the multiplicity bundle of $E|_{Y^G}$ for the trivial $G$-representation is zero, as the trivial representation of $G$ remains trivial when restricted to $H$. So $e_G(E|_{Y^G})$ is invertible by the claim.
\end{proof}
As a consequence, we have the following.
\begin{corollary}
\label{cor:inv}
In the setting of Definition~\ref{def:Mult_Bundle}, let $G$ be an abelian group and $H\subset G$ a subgroup, and assume that $Y$ is smooth. Denote by $G':=G/H$ the quotient group.
Let $\calE_G(\pt) \to R$ be a flat homomorphism such that
\begin{enumerate}
\item[(i)] for every non-trivial character $\chi$ of $H$, there is a character $\tilde{\chi}$ of $G$ which lifts $\chi$ and such that $e_G(\tilde{\chi})=c_1(\tilde{\chi})$ is invertible in $R$;
\item[(ii)] $R$ is complete with respect to $c_1(\lambda)$, for every character $\lambda$ of $G'$, regarded as a character of $G$.
\end{enumerate}
If the multiplicity bundle $E_{\chi=\triv}$ of $H$ is zero, then $e_G(E)$ is invertible in $R\otimes_{\calE_G(\pt)}\calE_G(Y)$.
\end{corollary}
If $G=H\times G'$, condition (i) says that all the elements of $S_H$ are invertible in $R$, where $\calE_H(\pt)\to \calE_G(\pt)$ is induced by the projection $G\to H$. In general, the first step of the proof below shows that (i) and (ii) imply that $c_1(\tilde{\chi})$ is invertible in $R$ for every lift $\tilde{\chi}$ of a non-trivial character $\chi$ of $H$.
\begin{proof}
Note that the map on characters $\Hom(G, \C^*)\to \Hom(H, \C^*)$ is surjective. For any  ${\chi\neq 0}$ in $\Hom(H, \C^*)$, let $\tilde{\chi}$ be a character of $G$ which lifts $\chi$ as in (i).
We first observe that, for any character $\lambda$ of $G'$, $c_1(\tilde{\chi}\otimes \lambda)$ is invertible in $R$.

Indeed, write $$
c_1(\tilde{\chi})+_{F} c_1(\lambda)=c_1(\tilde{\chi})+b, \text{where}\,\ b=c_{1}(\lambda)+\text{h.o.t}, $$
and the term $b$ is divisible by $c_{1}(\lambda)$.

The term $c_1(\tilde{\chi})$  is invertible in $R$ by assumption.   The inverse of $c_1(\tilde{\chi})+b$ is then given by the element
\begin{equation}\label{eq:expc1}
\frac{1}{c_1(\tilde{\chi})} \frac{1}{1+\frac{b}{c_1(\tilde{\chi})}}
=\frac{1}{c_1(\tilde{\chi})}
\sum_{k\geq 0}(-1)^k \left(\frac{b}{c_1(\tilde{\chi})}\right)^{k}.
\end{equation}
Note that $\left(\frac{b}{c_1(\tilde{\chi})}\right)^{k}$ lies in the ideal of $R$ generated by $c_1(\lambda)^k$. The infinite sum in \eqref{eq:expc1} exists by the assumption that $R$ is complete with respect to $c_{1}(\lambda)$-actions. Since every lift of $\chi$ to $G$ is of the form $\tilde{\chi}\otimes \lambda$ for a character $\lambda$ of $G'$, this also shows that $c_1$ of every lift of $\chi$ is invertible in $R$.

By Lemma~\ref{lem: clifford}, there exists a stratification $Y=\sqcup_i Y_i$ by $G$-stable locally closed subsets such that on each stratum, $E|_{Y_i}$ is a direct sum of equivariant line bundles of the form $\tilde{\chi} \otimes \lambda$ with $\chi\neq 0$, where $\lambda: G'\to \C^*$ is a character of $G'$.
Therefore, $e_G(E|_{Y_i})$ is a product of classes $c_{1}(\tilde{\chi}\otimes \lambda)$.
The invertibility of $c_{1}(\tilde{\chi}\otimes \lambda)$ implies the invertibility of $e_G(E|_{Y_i})$.

It remains to pass from the strata to $Y$. As in the proof of Theorem~\ref{thm:AB}, we construct by induction on $k$ a chain $Y=Z_1\supset Z_2\supset \cdots\supset Z_{m+1}=\emptyset$ of $G$-stable closed subsets of $Y$, together with $G$-stable subsets $U_k\subseteq Z_k$ which are open in $Z_k$. Put $Z_1:=Y$. Suppose that $Z_k\neq\emptyset$ has been constructed, and give it its reduced structure. Since $Z_k$ is Noetherian and is the union of the finitely many locally closed subsets $Y_i\cap Z_k$, there is an index $i=i(k)$ such that the interior of $Y_{i}\cap Z_k$ in $Z_k$ is non-empty. Let $U_k$ be the intersection of this interior with the smooth locus of $Z_k$. It is $G$-stable, and it is non-empty, because the smooth locus of $Z_k$ is open and dense. Put $Z_{k+1}:=Z_k\setminus U_k$, which is a $G$-stable closed subset of $Y$. By the Noetherian property, $Z_{m+1}=\emptyset$ for some $m$. By construction, each stratum $U_k=Z_k\setminus Z_{k+1}$ is smooth, it is closed in the open subset $Y\setminus Z_{k+1}$ of $Y$, and it is contained in $Y_{i(k)}$.
Put
\[
M_k:=R\otimes_{\calE_G(\pt)}\calE_G(Y)_{Z_k}, \qquad Q_k:=R\otimes_{\calE_G(\pt)}\calE_G(Y\setminus Z_{k+1})_{U_k}.
\]
These are modules over the ring $R\otimes_{\calE_G(\pt)}\calE_G(Y)$, and $M_1$ is this ring itself. By Lemma~\ref{lem:module_Thom}, $\calE_G(Y\setminus Z_{k+1})_{U_k}$ is a module over $\calE_G(U_k)$, and the class $e_G(E)$ acts on it through its restriction $e_G(E|_{U_k})$, which is invertible in $R\otimes_{\calE_G(\pt)}\calE_G(U_k)$ by the previous step, since $U_k\subseteq Y_{i(k)}$. So the multiplication by $e_G(E)$ is bijective on $Q_k$. Since $R$ is flat, Proposition~\ref{prop:seq}(2) gives the exact sequences
\[
Q_k\xrightarrow{\partial} M_{k+1}\to M_k\to Q_k\xrightarrow{\partial} M_{k+1},
\]
whose maps commute, up to sign, with the multiplication by $e_G(E)$. As $M_{m+1}=0$, the five lemma and decreasing induction on $k$ show that the multiplication by $e_G(E)$ is bijective on $M_k$ for every $k$. For $k=1$, this means that $e_G(E)$ is invertible in $R\otimes_{\calE_G(\pt)}\calE_G(Y)$.
\end{proof}
Note that here we do not need to assume that $c_1(\lambda)$ itself is invertible. 
\begin{remark}
Let $G$ be an abelian group which is isomorphic to $H\times G'$. 
\begin{enumerate}
\item 
By the proof of Corollary \ref{cor:inv}, the invertibility of $S_{H}$ and completeness of $R$ with respect to $S_{G'}$ imply the invertibility of $\{e_G(V)\in S_G\mid V|_H \text{ non-trivial}\}$. However, the invertibility of $S_{H}$ and $S_{G'}$ does not imply the invertibility of $S_{G}$.

\item It is not true that if $\calE_G(\pt)$ is Chern complete, then $\calE_G(\pt)[\frac{1}{S_I}]$ is Chern complete for a multiplicative subset $S_I$. Indeed, even under the assumption that $G=H\times G'$, $\calE_G(\pt)[\frac{1}{S_H}]$ may not be complete with respect to the filtration given by $e(V)$ actions for $G'$-representations $V$.
\end{enumerate}
The failure of both implications is demonstrated by Example~\ref{Ex:loc=0}.
\end{remark}

\section{Convolution and bivariant localization}\label{eq:secConv} We work in the setup of \S~\ref{subsec:conv}. Recall that we write for simplicity $\calE_G(Z_{ij})=\calE_G(X_i\times X_j)_{Z_{ij}}$, and similarly $\calE_G(Z_{ij}^{H})=\calE_G(X_i^H\times X_j^H)_{Z_{ij}^{H}}$ for a normal subgroup $H\subseteq G$ such that the fixed-point loci $X_i^H$ are smooth, where $Z_{ij}^{H}:=Z_{ij}\cap (X_i^H\times X_j^H)$. 
For $f_{ij}\in \calE_G(Z_{ij})$, recall that the convolution of $f_{12}$ and $f_{23}$ is defined to be $f_{12}\star f_{23}:=p_{13*}(p_{12}^*f_{12}\cup p_{23}^*f_{23})$, where $p_{12}^*f_{12}\cup p_{23}^*f_{23}$ is the refined Gysin pullback $(\Delta^{!})_{\Delta}$ of $f_{12}\boxtimes f_{23}$ along the diagonal embedding \[\Delta:X_1\times X_2\times X_3\to X_1\times X_2\times X_2\times X_3\] 
by the Cartesian diagram
\begin{equation}\label{eqn:cap}
\xymatrix{
Z_{12}\times Z_{23}\ar@{^{(}->}[r]&X_1\times X_2\times X_2\times  X_3\\
Z_{12}\times_{X_2} Z_{23}\ar[u]^{\Delta}\ar[r]&X_1\times X_2\times X_3\ar@{^{(}->}[u]_{\Delta}.}\end{equation} 
Here we follow the notation for refined Gysin pullbacks in \cite[\S 6.6]{LM}. 

\begin{lemma}\label{lem:push_conv}
Let $H\subseteq G$ be a normal subgroup. Assume $X_i$ and $X_i^{H}$ are smooth with $G$-action, $i=1,2,3$, and denote by $e_i$ the $G$-equivariant Euler class of the normal bundle of $X_i^{H}\subseteq X_i$. The map $i_*:\calE_G(Z_{ij}^{H})\to \calE_G(Z_{ij})$ commutes with convolution up to a factor involving $e_2$. More precisely, 
\[(i_*g_{12})\star (i_*g_{23})=i_*((p_{13}^H)_*(1\boxtimes e_2\boxtimes 1) (g_{12} \cup g_{23})), \]
for any $g_{ij}\in \calE_G(Z_{ij}^{H})$. 
\end{lemma}

\begin{proof} 
Similar to \eqref{eqn:cap}, we also have a Cartesian square consisting of $H$-fixed loci in \eqref{eqn:cap}, so that the inclusion maps combine the two squares into the following commutative cube. 
\[
\xymatrix@C=0.8em{
Z_{12}^H\times Z_{23}^H
  \ar[rr]^{i\times i}
  \ar[dr]
&&
Z_{12}\times Z_{23}
  \ar[dr]
\\
&
X_1^H\times X_2^H\times X_2^H\times X_3^H
  \ar[rr]
&&
X_1\times X_2\times X_2\times X_3
\\
Z_{12}^H\times_{X_2^H} Z_{23}^H
  \ar[rr]^(0.3){i}
  \ar[dr]
  \ar[uu]^{\Delta^H}
&&
Z_{12}\times_{X_2} Z_{23}
  \ar[dr]   \ar[uu]^(0.4){\Delta}
\\
&
X_1^H\times X_2^H\times X_3^H
  \ar[rr]   \ar[uu]_(0.4){\Delta^H}
&&
X_1\times X_2\times X_3   \ar[uu]^{\Delta}
}
\]
Notice that 
the normal bundle of $\Delta$ is 
$\calO_{X_1}\boxtimes \big(T_{X_2\times X_{2}}/T_{X_2}\big) \boxtimes \calO_{X_3}$. 
When restricted to $X_1^H\times X_2^H\times X_3^H$, it is not the normal bundle of $\Delta^H$, while the latter is $\calO_{X_1^H}\boxtimes \big(T_{X_2^H\times X_{2}^H}/T_{X_2^H}\big) \boxtimes \calO_{X_3^H}$. Thus, the excess bundle is 
$$
\calO_{X_1^H}\boxtimes \Big((N_2\boxplus N_2)|_{\Delta X_2^H}/N_2\Big)\boxtimes\calO_{X_3^H}\cong \calO_{X_1^H}\boxtimes N_2\boxtimes\calO_{X_3^H},  $$ the Euler class of which is $1\boxtimes e_2\boxtimes 1$. 
By the excess intersection formula, we have 
\begin{equation}\label{eqn:excess}
(\Delta)^{!}_{\Delta^{H}}(g_{12}\boxtimes g_{23})=(1\boxtimes e_2\boxtimes 1)(\Delta^{H})^{!}_{\Delta^{H}}(g_{12}\boxtimes g_{23}).\end{equation} 
By the base change formula for the refined Gysin pullback (see \cite[Theorem 6.6.6]{LM}), we have
\begin{equation}\label{Gysinbasechange}
\Delta^{!}_{\Delta} (i\times i)_{*}=i_* \Delta^{!}_{\Delta^H}
\end{equation}
Therefore, we have
\begin{align*}
(i_*g_{12})\star (i_*g_{23})
=&p_{13*}(\Delta^{!}_{\Delta}(i\times i)_*(g_{12}\boxtimes g_{23})) &&\text{by definition}\\
=& p_{13*} i_* \Delta^{!}_{\Delta^H} (g_{12}\boxtimes g_{23}) &&\text{by \eqref{Gysinbasechange}}\\
=&p_{13*}\big(i_* ((1\boxtimes e_2\boxtimes 1)(\Delta^{H})^{!}_{\Delta^{H}}(g_{12}\boxtimes g_{23}))\big) &&\text{by \eqref{eqn:excess}}\\
= &i_* p_{13*}^H((1\boxtimes e_2\boxtimes 1)(g_{12}\cup g_{23})) &&\text{by commutativity}
\end{align*}
The last equality follows from the commutativity of the diagram. 
\begin{equation*}
\xymatrix{
X_1\times X_2\times X_3 \ar[r]^{p_{13}}& X_1\times X_3\\
X_1^{H}\times X_2^{H}\times X_3^{H} \ar[r]^(0.6){p_{13}^H} \ar[u]^{i}
& X_1^{H}\times X_3^{H} \ar[u]^{i}
} 
\end{equation*}
\end{proof}
In particular, for any ring homomorphism $\calE_{G}(\pt)\to R$, the image of $i_*: \calE_G(Z_{ij}^{H})\otimes_{\calE_{G}(\pt)} R\to \calE_G(Z_{ij})\otimes_{\calE_{G}(\pt)} R$  is closed under convolution. In other words, the image of the pushforward is closed under multiplication.

The following is the bivariant localization theorem, similar to \cite[Theorem 5.11.10]{CG}. We use Lemma \ref{lem:push_conv} to prove a more general statement. We write 
$i^*:\calE_G(Z_{ij})\to \calE_G(Z_{ij}^{H})$ for the restriction with support on $X_i^H\times X_j^H$, that is, the pullback associated to the map of pairs \[(X_i^H\times X_j^H, X_i^H\times X_j^H\setminus Z_{ij}^{H})\to (X_i\times X_j, X_i\times X_j\setminus Z_{ij}).\]
\begin{prop} 
\label{cor:localization_convolution}
Let $H\subseteq G$ be a normal subgroup. 
Assume $X_i$ and $X_i^{H}$ are smooth with $G$-action, $i=1,2,3$, and the $G$-equivariant Euler class of the normal bundle $X_i^{H}\subseteq X_i$ is denoted by $e_i$. Let $\calE_{G}(\pt)\to R$ be a ring homomorphism such that $e_i$ are invertible. Then,
\begin{enumerate}
\item the map 
\[
\mathrm{AB}:=(1\boxtimes \frac{1}{e_j})\circ i^*:\calE_G(Z_{ij})\to \calE_G(Z_{ij}^{H})\otimes_{\calE_{G}(\pt)} R
\] is well defined. 
\item
If $R$ is such that $i_*: \calE_G(Z_{ij}^{H})\otimes_{\calE_{G}(\pt)} R\to \calE_G(Z_{ij})\otimes_{\calE_{G}(\pt)} R$ is an isomorphism, then $\mathrm{AB}$ commutes with convolution. 
\item More generally, the map $\mathrm{AB}$
 commutes with convolutions when restricted to the image of $i_*$. \end{enumerate}\end{prop}
\begin{proof}
The first statement is obvious. The second follows from the third. Hence we show the third statement below.

Let $Z_{12}\subset X_1\times X_2$, $Z_{23}\subset X_2\times X_3$. 
Let $f_{12}\in \calE_G(Z_{12})$, $f_{23}\in \calE_G(Z_{23})$. 
Let $e_i\in \calE_{G}(X_i^{H})$, $i=1, 2, 3$. 
Let $p_{ij}: X_1\times X_2\times X_3\to X_i\times X_j$ be the projection.  For simplicity we also use $p_{ij}$ for the induced maps on $H$-fixed loci. 

Then,
\begin{align}
(\mathrm{AB} f_{12})\star (\mathrm{AB} f_{23})
=&(p_{13}^H)_*\Big(p_{12}^{H, *} (\mathrm{AB} f_{12}) \cup_{ } p_{23}^{H, *} (\mathrm{AB} f_{23})\Big)  &&\text{by definition of $\star$} \notag\\
=&(p_{13}^H)_* \Big((1\boxtimes \frac{1}{e_2} \boxtimes \frac{1}{e_3} ) (i^*f_{12} \cup i^*f_{23}) \Big)
&&\text{by definition of $\mathrm{AB}$}\notag\\
=&(p_{13}^H)_* \Big(p_{13}^{H, *}(e_1\boxtimes 1)(\frac{1}{e_1}\boxtimes \frac{1}{e_2} \boxtimes \frac{1}{e_3})  (i^*f_{12} \cup i^*f_{23}) \Big)&&\notag\\
&\phantom{12}\text{by the equality 
$1\boxtimes \frac{1}{e_2} \boxtimes \frac{1}{e_3}
=p_{13}^{H,*}(e_1\boxtimes 1)\,(\frac{1}{e_1}\boxtimes \frac{1}{e_2} \boxtimes \frac{1}{e_3})$}\notag\\
=&(e_1\boxtimes 1) (p_{13}^H)_* \Big( (\frac{1}{e_1}\boxtimes \frac{1}{e_2} \boxtimes \frac{1}{e_3})  (i^*f_{12} \cup i^*f_{23})\Big) && \text{by the projection formula} \label{pf:chif}
\end{align}

Now let $f_{ij}=i_*g_{ij}$, and hence $i^*f_{ij}=(e_i\boxtimes e_j)g_{ij}$.
As a consequence, we have 
\begin{align*}
\eqref{pf:chif}=&(e_1\boxtimes 1)  (p_{13}^H)_*(1\boxtimes e_2\boxtimes 1) (g_{12} \cup g_{23}) \\
\end{align*}

This is to be compared to 
\begin{align*}
\mathrm{AB}(f_{12}\star f_{23})=&(1\boxtimes \frac{1}{e_3}) i^* ((i_*g_{12})\star(i_*g_{23})) \\
=&(1\boxtimes \frac{1}{e_3}) i^*i_*((p_{13}^H)_*(1\boxtimes e_2\boxtimes 1) (g_{12} \cup g_{23})) &&\text{by Lemma~\ref{lem:push_conv}} \\
=&(1\boxtimes \frac{1}{e_3})(e_1\boxtimes e_3)((p_{13}^H)_*(1\boxtimes e_2\boxtimes 1) (g_{12} \cup g_{23})) && \\
=&(e_1\boxtimes 1)( (p_{13}^H)_*(1\boxtimes e_2\boxtimes 1) (g_{12} \cup g_{23}))  &&
\end{align*}
\end{proof}

\section{Height of the formal group law}\label{sec:fgl}
In this section, we recall the construction and properties of the rings $C_t^k$ ($0\leq t<n$, $k\geq 1$), which are algebras over $L_{K(t)}E_n^0$, the $K(t)$-localization of the coefficient ring of Morava $E$-theory of height $n$. These rings, and their colimit $\operatorname{colim}_k C_t^k$, are key objects in Stapleton's construction~\cite{St} of transchromatic generalized character maps, which generalize the character maps of Hopkins, Kuhn, and Ravenel~\cite{HKR}.
As explained in Remark~\ref{rmk:notation}, we write $C_t$ for the ring $C_t^1$ of level one, which is the one used in \S\ref{sec:concl}.

\subsection{Faithful flatness}\label{HKR_St}
In this section we work with a theory $\calE$ whose formal group law $(\calE,F)$ satisfies the HKR axioms in \S\ref{sub:Morava}. 

Let $[m]_{F}(x):=x+_F x+_F\cdots +_Fx$ ($m$ times) denote the $m$-series of $F$.
Let $k$ be a field of characteristic $p > 0$ with a ring homomorphism $\calE\to k$. Consider $F$ as a formal group law over $k$.
Recall that the \emph{height} of $F$ over $k$ is the integer $n \geq 0$ such that
\[
[p](x) \equiv a \, x^{p^n} \pmod{(x^{p^n+1})}
\]
with $a \in k$ and $a \neq 0$. If no such $n$ exists, we say that $F$ has height $\infty$.

For a graded $\calE$-algebra
$R$ that is a complete local Noetherian ring with residue characteristic $p$, and for each $k\in\bbN$, define the  abelian group
$_{p^k}F(R)$ to be the set of $\calE$-algebra homomorphisms 
\[\calE[\![x]\!]/[p^k]_F(x)\to R\]
with the group structure given by $+_F$. 

Regard $_{p^k}F$ as a group scheme. 
Let $\mathbb{G}$ denote the $p$-divisible group associated to $(\calE,F)$, defined as the ind-group scheme obtained from the system of embeddings
$\cdots \to {}_{p^k}F\to {}_{p^{k+1}}F\to \cdots$.

Let $0\leq t\leq n$ be an integer. Let $L_t$ be an $\calE$-algebra, together with an ideal $I_t\subseteq L_t$ satisfying the following properties.
\begin{enumerate}
    \item $L_t/I_t\neq 0$.
    \item When base-changed to  $L_t$, the $p$-divisible group $\mathbb{G}$ fits into a short exact sequence $0\to \mathbb{G}_0\to \mathbb{G}\to \mathbb{G}_{et}\to 0$, where $\mathbb{G}_0$ is the formal group associated to $L_{t}$ of height $t$,  and $\mathbb{G}_{et}$ is an ind-\'etale $p$-divisible group.
    \item On $\Spf_{I_t}L_t$, the base-change of $\mathbb{G}_0$ coincides with the connected component of the identity of $\mathbb{G}$. Here $\Spf_{I_t}L_t:=\operatorname{colim}(\Spec(L_t/I_t)\to \Spec(L_t/I_t^2)\to \cdots)$.
    \item For any algebraically closed field $K$ receiving a map $L_t/I_t \to K$, the base-change of  $\mathbb{G}_{et}$ is isomorphic to $(\mathbb{Q}_p/\mathbb{Z}_p)^{n-t}$.
\end{enumerate}
\begin{example}
Let $\calE$ be the Morava $E$-theory $E_n^*$.
\begin{enumerate}
    \item When $t=0$, setting
    $L_0=p^{-1}E_n^0$ and $I_0=0$ satisfies the conditions above. 
    \item    Let $L_{K(t)}(E_n)$ be the localization of $E_n$ with respect to Morava $K(t)$-theory. 
Then, 
\begin{equation}\label{eq:Lt}
L_t:=L_{K(t)}E^0_n \cong W(k)[\![u_1,\dots,u_{n-1}]\!][u^{-1}_t ]^\wedge_{(p, u_1,...,u_{t-1})} . 
\end{equation}
 Let $I_t:=(p, u_1, \cdots, u_{t-1})$. Let $\mathbb{G}=L_t\otimes \mathbb{G}_{E_n}$ and $\mathbb{G}_0=\mathbb{G}_{L_{K(t)}E_n}$.  The properties above are shown in \cite[Propositions~2.4~and~2.14]{St}.
\end{enumerate}
  \end{example}
Let $\Lambda_k=(\bbZ/p^k)^{n-t}$. Let $\Lambda_k^{*} = \operatorname{Hom}(\Lambda_k, S^1)$ be the group of characters.   
 Let $R$ be an $L_t$-algebra, and let 
 \[
 \phi: \Lambda_k^{*}\to R\otimes \mathbb{G}_{et}[p^k]
 \]
 be a homomorphism. By \cite[Proposition 2.5]{St}, there is an isomorphism 
\[
\calO_{\mathbb{G}_{et}[p^k]} \cong L_t[y]/(j_k(y)), \text{where $j_k(y)$ is a monic polynomial of degree $p^{k(n-t)}$}. 
\] 
For any $\alpha\in \Lambda_k^*$, the map on global sections induced by $\phi(\alpha)$ is
\[
\phi(\alpha)^*: R\otimes_{L_t} L_t[y]/(j_k(y))\to R. 
\]
We have a function $\phi_y: \Lambda_k^{*}\to R$, defined by $\phi_y(\alpha):=\phi(\alpha)^*(y)$. 

By \cite[Lemma 2.11]{St}, there is an isomorphism
\[
\Hom_{L_t}(L_t\otimes_{E_n^0} E_n^0(B\Lambda_k), R)\cong 
\Hom(\Lambda_k^*, R\otimes \mathbb{G}[p^k]). 
\]
Taking $R$ to be $L_t\otimes_{E_n^0} E_n^0(B\Lambda_k)$, there is a canonical map
\[
\phi_{\text{can}}: \Lambda_k^*\to L_t\otimes_{E_n^0} E_n^0(B\Lambda_k) \otimes \mathbb{G}[p^k]
\to L_t\otimes_{E_n^0} E_n^0(B\Lambda_k)\otimes \mathbb{G}_{et}[p^k]
\] corresponding to the identity map on $L_t\otimes_{E_n^0} E_n^0(B\Lambda_k)$. 

 Let $S_k$ be the multiplicative subset of $L_t\otimes_{E_n^0} E_n^0(B\Lambda_k)$ generated by $\phi_{\text{can}, y}(\alpha)$, $0\neq\alpha\in\Lambda_k^*$. 
 Define
\begin{equation}\label{eq:RingC}
C^k_t := S_k^{-1} \bigl(L_t \otimes_{E^0_n} E^0_n(B\Lambda_k)\bigr).
\end{equation}
When $t=0$, we also write $
L_k(E^*) \;=\; S_k^{-1}E^*(B\Lambda_k)$. 


\begin{theorem}\cite[Proposition~2.17]{St}, \cite[Proposition~6.5]{HKR}\label{thm:HKR_St} 
We have the following. 
\begin{enumerate}
\item When $t>0$, the map $
L_t / I_t \;\to\; C^k_t / (I_t \cdot C^k_t)$
is faithfully flat;
\item  When $t=0$, \(L_k(E^*)\) is finite and faithfully flat over \(p^{-1}E^*\);
\item The base change of $\phi_{\text{can}}$, $\Lambda^*_k \to C^k_t \otimes \mathbb{G}_{et}[p^k]$, is an isomorphism. 
\item Moreover, $C^k_t$ is the universal $L_t$-algebra over which there exists an isomorphism 
 \[
\Lambda^*_k \to C^k_t \otimes \mathbb{G}_{et}[p^k].
\]
In other words, for an \(L_t\)-algebra \(R\), a ring homomorphism \(C^k_t \to R\) is the same as an isomorphism $
\Lambda^*_k \to R \otimes \mathbb{G}_{et}[p^k]$. 
\end{enumerate}
\end{theorem}
\begin{remark}\label{rmk:notation}
In Section~\ref{sec:concl}, we focus on the case $k=1$. For the rings of level one, we write $C_t$ for $C_t^1$, $\Lambda$ for $\Lambda_1$, $B\Lambda$ for $B\Lambda_1$ and $S$ for $S_1$ throughout. We keep the notation $L_1(E^*)$ for the ring $L_k(E^*)$ with $k=1$.

These notations differ from those of \cite{St} and \cite{HKR}. In \cite{St}, the notation $C_t$ stands for the colimit of the rings $C_t^k$ over $k$ (see the paragraph after the proof of \cite[Proposition~2.17]{St}), and in \cite{HKR}, the notation $L(E^*)$ stands for the colimit of the rings $L_k(E^*)$ over $k$ (see \cite[\S6.2]{HKR}). In this paper, we write these colimits as $\operatorname{colim}_k C_t^k$ and $\operatorname{colim}_k L_k(E^*)$, respectively; the latter is used in Example~\ref{lmm:eGN0}. The level-one rings $C_t$ and $L_1(E^*)$ map to these colimits.
\end{remark}
\subsection{Some examples}
\begin{remark}\label{rmk:K-theory}
Notice that if $t=0$, then it follows from \cite[Proposition 6.2 and Lemma 6.3]{HKR} that $p^{-1}$ exists in $C_t$. 
\end{remark}
\begin{example}
For example, consider $K$-theory: $K_{\Z/p\Z}^0(\pt)$ is isomorphic to the representation ring $R(\Z/p\Z)\cong \Z[x]/(x^p-1)$. Here $x$ corresponds to the representation in which the generator $1\in \Z/p\Z$ acts by $e^{2\pi i/p}$.

Let $S$ be the multiplicative set generated by $$\{c_{1}(x^i)\mid i=1, \cdots, p-1\}=\{1-x^i\mid i=1, \cdots, p-1\}.$$ 
Consider the ring $K_{\Z/p\Z}^0(\pt)[\frac{1}{S}]= \Z[x]/(x^p-1)[\frac{1}{\prod_{i=1}^{p-1}(1-x^i)}]=\Z[x]/(\Phi_p(x))[\frac{1}{\prod_{i=1}^{p-1}(1-x^i)}]$, 
where $\Phi_p(x) \;=\; \frac{x^p-1}{x-1}$ is the cyclotomic polynomial (after inverting $1-x$, the relation $(x-1)\Phi_p(x)=0$ forces $\Phi_p(x)=0$). 
Note that in $K_{\Z/p\Z}^0(\pt)[\frac{1}{S}]$, we have $\prod_{i=1}^{p-1}(1-x^i)=p$.  Thus, 
\[
K_{\Z/p\Z}^0(\pt)[\frac{1}{S}]\cong \Z[x]/(\Phi_p(x))[\frac{1}{p}]\cong\Z[\zeta_p][\frac{1}{p}]. 
\]
For instance, when $p=2$, we have \[
K^0_{\Z/2}(\pt)[\frac{1}{S}]\cong (\Z[x]/(x^2-1))[\frac{1}{2},\frac{1}{1-x}]
\cong (\Z[x]/(x-1)[\tfrac{1}{2}]\oplus \Z[x]/(x+1)[\tfrac{1}{2}])[\frac{1}{1-x}]\cong \Z[\frac{1}{2}]
. 
\]

\end{example}

We observe that the rank $n-t$ of $(\mathbb{Z}/p^k)^{n-t}$ being at most the height $n$ is crucial for the faithful flatness in Theorem~\ref{thm:HKR_St}. 
\begin{example}\label{Ex:loc=0}
Let $\calE=K^\wedge_p$ be the $p$-completed $K$-theory, which has height $n=1$. Let $A=(\bbZ/p)^2$ and let $S_A\subset\calE_A(\pt)$ be the set of the first Chern classes of all non-trivial characters of $A$, as in \S\ref{eq:subsecinvert}. Then, $\calE_A(\pt)[\frac{1}{S_A}]=0$.
Indeed, with the Borel construction, we have
\[
\calE_A(\pt)=(K^\wedge_p)^0(BA)\cong \Z_p[x, y]/(x^p-1, y^p-1),
\]
the $p$-completed representation ring of $A$, where $\Z_p$ denotes the ring of $p$-adic integers.
Consider the following one-dimensional irreducible representations 
$
\mathbb{C}_{\xi^i,\xi^j}
$
of $A$, where $\xi=e^{2\pi i/p}$ and the generators $(1,0)$ and $(0,1)$ act on the basis vector of 
$\mathbb{C}_{\xi^i,\xi^j}$ by the scalars $\xi^i$ and $\xi^j$, respectively.
The set $S_A$ is
$$
\{c_{1}(\C_{\xi^i, \xi^j})=1-x^iy^j\mid i, j\in [0, p-1], (i, j)\neq (0, 0)\}.  $$ 
Therefore, 
\begin{align*}
\calE_A(\pt)[\frac{1}{S_A}]
=\Z_p[x, y]/(x^p-1, y^p-1)[\frac{1}{\prod_{i=1}^{p-1}(1-x^i)\prod_{j=1}^{p-1}(1-y^j)\prod_{i, j=1}^{p-1}(1-x^iy^j)}].
\end{align*}
The above ring is zero: after inverting $1-x$ we have $\Phi_p(x)=0$ (see the previous example), and over $\Z_p[x]/(\Phi_p(x))$ the polynomial $y^p-1$ has the factorization
\[
y^p-1=(y-1) (y-x)\cdots (y-x^{p-1}). 
\]
Inverting $\{1-x^iy\mid i=0, 1, \cdots, p-1\}$ amounts to getting rid of the root $y=x^{p-i}$, for $i=0, 1, \cdots, p-1$. Otherwise, $1-x^iy=1-x^i x^{p-i}=0$. More precisely, since $1-x^iy=-x^i(y-x^{p-i})$, the product of these inverted elements is a unit multiple of $y^p-1=0$; so the ring is zero. 
\end{example}

\section{Nakajima quiver varieties}
\label{sec:quiver}
We collect some basic notions and general facts about quiver varieties. 
\subsection{Quiver varieties}
Let $Q=(I, H)$ be a quiver with $I$ the set of vertices. 
Let $H$ be the set of pairs consisting of an edge together with its orientation.
For $h \in H$, we denote by $\inc(h)$ (resp. $\out(h)$) the incoming (resp. outgoing) vertex of $h$. For
$h\in H$ we denote by $\bar{h}$ the same edge as $h$ with the reverse orientation.

Let $V=(V_i)_{i\in I}$ be a collection of finite-dimensional vector spaces over $\C$ for each vertex $i\in I$. For two such collections $V^1, V^2$, define vector spaces by
\[
L(V^1, V^2):=\bigoplus_{i\in I} \Hom(V_i^1, V_i^2), \,\ E(V^1, V^2):=
\bigoplus_{h\in H}\Hom(V^1_{\out(h)}, V^2_{\inc(h)}). 
\]

For two collections $V=(V_i)_{i\in I}, W=(W_i)_{i\in I}$ of vector spaces with $v=\dim(V)$, $w=\dim(W)$, we consider the vector space given by
\[
M(v, w)=E(V, V)\oplus L(W, V)\oplus L(V, W)
\]
Let $G_v:=\prod_{i\in I} \GL(V_i)$. It acts on $M(v, w)$ by 
\[
(B, i, j)\mapsto g\cdot (B, i, j):=(gBg^{-1}, gi, jg^{-1}). 
\]
Fix a function $\epsilon: H\to \{\pm 1\}$ such that $\epsilon(h)+\epsilon(\bar{h})=0$ for all $h\in H$. 
The moment map $\mu: M(v, w)\to L(V, V)$ is given by $\mu(B, i, j)=\epsilon BB+ij$. 
Let $\chi: G_v\to \C^*$ be the character $\chi(g)=\prod_{i\in I} \det g_i^{-1}$. 
The Nakajima quiver variety is defined to be 
\[
\mathfrak{M}(v, w):=\mu^{-1}(0)//_{\chi} G_v. 
\]
We have a natural action of $G_w$ on $\mathfrak{M}(v, w)$. For $\gamma\in G_w$, we have
\[
\gamma\cdot (B, i, j)= (B, i \gamma^{-1}, \gamma j), \text{for $(B, i, j)$ in $\mathfrak{M}(v, w)$.}
\]
For each pair $k, l\in I$ such that the number of arrows $b'$ from $k$ to $l$ is at least $1$, we fix a numbering $1, 2, \dots, b'$ on the arrows from $k$ to $l$. It induces a numbering $h_1, \dots, h_{b'}, \bar{h}_1, \dots, \bar{h}_{b'}$ on oriented edges between $k$ and $l$. 
Define a weight function $m: H\to \Z$ by 
\[
m(h_s)=b'+1-2s, \,\ m(\bar{h}_s)=-b'-1+2s. 
\]
In the special case when there is only one arrow $h$ from $k$ to $l$, we have $m(h)=m(\bar{h})=0$. 
The $\C^*$-action on $M(v, w)$ is by 
\begin{equation}\label{eq:C*action}
B_h\mapsto t^{m(h)+1} B_h, i\mapsto ti, j\mapsto tj, \text{for $t\in \C^*$}. 
\end{equation}
Following \cite[\S2]{Nak99}, let
\[
\fM_0(v, w):=\mu^{-1}(0)/\!/G_v=\Spec\big(\C[\mu^{-1}(0)]^{G_v}\big)
\]
be the affine quotient. There is a natural projective morphism $\pi: \fM(v, w)\to \fM_0(v, w)$, which is equivariant for the actions of $G_w$ and $\C^*$ defined above. For two dimension vectors $v\leq v'$ (componentwise), extending a representation by zero induces a closed embedding $\fM_0(v, w)\inj \fM_0(v', w)$. We set
\[
\fM_0(\infty, w):=\bigcup_{v}\fM_0(v, w), \qquad \fM(w):=\bigsqcup_{v\in \N^I}\fM(v, w),
\]
and we denote again by $\pi: \fM(w)\to \fM_0(\infty, w)$ the map induced by the morphisms above. In this paper, we write $\fM_0$ for $\fM_0(\infty, w)$ when $w$ is understood from the context. For two dimension vectors $v_1, v_2\in \N^I$, the Steinberg variety is
\[
Z(v_1, v_2; w):=\fM(v_1, w)\times_{\fM_0(\infty, w)}\fM(v_2, w)=\{(x_1, x_2)\in \fM(v_1, w)\times \fM(v_2, w)\mid \pi(x_1)=\pi(x_2)\}.
\]
It is the fiber product over $\fM_0(v', w)$ for any $v'\geq v_1, v_2$, and hence a closed subvariety of $\fM(v_1, w)\times \fM(v_2, w)$. We write $Z(w):=\bigsqcup_{v_1, v_2}Z(v_1, v_2; w)=\fM(w)\times_{\fM_0}\fM(w)$.
\subsection{Fixed points}
Let $T_{w}\subset G_{w}$ be the maximal torus. 
\begin{lemma} \label{lem:prodFix}
Let $A\subset T_w$ be a subgroup, and let $W=W^1\oplus \cdots \oplus W^k$ be the decomposition of $W$ into $A$-isotypic components. Denote $w^i=\dim(W^i)$. 
We have the decomposition of fixed point sets
\begin{equation}\label{eq:prodFix}
\mathfrak{M}(v, w)^{A}=\coprod_{v^1+\cdots +v^k=v}\mathfrak{M}(v^1, w^1)\times \mathfrak{M}(v^2, w^2)\times \cdots \times \mathfrak{M}(v^k, w^k). 
\end{equation}
\end{lemma}
\begin{proof}
The proof essentially follows from \cite[Lemma 3.2]{N01}. For the convenience of the reader, we include the proof here. 

We have the group homomorphism 
$$\lambda: A \to G_w, a \mapsto \chi_1(a)\id_{W^1}\oplus \chi_2(a) \id_{W^2}\oplus \cdots \oplus \chi_k(a) \id_{W^k}, $$
where $\chi_1, \cdots, \chi_k \in \Hom(A, \C^*)$ are distinct characters of $A$ and $\chi_s(a)\in \C^*$, for $s=1, \ldots, k$. 
A point $[B, i, j]\in \mathfrak{M}(v, w)$ is fixed by $A$ if and only if there exists a homomorphism $\rho: A\to G_v$ such that 
\begin{equation}\label{eq:fix}
\lambda(a)\cdot (B, i, j)=\rho(a)^{-1} \cdot(B, i, j), \text{for any $a\in A$.}
\end{equation}
Indeed, $G_v$ acts freely on the $\chi$-stable locus of $\mu^{-1}(0)$; therefore, $\rho(a)$ is uniquely determined by $a\in A$. Thus, $a\mapsto \rho(a)$ is a group homomorphism.   

Let $V^1, \ldots, V^k$ be the eigenspaces of $V$ with eigenvalues $\chi_1(a), \ldots, \chi_k(a)$ under $\rho(A)$. Let $V'$ be the sum of other eigenspaces. The equation \eqref{eq:fix} implies that
$$
B\rho(a)=\rho(a)B, \rho(a)^{-1} i=i \lambda(a)^{-1} \text{and } 
j\rho(a)=\lambda(a) j.$$ 
Therefore, for any $v\in V^s$, $\rho(a)(Bv)=B\rho(a)(v)=B(\chi_s(a)v)=\chi_s(a)(Bv)$. Thus, $Bv\in V^s$. 
Similarly, for $w\in W^s$, 
$\rho(a)(i(w))=i (\lambda(a)w)=\chi_s(a) (i(w))$. Thus, $iw\in V^s$. 
For $v\in V^s$, 
$\lambda(a)(j(v))=j(\rho(a)v)=\chi_s(a) j(v)$. Thus, $j(v)\in W^s$. As $W=\oplus_{s=1}^k W^s$, we have $j(V')=0$. To summarize, 
\begin{enumerate}
\item $B(V^s)\subset V^s$, $B(V')\subset V'$, 
\item $i(W^s)\subset V^s$, 
\item $j(V^s)\subset W^s$, $j(V')=0$.
\end{enumerate}
The stability condition implies that $V'=0$. Thus, we have $V=\oplus_{s=1}^k V^s$, and $[B, i, j]$ decomposes into a sum $[B^s, i^s, j^s]\in \mathfrak{M}(v^s, w^s)$, where $v^s=\dim(V^s)$. 

Conversely, $([B^s, i^s, j^s])_{s=1, \ldots, k}\in \prod_{s=1}^k \mathfrak{M}(v^s, w^s)$ defines a fixed point, which gives an isomorphism \eqref{eq:prodFix}. 
\end{proof}
 
As a consequence, we have the following 
\begin{corollary}\label{cor:trivial}
The action of the diagonal subgroup $\Delta(\C^*)\subset\GL_{w}$ on $\mathfrak{M}(v, w)$ is trivial.
\end{corollary}
\begin{proof}
By Lemma \ref{lem:prodFix}, we have $\mathfrak{M}(v, w)^{\Delta(\C^*)}=\mathfrak{M}(v, w)$. This gives the assertion. 

One can also see this directly. 
Consider the diagonal embedding $\C^*\subset G_w$, $t\mapsto t\id_{w}$, where $\id_w$ is the identity element of $G_w$. For any $(B, i, j)\in \mathfrak{M}(v, w)$,  we have $$t\id_w \cdot (B, i, j)=(B, t^{-1}i, tj)=(t^{-1}\id_{v})\cdot (B, i, j), $$ 
where $t^{-1}\id_{v}\in G_v$. As $\mathfrak{M}(v, w)$ is defined to be the quotient $\mu^{-1}(0)//_{\chi} G_v$, $(B, i, j)$ is fixed under the action of $t\in \C^*$. 
\end{proof}
Define $\GL_{w}/\Delta(\C^*)=: (\mathbb{P}\GL)_{w}$. Caution: $(\mathbb{P}\GL)_{w}$ is not the product $\prod_{i} \PGL_{w_i}$. 
The corollary above can be reformulated as saying that the action of $\GL_{w}$ on $\mathfrak{M}(v, w)$ factors through $(\mathbb{P}\GL)_{w}$. 

\section{A wreath product of groups}\label{secG}
In this section we study a wreath product of groups and its fixed-point loci on quiver varieties. This group is responsible for the Frobenius morphism on the convolution algebra. 
\subsection{Basic properties}
Let us consider the non-commutative group $$G:=\mathbb{Z}/p\wr \mu_p=\mathbb{Z}/p \ltimes (\mu_p)^p, $$ where $\mathbb{Z}/p$ acts on the $(\mu_p)^p$ by a cyclic permutation.
We use the following convention. Let $H$ and $N$ be two groups, with $H$ abelian, such that $H$ acts on $N$ via a group homomorphism $
 \varphi : H \to \mathrm{Aut}(N)$. 
 The \emph{semidirect product} of $H$ and $N$ with respect to $\varphi$ is the set
 \[
 H \ltimes_{\varphi} N = \{ (h, n) \mid h \in H, n \in N\},
 \]
 with multiplication defined by
$
 (h_1,n_1)(h_2,n_2) = \bigl(h_1 h_2,\, \varphi(h_2)(n_1)\,n_2 \bigr).
$
The inverse is then given by $
(h, n)^{-1}=(h^{-1}, \frac{1}{h^{-1}(n)})
 =(h^{-1}, h^{-1}(n^{-1}) )$.
Since $H$ is abelian, this multiplication is associative.
\begin{lemma}
\label{lmm:GG}
\begin{enumerate}
\item The commutator subgroup $[G, G]$ of $G$ is given by
\[
[G, G]=\{(1; a_1, \cdots, a_p)\in G\mid \prod_{i} a_i=1\}. 
\]
\item The quotient $G/[G, G]$ is isomorphic to the group $\Z/p\times\mu_p$, and the projection $G\to G/[G, G]\cong \Z/p\times \mu_p$ is given by $(g;  \textbf{a})=(g; a_1, \cdots, a_p)\mapsto (g, \prod_{i=1}^p a_i)$. 
\end{enumerate}
\end{lemma}
\begin{proof}
A general element in $G$ is of the form $(g; \bold{a})$, where $g\in \Z/p, \bold{a}=(a_1, \cdots, a_p)$ with $a_i\in \mu_p$. 
The inverse of $(g; \bold{a})$ is given by $
(g; \bold{a})^{-1}=(g^{-1}; g^{-1}(\bold{a}^{-1}))$. 
We compute the commutator
\begin{align*}
&(g_1; \bold{a})(g_2; \bold{b})(g_1; \bold{a})^{-1} (g_2; \bold{b})^{-1}\\
=&(g_1g_2; g_2(\bold{a})\bold{b})(g_1^{-1}; g_1^{-1}(\bold{a}^{-1}))(g_2^{-1}; g_2^{-1}(\bold{b}^{-1}))\\
=&(g_2; g_1^{-1}g_2(\bold{a})\cdot g_1^{-1}(\bold{b})\cdot g_1^{-1}(\bold{a}^{-1}))(g_2^{-1}; g_2^{-1}(\bold{b}^{-1}))\\
=&(1; 
g_1^{-1}(\bold{a}) g_{2}^{-1} g_1^{-1}(\bold{a}^{-1}) g_{1}^{-1} g_2^{-1}(\bold{b}) g_{2}^{-1}(\bold{b}^{-1}))
\end{align*}
The above element is a product of the form $(1; a_1, \cdots, a_p)=(1; \frac{(c_1, c_2, \cdots, c_p)}{\sigma(c_1, c_2, \cdots, c_p)})$, for some $(c_1, c_2, \cdots, c_p)\in \mu_p^p$, where $\sigma\in \Z/p$ is a cyclic permutation. Thus, it satisfies the property that $\prod_{i=1}^p a_i=1$. 

Conversely, let $\textbf{a}=(1; a_1, \cdots, a_p)$ with $\prod_i a_i=1$.
Let $b\in \Z/p$ be the generator such that $b(a_1, \ldots, a_p):=(a_p, a_1, \ldots, a_{p-1})\in \mu_p^p$. 
Let $\textbf{x}=(1, a_1, a_1a_2, \cdots, \prod_{i=1}^{p-1}a_i)\in \mu_p^p$, then it is straightforward to see that $b\textbf{x}b^{-1}\textbf{x}^{-1}=\textbf{a}$. 

(2): Two elements $(g, \textbf{x})$, $(g', \textbf{x}')$ are equal in $G/[G, G]$, if and only if, $g=g'\in \Z/p$, and there exists some $\textbf{a}=(a_1, \ldots, a_p)\in \mu_p^p$, such that $\prod_{i=1}^p a_i=1$ and $\textbf{x}=\textbf{a} \textbf{x}'$. Thus, the equivalence class of $\textbf{x}=(x_1, \ldots, x_p)$ is determined by $\prod_i x_i$. 
\end{proof}

\begin{lemma}\label{lem:pimq} 
Let $\pi:G\to G/[G, G]\cong  \mathbb{Z}/p \times \mu_p$ be the natural projection.
Then
\begin{equation}\label{eq:pimq}
g, h \ \text{commute in $G$} 
\quad \Rightarrow \quad 
\pi(g), \pi(h) \ \text{lie in a cyclic subgroup of  $\mathbb{Z}/p \times \mu_p$}.
\end{equation}
\end{lemma}
\begin{proof}
In general, $g$ and $h$ are of the form 
\begin{align*}
\text{$g=(b^m; \textbf{a})$ such that $\textbf{a}=(a_1, \cdots, a_p)$}, 
\text{and $h=(b^n; \textbf{a}')$ such that $\textbf{a}'=(a_1', \cdots, a_p')$. }
\end{align*}
We have
\begin{align*}
gh=(b^m, \textbf{a})(b^{n}; \textbf{a}')=(b^{m+n}; b^n(\textbf{a})\textbf{a}'), 
hg=(b^{n}; \textbf{a}')(b^m, \textbf{a})
=(b^{m+n}; b^{m} (\textbf{a}')\textbf{a} )
\end{align*}
Therefore, $gh=hg$ if and only if 
\[
b^n(\textbf{a})\textbf{a}'=
b^{m} (\textbf{a}')\textbf{a}. 
\] 
We simplify the above, it gives that
$
\frac{a_{b^n(i)}}{a_i}
=\frac{a'_{b^m(i)}}{a'_i}, \forall i=1, \cdots, p. $

We consider the following 4 cases. 

Case 1: If $m=n=0$, then $\langle \pi(g), \pi(h)\rangle\subseteq\{0\}\times\mu_p$. 

Case 2: If $m=0, n\neq 0$, 
then $g, h$ commute implies that $a_1=a_2=\cdots=a_p$. Thus, $\pi(g)=1$. 

Case 3: If $m\neq 0, n=0$, 
then $g, h$ commute implies that $a_1'=a_2'=\cdots=a_p'$. Thus, $\pi(h)=1$. 

Case 4: If $1\leq m, n\leq p-1$. Note that $b^m, b^n$ are both primitive generators of $\Z/p\Z$. 
In this case we have $g=(\sigma^s; \textbf{a})$ and $h=(\sigma; \textbf{a}')$. 
We need to show that $\prod_i a_i=(\prod_{i} a_i')^s$. We have the equation
\[
\sigma(\mathbf a)\mathbf a'
=
\sigma^s(\mathbf a')\mathbf a.
\]
With indices taken modulo \(p\) and $\sigma=b^n$, we have $b(\mathbf a)_i=a_{i-1}$. Therefore,
\[
\sigma(\mathbf a)_i=a_{i-n},
\qquad
\sigma^s(\mathbf a')_i=a'_{i-sn}.
\]
Thus, 
$
\frac{a_i}{a_{i-n}}
=
\frac{a_i'}{a_{i-sn}'}, \text{for every \(i\).}
$ Define
$
c_i
=
a_i'a_{i-n}'\cdots a_{i-(s-1)n}'
$, a product of $s$ elements. 
Then
$
c_{i-n}
=
a_{i-n}'a_{i-2n}'\cdots a_{i-sn}'.
$
Clearly, 
$
\frac{c_i}{c_{i-n}}
=
\frac{a_i'}{a_{i-sn}'}
$. We therefore have 
\[
\frac{a_i}{a_{i-n}}
=
\frac{a_i'}{a_{i-sn}'}
=
\frac{c_i}{c_{i-n}},  \text{for every \(i\)}.
\]

Since \(\gcd(n,p)=1\), the ratio
\(a_i/c_i\) is independent of \(i\), denote it by $c$. Thus there exists \(c\in\mu_p\) such that
$
a_i=c c_i
=
c\,a_i'a_{i-n}'\cdots a_{i-(s-1)n}'$, 
for every \(i\). Taking the product over \(i=1,\ldots,p\), we obtain
\begin{align*}
\prod_{i=1}^p a_i
=&
c^p
\prod_{i=1}^p
\left(
a_i'a_{i-n}'\cdots a_{i-(s-1)n}'
\right)
=
\prod_{i=1}^p
\left( \prod_{r=0}^{s-1}
a_{i-rn}'
\right)\\
=&
\prod_{r=0}^{s-1}
\left(
\prod_{i=1}^p a_{i-rn}'
\right)
=(\prod_{i=1}^p a_i')^{s}.
\end{align*}
Under the projection $G\to G/[G, G]$, we have $\pi(h)=(\sigma, \prod_i a_i')$, and 
$g=(\sigma^s; \textbf{a})\mapsto \pi(g)=(\sigma^s, \prod_{i} a_i)=(\sigma^s, (\prod_i a_i')^s)=\pi(h)^s$. 
Therefore, $\pi(g), \pi(h)$ generate a cyclic group. 
\end{proof}




\begin{example}
The converse of \eqref{eq:pimq} is not true. 
Let $p=3$. 
Consider $G=\Z/3\Z\ltimes (\mu_3)^3$, and let $\pi: G\to \Z/3\times \mu_3$ be the projection. Consider the two elements $g=(b; \xi, 1, 1)$ and $h=(b; 1, \xi, 1)$ of $G$. 
We have 
\[
gh=(b^2; 1, \xi^2, 1)\neq hg=(b^2; \xi, 1, \xi). 
\]
But $\pi(g)=(b, \xi)=\pi(h)$.  Thus, $\pi(g), \pi(h)$ generate a cyclic subgroup of $\Z/3\times \mu_3$. 
\end{example}


\subsection{Regular representations}\label{sec:L}
Let $p$ be a prime number and $\xi$ a primitive $p$-th root of unity. 
Let $L$ be a $p$-dimensional complex vector space with basis $\{
e_0,e_1,\ldots,e_{p-1}\}$.
We define an action of
$
G:=\mathbb Z/p\mathbb Z\wr\mu_p
$ on \(L\) as follows.  
The generator \(b\) of $\Z/p\Z$ acts on \(L\) by cyclic permutation 
$
b(e_i)=e_{i-1},
$
where the indices are taken modulo \(p\). Thus, the restriction of \(L\) to
\(\mathbb Z/p\mathbb Z\) is its regular representation.
The decomposition $L=\oplus_{i=0}^{p-1} \C e_i$ is the weight space decomposition under the action $(\mu_p)^p$. 
The first factor $\mu_p^{(1)}$ in $(\mu_p)^{p}$ has weight
\[
\mu_p^{(1)}\to (\C^*)^p, 
a^{(1)}\mapsto (1, \xi, \cdots, \xi^{p-1}). 
\]
In other words, the generator $a^{(1)}$ of $\mu_p^{(1)}$ acts by $a^{(1)}(e_i)=\xi^{i} e_i$. The remaining
\(\mu_p\)-factors act by the conjugates of this diagonal action under the
cyclic permutation action of \(\mathbb Z/p\mathbb Z\). In particular, the generator $a^{(2)}$ of $\mu_p^{(2)}$ acts on $\{e_0, e_1, \cdots, e_{p-1}\}$ by eigenvalues $\xi, \xi^2, \cdots, \xi^{p-1}, 1$. Consequently, we obtain a \(p\)-dimensional representation
\[
\rho:G\longrightarrow \GL(L)\cong\GL_p(\mathbb C).
\]

\begin{remark}\label{rmk:Heis}
For $j=1, \dots, p$, the generator $a^{(j)}$ of the factor $\mu_p^{(j)}$ acts on $L$ by $a^{(j)}(e_i)=\xi^{i+j-1}e_i$; that is, $\rho(a^{(j)})=\xi^{j-1}\rho(a^{(1)})$. Hence
\[
\rho((\mu_p)^p)=\langle \xi\id_L, \rho(a^{(1)})\rangle\cong \mu_p\times \mu_p,
\]
and $\rho(G)$ is generated by $\rho(b)$ and $\rho(a^{(1)})$, whose commutator is $\rho(b)\rho(a^{(1)})\rho(b)^{-1}\rho(a^{(1)})^{-1}=\xi\id_L$ (see \eqref{eqGG} below). Thus $\rho(G)$ is a group of order $p^3$ with center $\langle \xi\id_L\rangle$: it is the Heisenberg group of order $p^3$ if $p$ is odd, and the dihedral group of order $8$ if $p=2$. In particular, as $|G|=p^{p+1}$, the representation $\rho$ is not injective if $p$ is odd (see also Example~\ref{ex:p=3}). Moreover, $\rho([G, G])=[\rho(G), \rho(G)]=\langle \xi\id_L\rangle$ consists of scalar matrices, and $\rho$ induces an isomorphism $G/[G, G]\cong \rho(G)/\langle \xi\id_L\rangle\cong (\Z/p)^2$; this explains Lemma~\ref{lmm:GrGr}(2) below. Since $G$ acts on the quiver varieties only through $\rho$, one could replace $G$ by the finite Heisenberg group $\rho(G)$ throughout: the fixed-point loci and the abelian quotient $(\Z/p)^2$ are the same.
\end{remark}
For any $r\in\bbN$, let $G_r$ be the product of $r$ copies of 
$G$, that is, $G\times \cdots \times G$. 
Let $L_{(r)}:=L^{\otimes r}=L\otimes \cdots \otimes L$. Then, $G_r$ naturally acts on $L_{(r)}$ by $\rho^{\otimes r}$. 
Denote by $$\rho_r:G_r\to \GL(L_{(r)})$$ the representation of $G_r$ on $L_{(r)}$.

Let $w\in \bbN^I$, and $W_0$ an $I$-graded vector space of dimension vector $w$.  Let $W$ be the $I$-graded vector space $W_0\otimes L_{(r)}$, which has dimension vector $p^rw$. The action of $G_r$ on $L_{(r)}$ induces an action on $W$ and hence a group homomorphism 
\begin{equation}\label{eq:gp}
G_r\to \GL(W_0\otimes L_{(r)})\cong \GL_{p^rw}.
\end{equation}
\begin{example}
Let $r=1$ and $|I|=1$.
One can choose a basis of $W$, such that, under the group homomorphism $G\to \GL_{pw}$, 
the image of the first factor $\mu_p^{(1)}$ is generated by the following block diagonal matrix
\[
\begin{pmatrix}
\id_{w} &  0 & \cdots & 0\\
0 & \xi \id_{w} & \cdots& 0\\
\vdots &\vdots &\ddots &\vdots\\
0 & 0 & \cdots & \xi^{p-1}\id_{w}
\end{pmatrix}
\]
The image of 
$\Z/p\Z$ is generated by the permutation matrix
\[
b=\begin{pmatrix}
0 &  \id_{w}  & 0&\cdots & 0\\
0 & 0& \id_{w} &\cdots& 0\\
\vdots &\vdots &\ddots &\ddots& \\
0 & 0 & \cdots & 0 & \id_{w}\\
\id_{w} & 0 & \cdots & 0 & 0
\end{pmatrix}
\]
The conjugation action of $b$ on the generator of the first factor $\mu_p^{(1)}$ is given by:
\[
b\begin{pmatrix}
\id_{w} &  0 & \cdots & 0\\
0 & \xi \id_{w}& \cdots& 0\\
\vdots &\vdots &\ddots &\vdots\\
0 & 0 & \cdots & \xi^{p-1}\id_{w}
\end{pmatrix} b^{-1}=\begin{pmatrix}
\xi\id_{w} &  0 & \cdots & 0\\
0 & \xi^2\id_{w}& \cdots& 0\\
\vdots &\vdots &\ddots &\vdots\\
0 & 0 & \cdots & \id_{w}
\end{pmatrix}, 
\]
which is the generator of $\mu_p^{(2)}$. 
\end{example}
\begin{example}\label{ex:p=3}
The group homomorphism \eqref{eq:gp} is not injective. Let $p=3$, and $r=1$, and consider the group homomorphism $\Z/3\Z\ltimes (\mu_3)^3\to \GL_3$. 
Let $\Z/3\Z=\langle b\rangle$, and $\mu_3^{(i)}=\langle 
a^{(i)}\rangle$. 
We then have 
\begin{align*}
b\mapsto \begin{pmatrix}
0&1&0\\
0&0&1\\
1&0&0
\end{pmatrix}, a^{(1)}\mapsto \begin{pmatrix}
1&0&0\\
0&\xi&0\\
0&0&\xi^2
\end{pmatrix}, \,\ 
a^{(2)}\mapsto \begin{pmatrix}
\xi&0&0\\
0&\xi^2&0\\
0&0&1
\end{pmatrix}, \,\ 
a^{(3)}\mapsto \begin{pmatrix}
\xi^2&0&0\\
0&1&0\\
0&0&\xi
\end{pmatrix}
\end{align*}
It is straightforward to check that the elements $ba^{(1)}b^{-1}(a^{(1)})^{-1}$, $ba^{(2)}b^{-1}(a^{(2)})^{-1}$, and $ba^{(3)}b^{-1}(a^{(3)})^{-1}$ have the same image 
$
\begin{pmatrix}
\xi&0&0\\
0&\xi&0\\
0&0&\xi
\end{pmatrix}
$ in $\GL_3$, but they are different elements in $[G, G]$. 

In this case we have $[G, G]=\{(\xi^a, \xi^b, \xi^c)\mid a+b+c\equiv 0 \pmod 3\}\subset (\mu_3)^3\subset G$. 
For any $(\xi^a, \xi^b, \xi^c)\in [G, G]$, with $a+b+c\equiv 0 \pmod 3$, it acts on $L$ by the scalar matrix $\begin{pmatrix}
\xi^{b+2c}&0&0\\
0&\xi^{a+2b}&0\\
0&0&\xi^{2a+c}
\end{pmatrix}=\begin{pmatrix}
\xi^{a+2b}&0&0\\
0&\xi^{a+2b}&0\\
0&0&\xi^{a+2b}
\end{pmatrix}$ in $\GL_3$. 
\end{example}

\begin{lemma}\label{lmm:GrGr}
\begin{enumerate}
\item The centralizer $Z_{\GL_{p^rw}}(G_r)$ of (the image of) $G_r$ in $\GL_{p^rw}$ is the diagonal $\Delta(\GL_w)$. 
\item Composing with the projection $\GL_{p^rw}\to (\bbP\GL)_{p^rw}$, the map $G_r\to (\bbP\GL)_{p^rw}$ factors through $G_r/[G_r,G_r]$. 
\end{enumerate}
\end{lemma}
In particular, when $r=1$, the images of $\Z/p\Z$ and $\mu_p^{(1)}$ in $(\bbP\GL)_{pw}$ commute. 
\begin{proof}
For simplicity, we show the case for $r=1$. 

(1): For any $g\in \GL_{p^rw}$, $g$ commutes with $\mu_p$ implies that $g\in \GL_{w}\times \cdots \times \GL_{w}$. 
Furthermore, as $b$ permutes the factors $\GL_{w}$, we get $g\in (\GL_{w}\times \cdots \times \GL_{w})^{\Z/p\Z}=\Delta(\GL_{w})$.

(2): For any integer $1\leq n\leq pw$, we have a unique decomposition $n=n'w+n''$ such that $0\leq n'\leq p-1$ and $1\leq n''\leq w$; below, $n'$ is regarded modulo $p$. 
Let $\{x_1, \cdots, x_{pw}\}$ be the eigenbasis of $\mu_p$, such that the generator $a$ of $\mu_p$ acts by
\[
a(x_n)=a(x_{n'w+n''})=\xi^{n'} x_n.  
\]
The action of the generator $b$ in $\Z/p\Z$ permutes the eigenbasis by
\[
b(x_{n'w+n''})=x_{(n'-1)w+n''} \,\ \text{where $n'\in \Z \,\ (\text{mod} \,\ p)$}. 
\]
We now compute the operator $bab^{-1}a^{-1}$. 
We have
\begin{align}
&bab^{-1}a^{-1}(x_n)
=bab^{-1}a^{-1}(x_{n'w+n''})
=bab^{-1}\xi^{-n'}(x_{n'w+n''}) \notag\\
=&ba\xi^{-n'}(x_{(n'+1)w+n''})
=b\xi^{n'+1}\xi^{-n'}(x_{(n'+1)w+n''})
=\xi(x_{n'w+n''})
=\xi(x_n), \label{eqGG}
\end{align}
for any $1\leq n\leq pw$. 
Thus, the commutator $bab^{-1}a^{-1}$ is the scalar multiplication by $\xi$. 

Therefore, in the quotient $(\bbP \GL)_{pw}$, the images of $\Z/p\Z$ and $\mu_p^{(1)}$ commute. Since $G$ is generated by $b$ and $a=a^{(1)}$ (the other $a^{(k)}$ being conjugates of $a$ by powers of $b$), the image of $G$ in $(\bbP \GL)_{pw}$ is abelian, which proves (2). 
\end{proof}

\subsection{Quiver varieties with pure weights}
Consider the quiver variety $\mathfrak{M}(p^rw)=\sqcup_{v\in \N^I} \mathfrak{M}(v, p^rw)$ with framing vector $p^rw$. 
Notations as before, let $G_{r}=(\Z/p\Z\wr \mu_p)^{r}$. There is an embedding
\[
(\mu_p)^r\hookrightarrow G_r
\]
for which the \(i\)-th factor \((\mu_p)_{(i)}\) maps to the
\(\mu_p^{(1)}\)-factor in the \(i\)-th copy \((\Z/p \wr \mu_p)_{(i)}\) of $G_{r}$.

\begin{corollary}\label{cor:fixed points}
\begin{enumerate}
\item 
The fixed-point locus of $(\mu_p)^r$ has the decomposition
\begin{equation}\label{M:fix}
\mathfrak{M}(v, p^rw)^{(\mu_p)^r}=\coprod_{v^1+\cdots +v^{p^r}=v}\mathfrak{M}(v^1, w)\times \mathfrak{M}(v^2, w)\times \cdots \times \mathfrak{M}(v^{p^r}, w). 
\end{equation}
\item The fixed-point locus of $G_r$ is the diagonal embedding
\[\mathfrak{M}(v, p^rw)^{G_r}=\Delta(\mathfrak{M}(v/p^r, w))\inj \prod_{p^r}\mathfrak{M}(v/p^r, w)\inj \mathfrak{M}(v, p^rw)\]
if $p^r\mid v$ and empty otherwise. 
\end{enumerate}
\end{corollary}
\begin{proof}
For (1),  the vector space $W$ with dimension $p^rw$ is of the form $W_0\otimes L_{(r)}$, where $W_0$ has dimension $w$ and $(\mu_p)^r$ acts on $W_0$ trivially and the action on $L_{(r)}$ has the weight space decomposition 
$L_{(r)}=\oplus_{\alpha\in (\mu_p^*)^r }\C_{\alpha}$, where $\C_{\alpha}$ are all one dimensional. 
Thus, the weight space decomposition of $W$ is $W=\oplus_{\alpha\in (\mu_p^*)^r} (W_{0}\otimes \C_{\alpha})$. Lemma \ref{lem:prodFix} implies (1). 

For (2), we first note that the subgroup $((\mu_p)^p)^r$ of $G_r$ has the same fixed-point locus as $(\mu_p)^r$. Indeed, by Remark~\ref{rmk:Heis}, for $j\geq 2$ the factor $\mu_p^{(j)}$ in each copy of $G$ acts on $L$ by $\xi^{j-1}\rho(a^{(1)})$, that is, in the same way as $\mu_p^{(1)}$ up to scalar matrices, and the scalar matrices act trivially on $\mathfrak{M}(v, p^rw)$ by Corollary~\ref{cor:trivial}. The group $G_r$ is generated by $((\mu_p)^p)^r$ and $(\Z/p)^r$, and the action of $(\Z/p)^r$ is by permuting the $p^r$-factors in the r.h.s of \eqref{M:fix}. Therefore, the r.h.s of \eqref{M:fix} is invariant under $(\Z/p)^r$ only when $v^1=v^2=\cdots =v^{p^r}=\frac{v}{p^r}$, and the fixed locus is the diagonal $\mathfrak{M}(\frac{v}{p^r}, w)$ inside the product $\prod_{p^r}( \mathfrak{M}(\frac{v}{p^r}, w))$.
\end{proof}
\subsection{Mixed weight}\label{subsec:mixed}
We introduce the notion of $p$-adic vector space. 
A $p$-adic vector space is a complex vector space together with the structure of a representation of $G_h$ of the following form
\begin{equation}\label{eq:Wdecomp}
W=(W_0\otimes L_{(0)})\oplus (W_1\otimes L_{(1)}) \oplus \cdots \oplus (W_{h}\otimes L_{(h)}) , 
\end{equation}
where for $i\leq h$, the representation $L_{(i)}$ of $G_h$ is via the projection $G_h\to G_i$ to the first $i$-factors. 
We call the $W_i\otimes L_{(i)}$ the isotypical components of $W$. 

Let $w=\dim(W)$ and $w_i=\dim(W_i)$. As $\dim(L_{(i)})=p^i$, taking the dimension of 
\eqref{eq:Wdecomp}, we have the p-adic decomposition
\[
w=w_0+pw_1+\cdots +p^{h} w_{h}. 
\]
\begin{lemma}\label{lem:mixedfix}
Let $W$ be a $p$-adic vector space.  
    Let $G_h=(\Z/p\Z\ltimes \mu_p^p)^h$. 
    We have $$
    \mathfrak{M}(W)^{[G_h, G_h]}\cong
    \mathfrak{M}(W_0)\times 
    \mathfrak{M}(W_1\otimes L_{(1)})\times \cdots \times \mathfrak{M}(W_h\otimes L_{(h)}). 
    $$
\end{lemma}
\begin{proof}
We first recall the action of $G_h$ on $W$.  
For each $i=0, \cdots, h$, we have an epimorphism  
$
G_{h}\surj G_{i}
$
of projection to the first $i$-factors. 
This gives group homomorphisms 
\[
G_{h}\surj G_{i} \xrightarrow{\rho} \GL(L_{(i)}), \forall i=0, \cdots, h. 
\]
Note that when $i=0$, $G_{0}=\{1\}$ is the trivial group. 
Thus, we have group homomorphisms
\[
G_h \to \oplus_{i=0}^{h} G_i \to \oplus_{i=0}^{h}\GL(W_i\otimes L_{(i)})\inj \GL(W). 
\]
It induces a group homomorphism
\begin{equation}\label{eq:mapfromGG}
[G_h, G_h]\to \oplus_{i=0}^h [G_i, G_i] \to \oplus_{i=0}^h\GL(W_i\otimes L_{(i)}). 
\end{equation}
We then examine the image of $[G_h, G_h]$. 
By Lemma \ref{lmm:GG} (1), the image of $[G_h, G_h]$ lands in $T_{w}\subset \GL(W)$. 
For $i=1$, we have $[G_1, G_1]\subset (\mu_p)^p$, let $a^{(k)}$ be the generator of the $k$-th factor $\mu_p^{(k)}$ of $(\mu_p)^p$, where $k=1, \cdots, p$. Then, $[G_1, G_1]$ is generated by 
\[
a^{(2)}(a^{(1)})^{-1}=bab^{-1}a^{-1}, 
a^{(3)}(a^{(2)})^{-1}, \cdots , 
a^{(p)}(a^{(p-1)})^{-1}. 
\]
By the computation \eqref{eqGG} (see also Example \ref{ex:p=3}), 
$a^{(k)}(a^{(k-1)})^{-1}\mapsto \xi\id_{ L_{(1)}}$. Therefore, the image of $[G_1, G_1]$ in $\GL(L_{(1)})$ is the subgroup generated by $\xi\id_{L_{(1)}}$. 

Similarly, write $\GL(L_{(2)})=\GL(L_{(1)}\otimes L_{(1)})$ and $G_2=G_1\times G_1$. 
As $[G_1, G_1]\to \langle \xi \id_{L_{(1)}} \rangle\subset \GL(L_{(1)})$, we have
\begin{align*}
&[G_2, G_2]
=[G_1, G_1]\times [G_1, G_1]\\
\to &\langle \xi \id_{L_{(1)}}\otimes \id_{L_{(1)}}, 
\id_{L_{(1)}}\otimes \xi \id_{L_{(1)}} 
\rangle=
\langle \xi \id_{L_{(2)}}
\rangle
\subset \GL(L_{(1)}\otimes L_{(1)})=\GL(L_{(2)}).
\end{align*}
Therefore, the image of $[G_2, G_2]$ in $\GL(L_{(2)})$ is the subgroup $\Z/p$ generated by $\xi\id_{L_{(2)}}$. In general, the image of $[G_i, G_i]$ in $\GL(L_{(i)})=\GL(L_{(1)}\otimes \cdots \otimes L_{(1)})$ is the subgroup $\Z/p$ generated by $\xi\id_{L_{(i)}}$. In other words, the homomorphism \eqref{eq:mapfromGG} factors through $\{1\}\oplus \oplus_{i=1}^{h}(\Z/p)$
\[
\xymatrix{
[G_h, G_h] \ar[r]\ar@{->>}[d] & \oplus_{i=0}^{h}\GL(W_i\otimes L_{(i)})\\
\{1\}\oplus \oplus_{i=1}^{h}(\Z/p) \ar@{^{(}->}[ru] &
}
\] for $i>0$. 

Note that for different $i$, $W_i\otimes L_{(i)}$ has different $\{1\}\oplus \oplus_{i=1}^{h}(\Z/p)$-characters. Lemma \ref{lem:prodFix} implies the conclusion. 
\end{proof}

\section{Frobenius homomorphisms of convolution algebras}\label{sec:concl}
In this section, we apply the results in \S\ref{sec:AB} and \S\ref{eq:secConv} to quiver varieties. We define an algebra homomorphism from the convolution algebra associated to Morava $E$-theory $E_n^*$ to the convolution algebra for the cohomology theory $C_{n-2r}^*(-)$, a base change of $L_{K(n-2r)}E_n^*$ whose coefficient ring was introduced by Stapleton \cite{St} in his construction of transchromatic character maps and is recalled in \S\ref{sec:fgl}. This homomorphism has the effect of shrinking the weight $p^r w$ by a factor of $p^r$. 
\subsection{Group actions and fixed loci}
Let $W$ be the vector space $W_0\otimes L_{(r)}$ with $\dim(W)=p^rw$ and $\dim(W_0)=w$. By Lemma \ref{lmm:GrGr}(1), the group homomorphism from $G_r$ to $\GL(W)$ in \eqref{eq:gp} induces a group homomorphism 
\begin{align*}
&G_r\times ( \GL_{w}\times \C^*_{q})\to \GL_{p^rw}\times \C^*_{q}, 
\end{align*}
where the embedding from $\GL_w$ to $\GL_{p^rw}$ is given by $\GL_w\cong \GL(W_0)\subset \GL(W)\cong \GL_{p^rw}$.
Furthermore, by Lemmas \ref{lmm:GG} and \ref{lmm:GrGr}(2), we have 
\begin{align*}
&
G_r/[G_r, G_r]\times ( \GL_{w}\times \C^*_{q})
\cong (\Z/p\Z\times \mu_p)^r
\times ( \GL_{w}\times \C^*_{q})\to (\mathbb{P}\GL)_{p^rw}\times \C^*_{q},  
\end{align*}

By Corollary \ref{cor:trivial}, $(\mathbb{P}\GL)_{p^rw}\times \C^*_{q}$ acts on $\mathfrak{M}(v, p^rw)$.  Thus, the group homomorphism above gives an action of 
$(\Z/p\Z\times \mu_p)^r
\times ( \GL_{w}\times \C^*_{q})$ on $\mathfrak{M}(v, p^rw)$.

Let $T_w\subset \GL_{w}$  be the maximal torus, embedded as a subgroup of $\GL_{p^r w}$ via the diagonal $\Delta: \GL_w\to \GL_{p^rw}$. 
We will use the action of the abelian group
\begin{equation}\label{A:abgrou}
A=(\Z/p \times \mu_p)^r \times (T_w\times \C^*_{q}) \cong (\Z/p)^{2r}\times \mathbb{T}
\end{equation}
on $\mathfrak{M}(v, p^rw)$, where $\mathbb{T}:=T_w\times \C^*_{q}$. Let $A_r:=(\Z/p \times \mu_p)^r\cong (\Z/p)^{2r}$ be the subgroup of $A$. We also write
\[
\mathbb{G}_w:=\GL_w\times\C^*_{q},\qquad A':=A_r\times\mathbb{G}_w.
\]
The group $A'$ acts on $\mathfrak{M}(v,p^rw)$ through the homomorphism above, and $A=A_r\times\bbT$ is a subgroup of $A'$. Since the $G_r$-action on $\mathfrak{M}(v, p^rw)$ factors through $A_r$, Corollary \ref{cor:fixed points} gives the fixed-point locus 
\[
\mathfrak{M}(v, p^rw)^{A_r}\cong \begin{cases}
\mathfrak{M}(\frac{v}{p^r}, w), & \text{if $p^r\mid v$}, \\
\emptyset, & \text{otherwise}. 
\end{cases}
\]

\subsection{Coefficient rings and localization}\label{subsec:GLtarget}
For a Morava $E$-theory $\calE$, recall the ring $L_t=L_{K(t)}E^0_n$ from \eqref{eq:Lt}, where $L_{K(t)}E_n$ is the Bousfield localization of $E_n$ with respect to $K(t)$. The localization map $E_n\to L_{K(t)}E_n$ is a map of ring spectra. So $L_{K(t)}E_n$ is complex oriented, with the formal group law obtained from that of $E_n$ by base change, and it is even periodic, with coefficient ring $L_{K(t)}E_n^*=L_t\otimes_{E_n^0}E_n^*=L_t[u^{\pm1}]$.

Let $\bbT$ be a torus of rank $d$. We fix an isomorphism $\bbT\cong(\C^*)^d$, and we denote by $\epsilon_1, \dots, \epsilon_d$ the corresponding basis of the character group of $\bbT$. For $m\geq 0$, we consider the finite-dimensional approximations
\[
(E\bbT)^{(m)}:=(\C^{m+1}\setminus\{0\})^d\longrightarrow (B\bbT)^{(m)}:=(E\bbT)^{(m)}/\bbT=(\PP^m)^d
\]
of the universal $\bbT$-bundle. These are the Borel--Totaro approximations \cite{To}; their inclusions induce closed embeddings $(B\bbT)^{(m)}\inj(B\bbT)^{(m+1)}$.

The ring $C_{t}=S^{-1} (L_t \otimes_{E^0_n} E^0_n(B\Lambda))$, where $\Lambda=(\Z/p)^{n-t}$, is defined in \eqref{eq:RingC}. We define the graded ring
\[
C_t^*:=C_t\otimes_{L_t}L_{K(t)}E_n^*=C_t[u^{\pm1}]=S^{-1}\bigl(L_{K(t)}E_n^*\otimes_{E_n^*}E_n^*(B\Lambda)\bigr),
\]
which is the graded analogue of \eqref{eq:RingC}. Since $E_n^*(B\Lambda)=E_n^0(B\Lambda)[u^{\pm1}]$, the map $E_n^0(B\Lambda) \to C_t$ extends to a map of graded rings $E_n^*(B\Lambda) \to C_t^*$ sending $u$ to $u$ (see \cite[\S3.10]{St}). Let \(C_t^*(-)\) be the cohomology theory on finite CW complexes defined by
\[
C_t^*(X)
=
C_t \otimes_{L_t} L_{K(t)}E_n^*(X)
\cong
C_t^* \otimes_{L_{K(t)}E_n^*} L_{K(t)}E_n^*(X);
\]
it is a cohomology theory because $C_t$ is flat over $L_t$. 
Set
\[
C_t^*(B\bbT):=\varprojlim_m C_t^*((B\bbT)^{(m)}).
\]
The next lemma collects the properties of this ring needed for localization.

\begin{lemma}\label{lem:CtBT}
Let $0\leq t<n$, let $\Lambda=(\Z/p)^{n-t}$, and let $\bbT\cong(\C^*)^d$ be a torus. For $i=1, \dots, d$, let $x_i:=c_1(\epsilon_i)$ be the first Chern class of the line bundle on $(B\bbT)^{(m)}$ associated with the character $\epsilon_i$. Here, as in \cite{HKR} and \cite{St}, we use the periodicity element $u$ to regard the first Chern classes of line bundles as elements of degree zero, so that the formal group law $F$ is defined over $E_n^0$.
\begin{enumerate}
\item The ring $C_t$ is Noetherian, non-zero, and flat over $E_n^0(B\Lambda)$.
\item For every non-zero character $\alpha\in\Lambda^*$, the Euler class $e_\Lambda(\alpha)=c_1(\alpha)\in E_n^0(B\Lambda)$ is invertible in $C_t$.
\item For every $m\geq 0$, we have $C_t^*\bigl((B\bbT)^{(m)}\bigr)\cong C_t^*[x_1, \dots, x_d]/(x_1^{m+1}, \dots, x_d^{m+1})$, and the restriction map from $(B\bbT)^{(m+1)}$ to $(B\bbT)^{(m)}$ is the natural surjection. Consequently,
\[
C_t^*(B\bbT)\cong C_t[[x_1, \dots, x_d]][u^{\pm1}].
\]
In particular, the ring $C_t^*(B\bbT)$ is non-zero, the augmentation $C_t^*(B\bbT)\to C_t^*$, $x_i\mapsto 0$, is surjective, and $C_t^0(B\bbT)$ is complete and separated with respect to the ideal $(x_1, \dots, x_d)$, which contains $c_1(\lambda)$ for every character $\lambda$ of $\bbT$.
\item We have $\calE_{\Lambda\times\bbT}(\pt)=E_n^*(B\Lambda\times B\bbT)\cong E_n^0(B\Lambda)[[x_1, \dots, x_d]][u^{\pm1}]$. The maps $E_n^*(B\Lambda)\to C_t^*$ and $E_n\to L_{K(t)}E_n$ induce a ring homomorphism
\begin{equation}\label{eq:EACt}
\calE_{\Lambda\times\bbT}(\pt)\longrightarrow C_t^*(B\bbT),
\end{equation}
which is given by applying the map $E_n^0(B\Lambda)\to C_t$ to the coefficients of the power series. This homomorphism is flat.
\end{enumerate}
\end{lemma}
\begin{proof}
(1) The ring $E_n^0$ is Noetherian. The ring $L_t$ is obtained from $E_n^0$ by inverting $u_t$ and completing with respect to the ideal $I_t$ if $t>0$ (see \eqref{eq:Lt}), and by inverting $p$ if $t=0$; so $L_t$ is Noetherian and flat over $E_n^0$. Since $E_n^0(B\Lambda)$ is a free $E_n^0$-module of finite rank \cite[Proposition~2.2 and Corollary~2.9]{St}, the ring $L_t\otimes_{E_n^0}E_n^0(B\Lambda)$ is finite and free over $L_t$, hence Noetherian, and it is flat over $E_n^0(B\Lambda)$. Both properties are inherited by its localization $C_t$. It remains to show that $C_t\neq0$. If $t>0$, the map $L_t/I_t\to C_t/(I_t\cdot C_t)$ is faithfully flat by Theorem~\ref{thm:HKR_St}(1), and $L_t/I_t\neq 0$; so $C_t/(I_t\cdot C_t)\neq0$. If $t=0$, the ring $C_0[u^{\pm1}]=L_1(E^*)$ is faithfully flat over $p^{-1}E^*$ by Theorem~\ref{thm:HKR_St}(2), and $p^{-1}E^*\neq 0$ by the HKR axioms.

(2) We use the notation of \S\ref{HKR_St} with $k=1$. Let $\calO_{\mathbb{G}[p]}=L_t\otimes_{E_n^0}E_n^0[\![x]\!]/([p]_F(x))$, and let $\calO_{\mathbb{G}_{et}[p]}\cong L_t[y]/(j_1(y))\to\calO_{\mathbb{G}[p]}$ be the homomorphism corresponding to the quotient map $\mathbb{G}[p]\to\mathbb{G}_{et}[p]$. The image of $y$ in $\calO_{\mathbb{G}[p]}$ restricts to zero on the subgroup $\mathbb{G}_0[p]$ (see the discussion before \cite[Proposition~2.5]{St}), and the zero section of $\mathbb{G}[p]$ factors through $\mathbb{G}_0[p]$. Hence the image of $y$ lies in the kernel of the map $\calO_{\mathbb{G}[p]}\to L_t$, $x\mapsto0$, which is the ideal generated by $x$; that is, $y=x\cdot z$ for some $z\in\calO_{\mathbb{G}[p]}$. Under the isomorphism of \cite[Lemma~2.11]{St}, the identity map of $L_t\otimes_{E_n^0}E_n^0(B\Lambda)$ corresponds to the homomorphism $\psi: \Lambda^*\to \mathbb{G}[p]$ whose value at $\alpha$ is the point with coordinate $x=c_1(\alpha)$, and $\phi_{\text{can}}$ is the composition of $\psi$ with the quotient map. Evaluating the relation $y=x\cdot z$ at the point $\psi(\alpha)$, we get
\[
\phi_{\text{can}, y}(\alpha)=c_1(\alpha)\cdot \psi(\alpha)^*(z)\qquad\text{in } L_t\otimes_{E_n^0}E_n^0(B\Lambda).
\]
For $\alpha\neq 0$, the left-hand side is a unit in $C_t$ by the definition \eqref{eq:RingC}. Therefore $c_1(\alpha)$ is a unit in $C_t$.

(3) Since $L_{K(t)}E_n$ is complex oriented, the projective bundle formula gives
\[
L_{K(t)}E_n^*\bigl((\PP^m)^d\bigr)\cong L_{K(t)}E_n^*[x_1, \dots, x_d]/(x_1^{m+1}, \dots, x_d^{m+1}),
\]
which is a free $L_{K(t)}E_n^*$-module of finite rank, and the restriction from $(\PP^{m+1})^d$ to $(\PP^{m})^d$ maps $x_i$ to $x_i$. Applying $C_t\otimes_{L_t}-$ gives the first two assertions, and passing to the limit in each degree gives the formula for $C_t^*(B\bbT)$. The remaining assertions follow from this formula, from (1), and from the formula $c_1(\lambda)=[a_1]_F(x_1)+_F\cdots+_F[a_d]_F(x_d)$ for the character $\lambda=\sum_ia_i\epsilon_i$.

(4) The first assertion follows in the same way from the projective bundle formula for $E_n$, applied to the products of $(\PP^m)^d$ with finite-dimensional approximations of $B\Lambda$. The homomorphism \eqref{eq:EACt} is the limit over $m$ of the maps
\[
E_n^*\bigl(B\Lambda\times(\PP^m)^d\bigr)\cong E_n^*(B\Lambda)\otimes_{E_n^*}E_n^*\bigl((\PP^m)^d\bigr)\longrightarrow C_t^*\otimes_{L_{K(t)}E_n^*}L_{K(t)}E_n^*\bigl((\PP^m)^d\bigr)=C_t^*\bigl((\PP^m)^d\bigr),
\]
which map $x_i$ to $x_i$; this gives its description on the coefficients. To prove the flatness, it suffices to consider the parts of degree zero, $\mathcal{P}:=E_n^0(B\Lambda)[[x_1, \dots, x_d]]\to\mathcal{P}':=C_t[[x_1, \dots, x_d]]$. Both rings are Noetherian, by (1). Let $J:=(x_1, \dots, x_d)\subset\mathcal{P}$. The ring $\mathcal{P}'$ is complete with respect to $J\mathcal{P}'$; so $J\mathcal{P}'$ is contained in the Jacobson radical of $\mathcal{P}'$, and every finitely generated $\mathcal{P}'$-module is $J$-adically separated. Moreover, for every $k\geq1$, the ring $\mathcal{P}'/J^k\mathcal{P}'\cong C_t\otimes_{E_n^0(B\Lambda)}\mathcal{P}/J^k$ is flat over $\mathcal{P}/J^k$, by (1). By the local criterion of flatness \cite[Theorem~22.3]{Ma86}, $\mathcal{P}'$ is flat over $\mathcal{P}$.
\end{proof}
In particular, the ring $C_t^*(B\mathbb T)$ is complete with respect to the $\mathbb T$-character topology, i.e., the topology defined by the ideal generated by the elements $c_1(\lambda)$, where $\lambda$ ranges over the characters of $\mathbb T$; this is the ideal $(x_1, \dots, x_d)$.

From now on, we assume that $r\geq 1$ and $2r\leq n$, and we let $t=n-2r$. Thus $0\leq t<n$, so that the ring $C_t=C_{n-2r}$ of \S\ref{sec:fgl} is defined, with $\Lambda=(\Z/p)^{n-t}=(\Z/p)^{2r}$. We fix an isomorphism $\Lambda\cong A_r$, so that $E_n^*(B\Lambda)=\calE_{A_r}(\pt)$ and $\calE_{\Lambda\times\bbT}(\pt)=\calE_A(\pt)$, where $A=A_r\times \bbT$. We regard $C_{n-2r}^*(B\bbT)$ as an $\calE_A(\pt)$-algebra by means of the homomorphism \eqref{eq:EACt}; all the tensor products $-\otimes_{\calE_A(\pt)}C_{n-2r}^*(B\bbT)$ below are formed with respect to it.

\begin{corollary}\label{cor:hypinv}
The homomorphism $\calE_A(\pt)\to R:=C_{n-2r}^*(B\bbT)$ of \eqref{eq:EACt} satisfies the assumptions of Corollary~\ref{cor:inv} for $G=A$, $H=A_r$ and $G'=\bbT$: it is flat; for every non-trivial character $\xi$ of $A_r$, the class $e_A(\xi\boxtimes 1)=c_1(\xi)$ is invertible in $R$; and $R$ is complete with respect to $c_1(\lambda)$, for every character $\lambda$ of $\bbT$. Consequently:
\begin{enumerate}
\item The class $e_{A}(\xi\boxtimes \lambda)=c_1(\xi)+_Fc_1(\lambda)$ is invertible in $C_{n-2r}^*(B\mathbb{T})$, for every non-trivial character $\xi$ of $A_r$ and every character $\lambda$ of $\mathbb{T}$.
\item Let $Y$ be a smooth $A$-variety on which $A_r$ acts trivially, and let $E$ be an $A$-equivariant vector bundle on $Y$ whose multiplicity bundle for the trivial character of $A_r$ is zero. Then $e_A(E)$ is invertible in $\calE_A(Y)\otimes_{\calE_A(\pt)}C_{n-2r}^*(B\bbT)$.
\end{enumerate}
\end{corollary}
\begin{proof}
The flatness is Lemma~\ref{lem:CtBT}(4). By Lemma~\ref{lem:CtBT}(2), the class $c_1(\xi)$ is invertible in $C_{n-2r}$, hence in $R$. By Lemma~\ref{lem:CtBT}(3), the ring $C_{n-2r}^0(B\bbT)$ is complete with respect to the ideal $(x_1, \dots, x_d)$, and this ideal contains $c_1(\lambda)$. In particular, the series \eqref{eq:expc1} converges; this is what the completeness is used for in the proof of Corollary~\ref{cor:inv}. Now (1) is the first step of that proof, and (2) is the statement of the corollary.
\end{proof}

\begin{remark}\label{rmk:nonzero}
Under the assumption $2r\leq n$, the rings $C_{n-2r}$ and $C_{n-2r}^*(B\mathbb{T})$ are non-zero. For $C_t$, with $0\leq t<n$, this is Lemma~\ref{lem:CtBT}(1): for $t>0$, the map $L_t / I_t \to C_t / (I_t \cdot C_t)$ is faithfully flat by Theorem~\ref{thm:HKR_St} with $k=1$, and $L_t/I_t\neq0$; for $t=0$, the ring $L_1(E^*)=C_0[u^{\pm1}]$ is finite and faithfully flat over $p^{-1}E^*$, which is non-zero. The ring $C_t^*(B\bbT)$ is defined as an inverse limit over the approximations $(B\bbT)^{(m)}$. The transition maps of this inverse system are surjective, and the limit is the ring $C_t[[x_1, \dots, x_d]][u^{\pm1}]$ of formal power series (Lemma~\ref{lem:CtBT}(3)); it surjects onto $C_t^*=C_t^*(\pt)\neq0$. Finally, $p$ is a non-zero-divisor in $C_t$ and in $C_t^*(B\bbT)$, since these rings are flat over the domain $E_n^0$.
\end{remark}

We now consider the coefficient ring for $\mathbb{G}_w$-equivariance.

Write $W_0=(W_{0,i})_{i\in I}$ and $w=(w_i)_{i\in I}$, with $w_i=\dim W_{0,i}$, so that $\GL_w=\prod_{i\in I}\GL(W_{0,i})$. Let $\fS_w:=\prod_{i\in I}\fS_{w_i}$ be its Weyl group. For $m\geq\max_iw_i$, use the approximations
\begin{align*}
(E\mathbb{G}_w)^{(m)}&:=\prod_{i\in I}\operatorname{Surj}(\C^{m+1},W_{0,i})\times(\C^{m+1}\setminus\{0\}),\\
(B\mathbb{G}_w)^{(m)}&:=(E\mathbb{G}_w)^{(m)}/\mathbb{G}_w\cong\prod_{i\in I}\Gr_{w_i}(\C^{m+1})\times\PP^m.
\end{align*}
Here $\operatorname{Surj}(\C^{m+1},W_{0,i})$ is the variety of surjections, and $\Gr_k(\C^{m+1})$ parametrizes $k$-dimensional quotients. The action is free and the complement has codimension tending to infinity. For a smooth $\mathbb{G}_w$-variety $X$, let
\[
C_t^*(B\mathbb{G}_w):=\varprojlim_m C_t^*((B\mathbb{G}_w)^{(m)}),\qquad
C^*_{t,\mathbb{G}_w}(X):=\varprojlim_m C_t^*((E\mathbb{G}_w)^{(m)}\times_{\mathbb{G}_w}X).
\]
For $t=n-2r$, set $R':=C_t^*(B\mathbb{G}_w)$ and $R:=C_t^*(B\bbT)$. The latter is an $\calE_A(\pt)$-algebra by \eqref{eq:EACt}.
The following is standard, and we skip the proof. 
\begin{lemma}\label{lem:CtBG}
For $i\in I$ and $1\leq k\leq w_i$. Let $x_{i,1}, \dots, x_{i,w_i}$ be the first Chern classes of the characters of $T_w$ on $W_{0,i}$, and  let $x_0$ be the first Chern class of the line bundle associated with the identity character of $\C^*_{q}$, so that $R=C_t[[x_0, x_{i,j}]][u^{\pm1}]$ by Lemma~\ref{lem:CtBT}(3). 
Let $c_{i,k}$ be the $k$-th Chern class of the vector bundle $(E\mathbb{G}_w)^{(m)}\times_{\mathbb{G}_w}W_{0,i}$ on $(B\mathbb{G}_w)^{(m)}$.
\begin{enumerate}
\item We have $R':=C_t^*(B\mathbb{G}_w)\cong C_t[[x_0, c_{i,k}]][u^{\pm1}]$.
\item We have $\calE_{A'}(\pt)=E_n^*(BA_r\times B\mathbb{G}_w)\cong E_n^0(BA_r)[[x_0, c_{i,k}]][u^{\pm1}]$. 
\Omit{Let $\calE_{A'}(\pt)\to R'$ be the homomorphism given by applying the map $E_n^0(BA_r)=E_n^0(B\Lambda)\to C_t$ to the coefficients, and let $\iota:R'\to R$ be the homomorphism of $C_t^*$-algebras with $\iota(x_0)=x_0$ and $\iota(c_{i,k})=e_k(x_{i,1}, \dots, x_{i,w_i})$, the $k$-th elementary symmetric polynomial. Then the following diagram commutes, where the left vertical map is the change of groups and the bottom map is \eqref{eq:EACt}:
\[
\xymatrix{
\calE_{A'}(\pt)\ar[r]\ar[d] & R'\ar[d]^{\iota}\\
\calE_{A}(\pt)\ar[r] & R.
}
\]}
\item Let $\iota: R'\to R$ be the homomorphism, $x_0\mapsto x_0$, $c_{i,k}\mapsto e_k(x_{i,1}, \dots, x_{i,w_i})$ the $k$-th elementary symmetric polynomial. 
Then, $\iota$ is injective, and $R$ is a free $R'$-module of rank $|\fS_w|$. In particular, $R$ is faithfully flat over $R'$.
\item Let $Y$ be a smooth $A'$-variety, and let $Z\subseteq Y$ be an $A'$-stable closed subset. Then the change of groups induces an isomorphism
\[
\calE_{A'}(Y)_Z\otimes_{\calE_{A'}(\pt)}\calE_A(\pt)\xrightarrow{\ \cong\ }\calE_A(Y)_Z,
\]
which is compatible with pullbacks, with pushforwards along proper maps and with products. 
\end{enumerate}
\end{lemma}

\subsection{Frobenius maps and convolution}
Recall the homomorphism
\[
A'\longrightarrow (\mathbb{P}\GL)_{p^rw}\times\C^*_{q}
\]
of \S\ref{sec:concl}. It extends the homomorphism from $A=A_r\times\bbT$ in \eqref{A:abgrou}. The group $\mathbb{G}_w$ acts on $\fM(v,p^rw)^{A_r}$, and the isomorphism of Corollary~\ref{cor:fixed points}
\[
\fM(v,p^rw)^{A_r}\cong\fM(v/p^r,w)
\]
is $\mathbb{G}_w$-equivariant when $p^r\mid v$. Indeed, the graded group $\GL_w=\prod_i\GL(W_{0,i})$ acts on $W_0\otimes L_{(r)}$ through the first factor and commutes with the action used to construct the fixed-point isomorphism. If $p^r\nmid v$, the fixed locus is empty.

We use $t=n-2r$, the ring $R'=C_t^*(B\mathbb{G}_w)$, the equivariant theory $C^*_{t,\mathbb{G}_w}(-)$ and the homomorphism $\calE_{A'}(\pt)\to R'$ from \S\ref{subsec:GLtarget}. In particular, for any $A'$-variety $Y$ on which $A_r$ acts trivially, we have the natural map
\begin{equation}\label{eq:natGL}
\calE_{A'}(Y)\otimes_{\calE_{A'}(\pt)}R'
\cong\calE_{\mathbb{G}_w}(Y)\otimes_{\calE_{\mathbb{G}_w}(\pt)}R'
\longrightarrow C^*_{t,\mathbb{G}_w}(Y).
\end{equation}
Here and below, when $Y$ denotes a possibly singular closed subset, both sides use cohomology with supports in the corresponding smooth ambient variety. We explain the maps and their compatibility with convolution in Lemma~\ref{lem:fixed-coeff} below.

\begin{lemma}\label{lem:fixed-coeff}
Let $X$ be a smooth $\mathbb{G}_w$-variety and $Y\subseteq X$ a $\mathbb{G}_w$-stable closed subvariety, with $A'$ acting through $\mathbb{G}_w$. There is a natural isomorphism
\[
\calE_{A'}(X)_Y\cong
\calE_{\mathbb{G}_w}(X)_Y\otimes_{E_n^*}E_n^*(BA_r),
\]
and hence a natural map
\[
\calE_{A'}(X)_Y\otimes_{\calE_{A'}(\pt)}R'
\longrightarrow C^*_{t,\mathbb{G}_w}(X)_Y.
\]
Both maps commute with pullback, products and proper pushforward whenever these are defined. For $Y=X$ this is the map used in \eqref{eq:natGL}; for a closed subset it is the corresponding map with supports.
\end{lemma}
\begin{proof}
The $A'$-Borel construction of the pair $(X,X\setminus Y)$ is the product of $BA_r$ with the $\mathbb{G}_w$-Borel construction of that pair. By \cite[Corollaries~5.10--5.11]{HKR}, $E_n^*(BA_r)$ is a finite free $E_n^*$-module and the exterior product with it is an isomorphism for every space. Applying this to both spaces in the pair and using the long exact sequences of the pairs gives the displayed isomorphism by the five lemma. Finite freeness makes tensoring with $E_n^*(BA_r)$ exact.

For each approximation $(E\mathbb{G}_w)^{(m)}$, the coefficient maps $E_n^*\to L_{K(t)}E_n^*\to C_t^*$ induce a map from the $E_n$-cohomology of the Borel pair to its $C_t$-cohomology. Passing to the inverse limit gives
\[
\rho_{X,Y}:\calE_{\mathbb{G}_w}(X)_Y\longrightarrow C^*_{t,\mathbb{G}_w}(X)_Y.
\]
Here $C^*_{t,\mathbb{G}_w}(X)_Y$ is the inverse limit of the cohomology with supports in the finite-dimensional Borel approximations, as in \S\ref{subsec:conv}. Multiplying the image of $\rho_{X,Y}$ by the image of $R'=C_t^*(B\mathbb{G}_w)$ gives an $\calE_{\mathbb{G}_w}(\pt)$-balanced map
\[
\calE_{\mathbb{G}_w}(X)_Y\otimes_{\calE_{\mathbb{G}_w}(\pt)}R'
\longrightarrow C^*_{t,\mathbb{G}_w}(X)_Y.
\]
Combining this with the K\"unneth isomorphism and the coefficient map $E_n^*(BA_r)\to C_t^*$ gives the above map. All constructions are natural for pairs; the coefficient maps preserve orientations and Thom classes. Consequently pullback, products and proper pushforward commute at each finite approximation and hence also after passing to the inverse limit. No commutation of tensor product with this inverse limit is asserted.
\end{proof}

For any $v\in\N^I$, let $\Psi_{r,v}$ be the composition
\begin{enumerate}
\item the change of group map
$\calE_{(\mathbb{P}\GL)_{p^rw}\times\C^*_{q}}(\fM(v,p^rw))\to\calE_{A'}(\fM(v,p^rw))$;
\item the pullback along the inclusion $\Delta:\fM(v,p^rw)^{A_r}\inj\fM(v,p^rw)$, followed by base change to $R'$;
\item the natural map \eqref{eq:natGL} for $Y=\fM(v,p^rw)^{A_r}$.
\end{enumerate}
Thus $\Psi_{r,v}=0$ if $p^r\nmid v$, and otherwise its target is $C^*_{t,\mathbb{G}_w}(\fM(v/p^r,w))$.

Recall the Steinberg variety $Z(v_1,v_2;p^rw)=\fM(v_1,p^rw)\times_{\fM_0(\infty,p^rw)}\fM(v_2,p^rw)$, and write $Z(p^rw)$ when the dimension vectors are omitted. Let $\Phi_r$ be the composition
\begin{enumerate}
\item the change of group map $\calE_{(\mathbb{P}\GL)_{p^rw}\times\C^*_{q}}(Z(p^rw))\to\calE_{A'}(Z(p^rw))$;
\item the restriction with supports $\Delta^*$ to $Z(p^rw)^{A_r}$, followed by base change to $R'$ and multiplication by $1\boxtimes e_2^{-1}$;
\item the natural map \eqref{eq:natGL} for $Y=Z(p^rw)^{A_r}$.
\end{enumerate}
Here, on the component $Z(v_1,v_2;p^rw)\subseteq\fM_1\times\fM_2$, we write $\fM_i=\fM(v_i,p^rw)$ and $Z(v_1,v_2;p^rw)^{A_r}=Z(v_1,v_2;p^rw)\cap(\fM_1^{A_r}\times\fM_2^{A_r})$. The restriction $\Delta^*$ is the pullback for the corresponding map of pairs. The class $e_2$ is the $A'$-equivariant Euler class of the normal bundle of $\fM_2^{A_r}$ in $\fM_2$; it is invertible after base change to $R'$ by Lemma~\ref{lem:CtBG}(3)--(4) and Corollary~\ref{cor:hypinv}(2). The factor $1\boxtimes e_2^{-1}$ denotes the pullback of $e_2^{-1}$ along the second projection. If $p^r$ does not divide both $v_1$ and $v_2$, this component of $\Phi_r$ is zero. Otherwise, the fixed Steinberg variety is identified with $Z(v_1/p^r,v_2/p^r;w)$ by the following lemma.

\begin{lemma}\label{lem:fixed-steinberg}
If $p^r|v_1$ and $p^r| v_2$, Corollary~\ref{cor:fixed points} implies the isomorphism \[
Z(v_1,v_2;p^rw)^{A_r}\cong Z(v_1/p^r,v_2/p^r;w).
\]
\end{lemma}
\begin{theorem}\label{thm:alg}
Assume $r\geq1$ and $2r\leq n$.
\begin{enumerate}
\item The map
\[
\Phi_r:\calE_{(\mathbb{P}\GL)_{p^rw}\times\C^*_{q}}(Z(p^rw))\longrightarrow C^*_{n-2r,\mathbb{G}_w}(Z(w))
\]
is an algebra homomorphism.
\item We have the commutative diagram
\[
\xymatrix{
\calE_{(\mathbb{P}\GL)_{p^rw}\times\C^*_{q}}(Z(p^rw))\otimes\calE_{(\mathbb{P}\GL)_{p^rw}\times\C^*_{q}}(\fM(p^rw))\ar[r]\ar[d]^{\Phi_r\otimes\Psi_r}&\calE_{(\mathbb{P}\GL)_{p^rw}\times\C^*_{q}}(\fM(p^rw))\ar[d]^{\Psi_r}\\
C^*_{n-2r,\mathbb{G}_w}(Z(w))\otimes C^*_{n-2r,\mathbb{G}_w}(\fM(w))\ar[r]&C^*_{n-2r,\mathbb{G}_w}(\fM(w)),
}
\]
where the horizontal maps are the convolution actions.
\end{enumerate}
\end{theorem}
\begin{proof}
We verify Proposition~\ref{cor:localization_convolution}(2) for the normal subgroup $A_r\subset A'$ and the coefficient algebra $R'$. Let $X_i$ be $\fM(v_i,p^rw)$ or a point, and let $Z_{ij}\subset X_i\times X_j$ be an $A'$-stable closed subset. The fixed loci are smooth by Corollary~\ref{cor:fixed points}; their normal bundles have no $A_r$-trivial summand.

By Lemma~\ref{lem:CtBG}(3), $R$ is faithfully flat over $R'$. By Lemma~\ref{lem:CtBG}(4), restriction from $A'$ to $A$ identifies the scalar extension to $R$ of the $A'$-equivariant cohomology with supports with the corresponding $A$-equivariant cohomology with supports. The identification preserves normal Euler classes. Corollary~\ref{cor:hypinv}(2) therefore makes each normal Euler class invertible after extension to $R$. Multiplication by such a class is consequently an isomorphism before extension, by faithful flatness; applying its inverse to $1$ shows that the class itself is a unit over $R'$.

We next show that
\[
i_*:\calE_{A'}(Z_{ij}^{A_r})\otimes_{\calE_{A'}(\pt)}R'
\longrightarrow\calE_{A'}(Z_{ij})\otimes_{\calE_{A'}(\pt)}R'
\]
is an isomorphism. By the compatibility with pushforward in Lemma~\ref{lem:CtBG}(4), after tensoring with $R$ this becomes the corresponding $A$-equivariant pushforward. Since $X_i\times X_j$ is smooth and quasi-projective and $A$ is affine, it is $A$-quasi-projective by \cite[Corollary~2.14]{Br17}. It admits a finite stabilizer stratification by Corollary~\ref{cor:strat_diag}. For a point $x$ outside its $A_r$-fixed locus, the image of $A_r$ in the diagonalizable quotient $A/A_x$ is non-trivial, so some character of $A/A_x$ restricts non-trivially to $A_r$. Thus the characters $\xi\boxtimes\lambda$, with $\xi\ne1$ on $A_r$ and $\lambda\in\bbT^*$, form an annihilating set on the complement. Their Euler classes are units in $R$ by Corollary~\ref{cor:hypinv}(1). Remark~\ref{rmk:ABsupp}(2), followed by the Thom isomorphism with supports, proves that the $A$-equivariant pushforward is an isomorphism over $R$. Faithful flatness then proves the assertion over $R'$.

Proposition~\ref{cor:localization_convolution}(2) now implies that the map $\mathrm{AB}$ for $(A',A_r,R')$ commutes with convolution. This proposition only requires $A_r$ to be normal in $A'$; $A'$ need not be abelian.

The change of groups and the natural map of Lemma~\ref{lem:fixed-coeff} commute with pullbacks, products and proper pushforwards. With $X_i=\fM(v_i,p^rw)$ and $Z_{ij}$ the corresponding Steinberg correspondences, Lemma~\ref{lem:fixed-steinberg} identifies the fixed correspondences with those for weight $w$, proving (1). With $X_3=\pt$, the third normal Euler class is $1$, and the maps on $Z_{i3}=X_i$ are the pullbacks defining $\Psi_r$. This gives (2).
\end{proof}
\begin{remark}
\begin{enumerate}
\item
If the assumption $2r\leq n$ in Theorem \ref{thm:alg} is not satisfied, then $C_{n-2r}$ is not defined, and the relevant localization can vanish: in Example \ref{Ex:loc=0} ($n=1$, $r=1$), $\calE_{A_r}(\pt)[S_{A_r}^{-1}]=0$. 
\item In Theorem~\ref{thm:alg}, we use $(\mathbb{P}\GL)_{p^rw}$-equivariance, which allows us to replace $G_r$ by its abelianization $A_r$. 
However, when considering equivariance with respect to the non-commutative group 
\(G = \mathbb{Z}/p \ltimes (\mu_p)^p\), the Euler class \(e_G(N)\) may fail to be invertible. 
See the following Example~\ref{ex:A1} and Example~\ref{lmm:eGN0}.
\end{enumerate}
\end{remark}
\begin{example}\label{ex:A1}
Let $T^*\Gr(pv, pw)$ be the cotangent bundle of the Grassmannian of $pv$-dimensional subspaces of a $pw$-dimensional vector space. Consider the embeddings 
\[
\Delta: T^*\Gr(v, w)\inj \prod_{p} T^*\Gr(v, w)\inj T^*\Gr(pv, pw). 
\]
Let $N$ denote the normal bundle of $\Delta$. Let $\calS$ be the tautological subbundle of $T^*\Gr(v, w)$ and let $\calQ$ be the quotient bundle. 
Denote by $L=L_{(1)}$ the regular representation of $\Z/p$ which carries an action of $\mu_p$ as in \S \ref{sec:L}. 
Write $$T^*\Gr(v, w)=\{(i, j)\in \text{Surj}(W, V)\times \Hom(V, W)\mid ij=0\}/\GL(V).$$ 
Then, the action of $\C^*_{q}$ is given by $(i, j)\mapsto (ti, tj)$, for $t\in \C^*_{q}$. Note that 
$(i, j)=(si, s^{-1}j)$, for any $s\in \C^*$. Thus, 
the action of $\C^*_{q}$ is also the same as $(i, j)\mapsto (i, t^2j)$, which fixes $\Gr(v, w)$ and scales the fiber direction by $t^2$. 

As a $G/[G, G]\times \C^*_q\cong \Z/p\times \mu_p \times \C^*_q$ equivariant bundle, $N$ is an extension of
\begin{equation}
\label{eq:extofN}
\big((\calS^{\vee}\otimes \calQ)\otimes (L\otimes L^{\vee})/ \triv\big)\hbox{ and } \big((\calS\otimes \calQ^{\vee} \otimes \C_{q}(2))\otimes (L\otimes L^{\vee})/ \triv\big), 
\end{equation}
where $L\otimes L^{\vee}$ is the regular representation of $G/[G, G]$ and $\triv$ is the one dimensional trivial representation of $\Z/p\times \mu_p$ in $L\otimes L^{\vee}$, and $\C_q(2)$ is the weight 2 representation of $\C^*_q$. In particular, all isotypical components of $N$ correspond to non-trivial characters of $\Z/p\times \mu_p$. Thus, $e_{\Z/p\times \mu_p}(N)$ is invertible in $\calE_{\Z/p\times \mu_p}(T^*\Gr(v, w))[\frac{1}{S_{\Z/p\times \mu_p}}]$ by Corollary~\ref{cor:abelian_invertible}; this ring is non-zero if $n\geq 2$. 
\end{example}
For the non-commutative group $(\Z/p\ltimes (\mu_p)^p)\times \C^*_{q}$, we have the following. 
\begin{example}\label{lmm:eGN0}
Let $G=\Z/p\ltimes (\mu_p)^p$, and let $0<v<w$. Consider the group $G\times \C^*_{q}$, which acts on $T^*\Gr(pv, pw)$ as in Example~\ref{ex:A1}, and let $N$ be the normal bundle of the embedding $T^*\Gr(v, w)\inj T^*\Gr(pv, pw)$. Let $\calE$ be the Morava $E$-theory $E_n^*$, or any theory satisfying the HKR axioms of \S\ref{sub:Morava}, extended equivariantly via the Borel construction, and write $E^*=\calE(\pt)$. We show that the $G\times \C^*_{q}$-equivariant Euler class $e_{G\times \C^*_{q}}(N)$ is nilpotent in the ring
\[
p^{-1}\calE_{G\times \C^*_{q}}(T^*\Gr(v, w)).
\]

On the zero section put $D=\calS^\vee\otimes\calQ$ and $U=(L\otimes L^\vee)/\triv$. Fiberwise contraction is a $G\times\C_q^*$-equivariant deformation retraction onto $\Gr(v,w)$. By \eqref{eq:extofN}, the restriction of $e_{G\times\C_q^*}(N)$ is divisible by the pullback of $e_G(D\otimes U)$ along $G\times\C_q^*\to G$, since $\C_q^*$ acts trivially on $D\otimes U$.

The action of $G$ on $\Gr(v,w)$ is trivial. By \cite[Theorem~C]{HKR}, the character components give an injection
\begin{equation}\label{eq:HKRThmC}
p^{-1}\calE_G(\Gr(v,w))\lhook\joinrel\longrightarrow
\prod_{[\alpha:\Z_p^n\to G]}
\left(\bigl(\operatorname{colim}_k L_k(E^*)\bigr)\otimes_{E^*}\calE(\Gr(v,w))\right).
\end{equation}
Here $\alpha$ runs over continuous homomorphisms up to conjugacy. Write $\pi:G\to G/[G,G]$ for the quotient. The image of $\alpha$ is abelian, so Lemma~\ref{lem:pimq} gives $|\pi(\Im\alpha)|\le p$. Since $L\otimes L^\vee$ is the regular representation of $G/[G,G]$, we have
\[
\dim U^{\Im\alpha}=\frac{p^2}{|\pi(\Im\alpha)|}-1\ge1 .
\]
Thus $(D\otimes U)|_{\Im\alpha}$ contains a copy of $D$ with trivial $\Im\alpha$-action. By multiplicativity, every character component of $e_G(D\otimes U)$ is divisible by $1\otimes e(D)$. The class $e(D)$ is nilpotent since $D$ has positive rank $v(w-v)$ and $\Gr(v,w)$ is a finite CW complex. A single power of $e(D)$ vanishes in every component, so \eqref{eq:HKRThmC} gives the asserted nilpotence.

This is in contrast with the group $A'=A_r\times\mathbb{G}_w$: by Theorem~\ref{thm:alg} and its proof, the Euler classes of the normal bundles of the $A_r$-fixed loci are invertible after base change to $R'=C_{n-2r}^*(B\mathbb{G}_w)$, in which $p$ is a non-zero-divisor by Lemma~\ref{lem:CtBG}(1) and Remark~\ref{rmk:nonzero}. The difference is that there is no $\alpha\in\Hom(\Z_p^n, G)$ such that $\pi\circ\alpha$ is surjective, whereas such homomorphisms to the abelian group $\Z/p\times\mu_p$ exist if $n\geq2$.
\end{example}

\begin{remark}\label{rmk:Sp}
The homomorphism $\Phi_r$ takes values in the invariants of a symplectic group acting on the coefficient ring $C_{n-2r}$. For $a, b\in A_r$, choose lifts $\tilde a, \tilde b\in G_r$. By Lemma~\ref{lmm:GrGr}, the commutator of the images of $\tilde a$ and $\tilde b$ in $\GL(L_{(r)})$ is a scalar, which we denote by $\langle a, b\rangle\in\mu_p$. It does not depend on the lifts, and $\langle\cdot,\cdot\rangle:A_r\times A_r\to\mu_p$ is a non-degenerate alternating bilinear form, a Weil pairing: by \eqref{eqGG}, the generators $b$ of $\Z/p$ and $a$ of $\mu_p$ in each factor of $A_r=(\Z/p\times\mu_p)^r$ satisfy $\langle b, a\rangle=\xi$, and different factors commute. 
The normalizer of the image of $A_r$ in $\PGL(L_{(r)})$ is $\operatorname{Sp}(A_r, \langle\cdot,\cdot\rangle)$, the symplectic group of the $2r$-dimensional $\bbF_p$-vector space $A_r$ with respect to the pairing $\langle\cdot,\cdot\rangle$. We observe that $\Phi_r(f)$ is invariant under this group, for all $f$.
\end{remark}

\newcommand{\arxiv}[1]
{\texttt{\href{http://arxiv.org/abs/#1}{arXiv:#1}}}
\newcommand{\doi}[1]
{\texttt{\href{http://dx.doi.org/#1}{doi:#1}}}
\renewcommand{\MR}[1]
{\href{http://www.ams.org/mathscinet-getitem?mr=#1}{MR#1}}

\end{document}